\documentclass[11pt, letterpaper, oneside,reqno]{amsart}

\usepackage{latexsym, amsmath, amssymb, amsfonts, amscd,bm}
\usepackage{amsthm}
\usepackage{t1enc}
\usepackage[mathscr]{eucal}
\usepackage{indentfirst}
\usepackage{graphicx, pb-diagram}
\usepackage{fancyhdr}
\usepackage{fancybox}
\usepackage{enumerate}

\usepackage[all]{xy}
\usepackage[colorlinks=true]{hyperref}
\hypersetup{linkcolor=blue, citecolor=blue, filecolor=black, urlcolor=blue}
\usepackage{tikz-cd}
\usepackage{mathtools}
\usepackage{blkarray}
\usepackage{url}
\usepackage{float}
\usepackage{bm}
\usepackage[makeroom]{cancel}
\usepackage{xcolor}
\usepackage{xfrac}
\usepackage{mdframed}

\theoremstyle{plain}
\newtheorem{thm}{Theorem}[section]

\newtheorem*{theorem*}{Theorem}
\newtheorem*{prop*}{Proposition}
\newtheorem{prop}[thm]{Proposition}

\newtheorem{lemma}[thm]{Lemma}
\newtheorem{cor}[thm]{Corollary}

\newtheoremstyle{underline}
{}        
{}              
{}              
{}    
{\large}              
{:}             
{1mm}         
{{\underline{\thmname{#1}\thmnumber{ #2}}}}  

\theoremstyle{underline}
\newtheorem*{claim*}{Claim}

\theoremstyle{definition}
\newtheorem{defi}[thm]{Definition}

\theoremstyle{remark}
\newtheorem{remark}[thm]{Remark}

\newtheorem*{ack}{Acknowledgements}

\newcommand\scalemath[2]{\scalebox{#1}{\mbox{\ensuremath{\displaystyle #2}}}}

\definecolor{forest}{rgb}{0,0.5,0}

\allowdisplaybreaks

\DeclareMathOperator{\morph}{\mathcal{J}}

\begin{document}
	
	\title[From coisotropic submanifolds to presymplectic forms I]{{\Large From coisotropic submanifolds to presymplectic forms I}}

	\author{Stephane Geudens}
	\address{{\scriptsize Institute of Mathematics, Polish Academy of Sciences,  ul. Sniadeckich 8, 00-656 Warsaw, Poland}}
	\email{stephane\_geudens@hotmail.com}

	\author{Alfonso G. Tortorella}
	\address{{\scriptsize DipMat, Universit\`{a} degli Studi di Salerno, Via Giovanni Paolo II n°132, 84084  Fisciano, Italy}}
	\email{atortorella@unisa.it}

	\begin{abstract}
	Let $(C,\eta)$ be a presymplectic manifold with characteristic foliation $\mathcal{F}$. Choosing a distribution complementary to $T\mathcal{F}$, we get two $L_{\infty}[1]$-algebras associated with $(C,\eta)$. 
	
	\vspace{0.07cm}
	(1) On one hand, the choice of complement allows one to construct Gotay's symplectic thickening $(U,\Omega)$ of $(C,\eta)$, which is the local model for all symplectic manifolds in which $(C,\eta)$ embeds coisotropically. Correspondingly, we get the  $L_{\infty}[1]$-algebra $(\Omega^{\bullet}(\mathcal{F})[1],\{\lambda_k\})$ of Oh-Park and Cattaneo-Felder which governs coisotropic deformations of $C\subset(U,\Omega)$.
	
	\vspace{0.05cm}
	(2) On the other hand, the choice of complement gives us the Koszul $L_{\infty}[1]$-algebra $(\Omega^{\bullet}_{hor}(C)[2],\{\mu_k\})$ of Sch{\"a}tz-Zambon which governs presymplectic deformations of $\eta$. 
	
	\vspace{0.07cm}
	\noindent
	This paper investigates the relation between these $L_{\infty}[1]$-algebras. Our main result states that there is a canonical $L_{\infty}[1]$-morphism from $(\Omega^{\bullet}(\mathcal{F})[1],\{\lambda_k\})$ to $(\Omega^{\bullet}_{hor}(C)[2],\{\mu_k\})$.
	\end{abstract}
	
	\maketitle
	
	\setcounter{tocdepth}{1} 
	\tableofcontents
	
	\section*{Introduction}
	This paper is part of a project which intends to study the relation between the deformation theory of coisotropic submanifolds in symplectic geometry and the deformation theory of presymplectic forms. Recall that a submanifold $C$ of a symplectic manifold $(M,\omega)$ is coisotropic if the symplectic orthogonal $TC^{\omega}$ is contained in $TC$. Such submanifolds arise as zero level sets of moment maps and as constraints in mechanics, for instance. A presymplectic form on the other hand is a closed two-form of constant rank. Natural examples include pullbacks of symplectic forms by submersions and differentials of contact one-forms.
	
	It is well-known that coisotropic submanifolds and presymplectic forms are intimately connected. On one hand, every coisotropic submanifold $C$ of a symplectic manifold $(M,\omega)$ carries a presymplectic form, which is simply the pullback of $\omega$ to $C$. On the other hand, a classical result by Gotay \cite{gotay} states that this procedure can be reversed: every presymplectic manifold $(C,\eta)$ can be embedded coisotropically into a symplectic manifold $(M,\omega)$ whose germ around $C$ is unique. The local model for the symplectic manifold in question can be described as follows. A choice of distribution $G$ complementary to the characteristic foliation $\mathcal{F}$ on $(C,\eta)$ allows one to construct a symplectic form $\Omega_{G}$ on a neighborhood $U$ of the zero section of the vector bundle $T^{*}\mathcal{F}$. We call $(U,\Omega_G)$ the Gotay local model of $(C,\eta)$.
	
	\vspace{0.2cm}

	As explained above, a presymplectic manifold $(C,\eta)$ can be viewed in two different ways: intrinsically or extrinsically as a coisotropic submanifold of the Gotay local model $(U,\Omega_G)$. Each point of view allows one to attach an $L_{\infty}[1]$-algebra to $(C,\eta)$, which in both cases depends on a choice of complement $G$ to the characteristic distribution $T\mathcal{F}$ on $(C,\eta)$.
\begin{enumerate}[i)]
\item The coisotropic submanifold $C\subset(U,\Omega_G)$ comes with an $L_{\infty}[1]$-algebra $\big(\Omega^{\bullet}(\mathcal{F})[1],\{\lambda_k\}\big)$ which was first discovered by Oh-Park \cite{oh-park} and then described in greater generality by Cattaneo-Felder \cite{cattaneo-felder}. Its multibrackets are defined on the graded vector space $\Omega^{\bullet}(\mathcal{F})[1]$, which is the space of leafwise differential forms on the foliation $\mathcal{F}$ up to a degree shift. Explicitly, the $\lambda_k$ are given by the formula
\[
\lambda_k(\xi_1\odot\cdots\odot\xi_k)=P\left([[\cdots[\Pi_G,\xi_1],\cdots,\xi_{k-1}],\xi_k]\right).
\]
Some explanation regarding this formula is in order. First, $\Pi_G:=-\Omega_{G}^{-1}$ is the Poisson structure corresponding with $\Omega_G$. Next, we view the sections $\xi_{i}\in\Gamma(\wedge^{\bullet}T^{*}\mathcal{F})$ as vertical, fiberwise constant multivector fields on $U\subset T^{*}\mathcal{F}$ and the bracket $[-,-]$ is the Schouten-Nijenhuis bracket of multivector fields. At last, we denote by $P:\mathfrak{X}^{\bullet}(U)\rightarrow\Gamma(\wedge^{\bullet}T^{*}\mathcal{F})$ the map which first restricts multivector fields to $C$ and then applies the vertical projection $\Gamma(\wedge^{\bullet}T(T^{*}\mathcal{F})|_{C})\rightarrow\Gamma(\wedge^{\bullet}T^{*}\mathcal{F})$ coming from the splitting $T(T^{*}\mathcal{F})|_{C}=TC\oplus T^{*}\mathcal{F}$.

The geometric meaning of this $L_{\infty}[1]$-algebra was addressed by Sch{\"a}tz-Zambon \cite{fiberwise}. 
They showed that the coisotropic deformation problem of $C\subset(U,\Omega_G)$ is governed by $\big(\Omega^{\bullet}(\mathcal{F})[1],\{\lambda_k\}\big)$, in the sense that small Maurer-Cartan elements of $\big(\Omega^{\bullet}(\mathcal{F})[1],\{\lambda_k\}\big)$ correspond with sections of $T^{*}\mathcal{F}$ whose graph is a coisotropic submanifold of $(U,\Omega_G)$.
\item The presymplectic manifold $(C,\eta)$ carries the so-called Koszul $L_{\infty}[1]$-algebra structure $\big(\Omega^{\bullet}(C)[2],\mu_1,\mu_2,\mu_3\big)$, as introduced by Sch{\"a}tz-Zambon \cite{Koszul}. It is defined in terms of a certain bivector field on $C$, which is obtained as follows. Because the chosen distribution $G$ is complementary to $T\mathcal{F}=\ker\eta$, we can invert the restriction of $\eta$ to $G$. This yields a bivector field $Z\in\Gamma(\wedge^{2}G)$, which is determined by $Z^{\sharp}:=-(\eta|_{G}^{\flat})^{-1}$.
We can now define the multibrackets of the Koszul $L_{\infty}[1]$-algebra $\big(\Omega^{\bullet}(C)[2],\mu_1,\mu_2,\mu_3\big)$.
\begin{itemize}
\item The unary bracket $\mu_1$ is given by
\[
\mu_1(\alpha)=d\alpha.
\]
\item The binary bracket $\mu_2$ is given by 
\[
\mu_2(\alpha\odot\beta)=(-1)^{|\alpha|}[\alpha,\beta]_{Z}.
\]
Here $[-,-]_{Z}$ denotes the Koszul bracket associated with $Z$, see Def.~\ref{def:koszul}.
\item The ternary bracket $\mu_3$ is given by
\[
\mu_{3}(\alpha\odot\beta\odot\gamma)=(-1)^{|\beta|+1}(\alpha^{\flat}\wedge\beta^{\flat}\wedge\gamma^{\flat})\left(\frac{1}{2}[Z,Z]\right).
\]
\end{itemize}
Setting $\Omega^{\bullet}_{hor}(C)$ to be the kernel of the restriction map $r:\Omega^{\bullet}(C)\rightarrow\Omega^{\bullet}(\mathcal{F})$, it turns out that $\Omega^{\bullet}_{hor}(C)[2]$ inherits an $L_{\infty}[1]$-algebra structure $\big(\Omega^{\bullet}_{hor}(C)[2],\mu_1,\mu_2,\mu_3\big)$. The latter governs the presymplectic deformation problem of  $\eta$, meaning that small Maurer-Cartan elements of $\big(\Omega^{\bullet}_{hor}(C)[2],\mu_1,\mu_2,\mu_3\big)$ parametrize small presymplectic deformations of $\eta$.
\end{enumerate}

\vspace{0.2cm}

It is natural to ask whether there is any relation between these $L_{\infty}[1]$-algebras, especially because both are constructed out of the same data $(C,\eta,G)$. At the algebraic level, there seems to be little resemblance between the two. And indeed, the $L_{\infty}[1]$-algebras in question are constructed via different methods: while the $L_{\infty}[1]$-algebra $\big(\Omega^{\bullet}(\mathcal{F})[1],\{\lambda_k\}\big)$ arises from Voronov's derived bracket construction \cite{Voronov}, the Koszul $L_{\infty}[1]$-algebra $\big(\Omega^{\bullet}(C)[2],\mu_1,\mu_2,\mu_3\big)$ is induced by a suitable commutative $BV_{\infty}$-algebra structure on $\Omega^{\bullet}(C)$. However, there is a geometric indication suggesting that these $L_{\infty}[1]$-algebras may be related (see Lemma~\ref{lem:coiso-pres}).
Indeed, for any section $\alpha\in\Gamma(T^{*}\mathcal{F})$ such that $\text{Graph}(\alpha)\subset U$, the following are equivalent:
\begin{enumerate}
\item $\text{Graph}(\alpha)\subset(U,\Omega_G)$ is a coisotropic submanifold,
\item $\eta-d\alpha\in\Omega^{2}(C)$ is a presymplectic form of the same rank as $\eta$.
\end{enumerate}
Here we tacitly use the inclusion $\Omega^{1}(\mathcal{F})\hookrightarrow\Omega^{1}(C)$ induced by the choice of complement $G$, which enables us to apply the de Rham differential to $\alpha\in\Omega^{1}(\mathcal{F})$. In view of $i)$ and $ii)$ above, this equivalence can be interpreted as a map sending small Maurer-Cartan elements of $\big(\Omega^{\bullet}(\mathcal{F})[1],\{\lambda_k\}\big)$ to small Maurer-Cartan elements of $\big(\Omega^{\bullet}_{hor}(C)[2],\mu_1,\mu_2,\mu_3\big)$, see Cor.~\ref{cor:G}. 

\vspace{0.2cm}
\textbf{Observation.} \emph{For suitable $\mathcal{C}^{0}$-neighborhoods of the origin $\mathcal{O}\subset\Gamma(T^{*}\mathcal{F})$ and $I_{Z}\subset\Omega^{2}(C)$, we get a well-defined assigment
\[
\widetilde{\morph}:MC\big(\Omega^{\bullet}(\mathcal{F})[1],\{\lambda_k\}\big)\cap\mathcal{O}\rightarrow MC\big(\Omega^{\bullet}_{hor}(C)[2],\mu_1,\mu_2,\mu_3\big)\cap I_{Z}:\alpha\mapsto\big(\mu(\alpha),\sigma(\alpha)\big),\hspace{0.5cm}(\ast)
\]
where the horizontal two-form $\big(\mu(\alpha),\sigma(\alpha)\big)\in\Gamma(G^{*}\otimes T^{*}\mathcal{F})\oplus\Gamma(\wedge^{2}G^{*})$ is given by
\[
\begin{cases}
	\mu(\alpha)^{\flat}=(d_{1,0}\alpha)^{\flat}\big(\text{Id}-Z^{\sharp}(d_{2,-1}\alpha)^{\flat}\big)^{-1}\\
	\sigma(\alpha)^{\flat}=(d_{2,-1}\alpha)^{\flat}\big(\text{Id}-Z^{\sharp}(d_{2,-1}\alpha)^{\flat}\big)^{-1}
\end{cases}.
\]	
}
\vspace{0.1cm}

To explain the formulas above, recall that the de Rham differential splits into a sum of components $d=d_{0,1}+d_{1,0}+d_{2,-1}$, which are bi-homogeneous with respect to the bi-grading
\[
\Omega^{k}(C)=\bigoplus_{u+v=k}\Gamma(\wedge^{u}G^{*}\otimes\wedge^{v}T^{*}\mathcal{F}).
\]
It is natural to wonder whether the assignment $(\ast)$ is induced by an $L_{\infty}[1]$-morphism. We provide a positive answer to this question. Before stating the main result, we introduce some notation. Recall that the presymplectic manifold $(C,\eta)$ carries a bivector field $Z\in\Gamma(\wedge^{2}G)$. Consider the second Koszul bracket associated with the contraction $\iota_{Z}$, i.e.
\[
\mathcal{K}(\iota_{Z})_{2}:S^{2}\big(\Omega^{\bullet}(C)[2]\big)\rightarrow\Omega^{\bullet}(C)[2]:\eta_1\odot\eta_2\mapsto \iota_{Z}(\eta_1\wedge\eta_2)-\iota_{Z}(\eta_1)\wedge\eta_2-\eta_1\wedge\iota_{Z}(\eta_2).
\]
We can extend $\mathcal{K}(\iota_{Z})_{2}$ uniquely to a degree zero coderivation $R_{Z}$ of the reduced symmetric coalgebra $\overline{S}\big(\Omega^{\bullet}(C)[2]\big)$. Since $R_{Z}$ acts in a pronilpotent manner, it integrates to a coalgebra automorphism $e^{R_{Z}}$ of $\overline{S}\big(\Omega^{\bullet}(C)[2]\big)$. Also recall that $r:\Omega^{\bullet}(C)\rightarrow\Omega^{\bullet}(\mathcal{F})$ restricts differential forms on $C$ to the leaves of $\mathcal{F}$. We then have the following (see Thm.~\ref{thm:final} and Prop.~\ref{prop:action-MC}).
	
\vspace{0.2cm}
\textbf{Main Theorem.} 
\emph{The coalgebra morphism $\morph\colon\overline{S}\big(\Omega^{\bullet}(\mathcal{F})[1]\big)\rightarrow\overline{S}\big(\Omega^{\bullet}_{hor}(C)[2]\big)$ given by
\[
\morph_{n}(\xi_1\odot\cdots\odot\xi_n)=\big(\text{Id}-r\big)\Big(\big(e^{-R_Z}\big)_{n}(d\xi_1\odot\cdots\odot d\xi_{n})\Big)
\]
is in fact a morphism of $L_{\infty}[1]$-algebras $\morph\colon\big(\Omega^{\bullet}(\mathcal{F})[1],\{\lambda_k\}\big)\rightarrow \big(\Omega^{\bullet}_{hor}(C)[2],\mu_1,\mu_2,\mu_3\big)$.
The induced map at the level of Maurer-Cartan elements is exactly the assigment $(\ast)$ above.}

\vspace{0.2cm}
Checking by hand that the Taylor coefficients $\morph_n$ satisfy the required compatibility relations with the multibrackets $\lambda_k$ and $\mu_k$ would be an unmanageable task. Instead, we show that the coalgebra morphism $\morph$ coincides with the composition of two $L_{\infty}[1]$-morphisms which we know to exist by results in the literature. It follows that $\morph$ is an $L_{\infty}[1]$-morphism as well. We will now describe in more detail our strategy, which consists of two steps.

\begin{enumerate}
	\item As explained in $i)$ above, the multibrackets of the $L_{\infty}[1]$-algebra $\big(\Omega^{\bullet}(\mathcal{F})[1],\{\lambda_k\}\big)$ are given by expressions involving some implicit identifications. This inconvenience is a consequence of the fact that, while the $L_{\infty}[1]$-structure is defined on the shifted space $\Omega^{\bullet}(\mathcal{F})[1]$ of foliated differential forms on $C$, the defining equations for the $\lambda_k$ rely on calculus of multivector fields on $U$. We first address this issue by providing explicit formulas for the $\lambda_k$ in terms of calculus of differential forms on $U$. More precisely, we observe that the $L_{\infty}[1]$-algebra $\big(\Omega^{\bullet}(\mathcal{F})[1],\{\lambda_k\}\big)$ can be obtained applying Voronov's derived bracket construction to the following V-data (see Def.~\ref{def:v-data} and Rem.~\ref{rem:new-V-data}): 
	\begin{itemize}
		\item The graded Lie algebra $\big(\Omega^{\bullet}(U)[1],[-,-]_{\Pi_G}\big)$, 
		\item The abelian Lie subalgebra $\Omega^{\bullet}(\mathcal{F})[1]\subset\big(\Omega^{\bullet}(U)[1],[-,-]_{\Pi_G}\big)$, 
		\item The projection $ri^{*}:\Omega^{\bullet}(U)[1]\rightarrow\Omega^{\bullet}(\mathcal{F})[1]$,
		\item The derivation $-d$ of $\big(\Omega^{\bullet}(U)[1],[-,-]_{\Pi_G}\big)$.
	\end{itemize}
	Here $[-,-]_{\Pi_G}$ denotes the Koszul bracket associated with the bivector field $\Pi_G$, see Def.~\ref{def:koszul}. Also, we view $\Omega^{\bullet}(\mathcal{F})$ as a subspace of  $\Omega^{\bullet}(U)$ by extending foliated forms by zero on the complement $G$ and then applying the pullback $p^{*}:\Omega^{\bullet}(C)\hookrightarrow\Omega^{\bullet}(U)$.
	
	With this auxiliary result in place, we then apply a general construction of $L_{\infty}[1]$-morphisms in the setting of Voronov's derived brackets \cite{Bandiera1}. Denoting by $\Omega^{\bullet}(U,\mathcal{F})$ the kernel of the projection $ri^{*}:\Omega^{\bullet}(U)\rightarrow\Omega^{\bullet}(C)$, the graded vector space $\Omega^{\bullet}(U,\mathcal{F})[2]$ inherits a dgL[1]a-structure from the Koszul dgL[1]a $\big(\Omega^{\bullet}(U)[2],\rho_1,\rho_2\big)$ associated with the Poisson structure $\Pi_G\in\mathfrak{X}^{2}(U)$. As remarked in \cite{Bandiera1}, we obtain a canonical $L_{\infty}[1]$-morphism $H:(\Omega^{\bullet}(\mathcal{F})[1],\{\lambda_k\})\rightarrow(\Omega^{\bullet}(U,\mathcal{F})[2],\rho_1,\rho_2)$ whose Taylor coefficients are defined by the following formula (see Cor.~\ref{cor:H})
	\[
	\hspace{1.5cm}H_{k}(\xi_1\odot\cdots\odot\xi_k)=\big(\text{Id}-p^{*}r i^{*}\big)\big[\big[\cdots\big[p^{*}d\xi_1,p^{*}\xi_2\big]_{\Pi_G},\cdots,p^{*}\xi_{k-1}\big]_{\Pi_G},p^{*}\xi_k\big]_{\Pi_G}.
	\]
	\item Fiorenza-Manetti \cite{fiorenza} showed that the Koszul dgL[1]a $\big(\Omega^{\bullet}(U)[2],\rho_1,\rho_2\big)$ associated with the Poisson structure $\Pi_G$ is homotopy abelian, via the $L_{\infty}[1]$-isomorphism
	\[
	e^{R_{\Pi_G}}:\big(\Omega^{\bullet}(U)[2],\rho_1,\rho_2\big)\rightarrow\big(\Omega^{\bullet}(U)[2],d\big).
	\]
	Here $R_{\Pi_G}$ is the coderivation of the reduced symmetric coalgebra $\overline{S}\big(\Omega^{\bullet}(U)[2]\big)$ that extends the second Koszul bracket $\mathcal{K}(\iota_{\Pi_G})_{2}$ of the contraction $\iota_{\Pi_G}$. A generalization of this result by Sch{\"a}tz-Zambon \cite{Koszul} to the case of arbitrary bivector fields shows that also the Koszul $L_{\infty}[1]$-algebra $\big(\Omega^{\bullet}(C)[2],\mu_1,\mu_2,\mu_3\big)$ associated to the presymplectic manifold $(C,\eta)$ is homotopy abelian, via the similarly defined $L_{\infty}[1]$-isomorphism
	\[
	e^{R_Z}:\big(\Omega^{\bullet}(C)[2],\mu_1,\mu_2,\mu_3\big)\rightarrow \big(\Omega^{\bullet}(C)[2],d\big).
	\]
	Note that we already introduced this isomorphism before stating our Main Theorem. Also using the cochain map $i^{*}:(\Omega^{\bullet}(U),d)\rightarrow (\Omega^{\bullet}(C),d)$, we get an $L_{\infty}[1]$-morphism
	\[
	e^{-R_Z}\circ i^{*}\circ e^{R_{\Pi_G}}:\big(\Omega^{\bullet}(U)[2],\rho_1,\rho_2\big)\rightarrow\big(\Omega^{\bullet}(C)[2],\mu_1,\mu_2,\mu_3\big).
	\]
	It turns out that upon restriction, this map induces an $L_{\infty}[1]$-morphism (see Prop.~\ref{prop:descends}) 
	\[
	e^{-R_Z}\circ i^{*}\circ e^{R_{\Pi_G}}:\big(\Omega^{\bullet}(U,\mathcal{F})[2],\rho_1,\rho_2\big)\rightarrow\big(\Omega^{\bullet}_{hor}(C)[2],\mu_1,\mu_2,\mu_3\big).
	\]
\end{enumerate}
It then remains to compose the $L_{\infty}[1]$-morphisms $H:(\Omega^{\bullet}(\mathcal{F})[1],\{\lambda_k\})\rightarrow(\Omega^{\bullet}(U,\mathcal{F})[2],\rho_1,\rho_2)$ and $e^{-R_Z}\circ i^{*}\circ e^{R_{\Pi_G}}:\big(\Omega^{\bullet}(U,\mathcal{F})[2],\rho_1,\rho_2\big)\rightarrow\big(\Omega^{\bullet}_{hor}(C)[2],\mu_1,\mu_2,\mu_3\big)$. The difficulty here lies in the fact that the Taylor coefficients $H_k$ are given by complex expressions involving nested Koszul brackets. We overcome this issue by proving a fundamental equality in Thm.~\ref{thm:main}, to which we devote a large part of this paper. It turns out that for $\xi_1,\ldots,\xi_k\in\Omega^{\bullet}(\mathcal{F})$ we have
\[
\big[\big[\cdots\big[p^{*}d\xi_1,p^{*}\xi_2\big]_{\Pi_G},\cdots,p^{*}\xi_{k-1}\big]_{\Pi_G},p^{*}\xi_k\big]_{\Pi_G}=\big(e^{-R_{\Pi_{G}}}\big)_{k}\big(p^{*}d\xi_1\odot\cdots\odot p^{*}d\xi_k\big).\hspace{0.5cm}(\ast\ast)
\]
After establishing this equality, it is straightforward to study the Taylor coefficients of the composition $e^{-R_Z}\circ i^{*}\circ e^{R_{\Pi_G}}\circ H$. The final result is stated in the Main Theorem above.   

\vspace{0.2cm}
This paper is organized as follows. In Section~\ref{sec:one}, we mainly collect  background information concerning the deformation problems of presymplectic forms and coisotropic submanifolds. There we also prove the result $(\ast)$ stated in the Observation above, which serves as the main source of motivation for this paper. Section~\ref{sec:step1} is devoted to the first step in the construction of the desired $L_{\infty}[1]$-morphism, as outlined above. Most of the work there will go into the proof of the equality $(\ast\ast)$. In Section~\ref{sec:step2}, we discuss the second step in the construction of the desired $L_{\infty}[1]$-morphism, as outlined above. At last, Section~\ref{sec:step1+step2} contains the Main Theorem, which is proved combining the results from Section~\ref{sec:step1} and Section~\ref{sec:step2}.
Appendix~\ref{sec:AppendixA} contains background information about $L_{\infty}[1]$-algebras and their morphisms, which we will use freely throughout this paper.
Appendix~\ref{sec:AppendixB} recalls Voronov's derived bracket construction \cite{Voronov}.
In Appendix~\ref{sec:derived-poisson}, we collect several auxiliary results concerning derived Poisson algebras. These are taken from \cite{derived} and will be essential towards proving the Main Theorem.
Finally, Appendix~\ref{app:proof-prop-1.6} contains the proof of Proposition~\ref{prop:1.6-1.7-1.8}, a merely technical and auxiliary result.

\begin{ack}
During the preparation of this article, S.G. was supported by the UCL Institute for Mathematical
and Statistical Sciences (IMSS) and the Mathematical Institute of the Polish Academy of
Sciences (IMPAN). A.G.T. is a member of the National Group for Algebraic and Geometric
Structures, and their Applications (GNSAGA-INdAM).
\end{ack}

	\section{Deformations of presymplectic forms and coisotropic submanifolds}\label{sec:one}
	
	This section collects some background information on the deformation theory of two types of objects which are intimately linked: coisotropic submanifolds and presymplectic forms. We recall the relevant $L_{\infty}[1]$-algebras that govern the respective deformation problems. We also motivate the problem under consideration in this paper, by remarking that small deformations of a coisotropic submanifold $C\subset(M,\omega)$ induce small deformations of its presymplectic form $\omega_{C}\in\Omega^{2}(C)$. The question we would like to answer is whether this assignment is the shadow of an $L_{\infty}[1]$-morphism between the respective  $L_{\infty}[1]$-algebras.
	
	\subsection{Background on deformations of presymplectic forms}
	In this subsection, we recall the notion of presymplectic form and we review some results concerning the deformation theory of presymplectic forms. The material presented in this subsection is taken from \cite{Koszul}, except for Proposition~\ref{prop:1.6-1.7-1.8} and Proposition~\ref{prop:morphism-derived-poisson} which contain original results.
	
	\begin{defi}
	Given a manifold $M$, a two-form $\eta\in\Omega^{2}(M)$ is called \textbf{presymplectic} if $\eta$ is closed and the vector bundle map $\eta^{\flat}:TM\rightarrow T^{*}M:v\mapsto\iota_{v}\eta$ has constant rank.
	\end{defi}
	
	In the following, we refer to the rank of $\eta^{\flat}$ as the rank of $\eta$. We denote by $\text{Presym}^{k}(M)$ the space of presymplectic forms on $M$ that are of rank $k$. The main result of the paper \cite{Koszul} is a parametrization of an open neighborhood of $\eta$ in $\text{Presym}^{k}(M)$ through Maurer-Cartan elements of a certain $L_{\infty}[1]$-algebra structure. The latter is defined on the graded vector space $\Omega^{\bullet}_{hor}(M)[2]$ of \textbf{horizontal differential forms} on $M$, which we now turn to describe.
	
	\vspace{0.2cm}
	
	A presymplectic form $\eta$ on $M$ gives rise to a vector subbundle $\ker\eta\subset TM$ since $\eta$ has constant rank. Closedness of $\eta$ implies that $\ker\eta$ is involutive, which therefore integrates to a foliation $\mathcal{F}$. We call $\mathcal{F}$ the \textbf{characteristic foliation} of $(M,\eta)$. Denoting by $\big(\Omega^{\bullet}(\mathcal{F}),d_{\mathcal{F}}\big)$ the leafwise de Rham complex of $\mathcal{F}$, we get a surjective chain map $r:\big(\Omega^{\bullet}(M),d\big)\rightarrow\big(\Omega^{\bullet}(\mathcal{F}),d_{\mathcal{F}}\big)$ which restricts differential forms on $M$ to the leaves of $\mathcal{F}$. We define $\Omega^{\bullet}_{hor}(M)$ to be the kernel of this map, i.e. we have a short exact sequence of complexes
	\[
	0\longrightarrow \big(\Omega^{\bullet}_{hor}(M),d\big)\longrightarrow\big(\Omega^{\bullet}(M),d\big)\overset{r}{\longrightarrow}\big(\Omega^{\bullet}(\mathcal{F}),d_{\mathcal{F}}\big)\longrightarrow 0.
	\]
	Note that $\Omega^{\bullet}_{hor}(M)$ is the multiplicative ideal in $(\Omega^{\bullet}(M),\wedge)$ generated by $\Gamma(T\mathcal{F}^{0})$, where $T\mathcal{F}^{0}$ denotes the annihilator of $T\mathcal{F}$. The desired $L_{\infty}[1]$-algebra structure on $\Omega^{\bullet}_{hor}(M)[2]$ parametrizing deformations of $\eta$ arises from a general construction which attaches an $L_{\infty}[1]$-algebra to any bivector field $W\in\mathfrak{X}^{2}(M)$. We will now recall this construction.

	\subsubsection{An $L_{\infty}[1]$-algebra associated with a bivector field}
	In what follows, let $M$ be a manifold and $W\in\mathfrak{X}^{2}(M)$ any bivector field. Associated with $W$, there are some natural operations on the space of differential forms which are defined in the following way.
	\begin{itemize}
	\item The contraction $\iota_{W}:\Omega^{\bullet}(M)\rightarrow\Omega^{\bullet-2}(M)$ is determined by setting
	\[
	\iota_{W_1\wedge W_2}=\iota_{W_1}\circ\iota_{W_2}\hspace{0.5cm}\text{for}\ W_1,W_2\in\mathfrak{X}(M).
	\]
	\item The Lie derivative $\pounds_{W}:\Omega^{\bullet}(M)\rightarrow\Omega^{\bullet-1}(M)$ is defined to be the commutator
	\[
	\pounds_{W}:=\iota_{W}\circ d - d\circ\iota_{W}.
	\]
	\end{itemize}
	We can now define the Koszul bracket associated with $W$, which is central to this paper.
	
	\begin{defi}\label{def:koszul}
	The \textbf{Koszul bracket} associated with a bivector field $W\in\mathfrak{X}^{2}(M)$ is the operation
	$
	[-,-]_{W}:\Omega^{r}(M)\times\Omega^{s}(M)\rightarrow\Omega^{r+s-1}(M)
	$
	defined by
	\[
	[\alpha,\beta]_{W}=(-1)^{|\alpha|+1}\left(\pounds_{W}(\alpha\wedge\beta)-\pounds_{W}(\alpha)\wedge\beta-(-1)^{|\alpha|}\alpha\wedge\pounds_{W}(\beta)\right).
	\]
	\end{defi}
	
	\begin{remark}
	When applied to one-forms $\alpha,\beta\in\Omega^{1}(M)$, the Koszul bracket reads
	\begin{equation}\label{eq:koszul-bracket-one}
		[\alpha,\beta]_{W}=\iota_{W^{\sharp}(\alpha)}d\beta-\iota_{W^{\sharp}(\beta)}d\alpha+d\langle W,\alpha\wedge\beta\rangle.
	\end{equation}
	If the bivector field $W\in\mathfrak{X}^{2}(M)$ is Poisson, meaning that the Schouten-Nijenhuis bracket $[W,W]$ vanishes, then $T^{*}M$ becomes a Lie algebroid with anchor map $W^{\sharp}:T^{*}M\rightarrow TM$ and Lie bracket $[-,-]_{W}:\Gamma(T^{*}M)\times\Gamma(T^{*}M)\rightarrow\Gamma(T^{*}M)$.
	\end{remark}
	
	The Koszul bracket satisfies the following properties for homogeneous $\alpha,\beta,\gamma\in\Omega^{\bullet}(M)$:
	\begin{itemize}
		\item Graded skew-symmetry:
		\[
		[\alpha,\beta]_{W}=-(-1)^{(|\alpha|-1)(|\beta|-1)}[\beta,\alpha]_{W}.
		\]
		\item Leibniz rule with respect to $d$:
		\[
		d([\alpha,\beta]_W)=[d\alpha,\beta]_W+(-1)^{|\alpha|-1}[\alpha,d\beta]_W.
		\]
		\item Derivation property with respect to wedge product:
		\begin{equation}\label{eq:der-koszul1}
			[\alpha,\beta\wedge\gamma]_W=[\alpha,\beta]_{W}\wedge\gamma + (-1)^{(|\alpha|-1)|\beta|}\beta\wedge[\alpha,\gamma]_{W}.
		\end{equation}
	\end{itemize}
	This implies that after a degree shift, the space $\big(\Omega^{\bullet}(M)[1],d,[-,-]_{W}\big)$ satisfies all the properties required from a differential graded Lie algebra except for the graded Jacobi identity. When $W$ is a Poisson bivector field, we obtain an honest dgLa $\big(\Omega^{\bullet}(M)[1],d,[-,-]_{W}\big)$ called the \textbf{Koszul dgLa} associated with $W$. To express the failure of $[-,-]_{W}$ to satisfy the graded Jacobi identity, we introduce the following operation. For $\alpha_1,\ldots,\alpha_n\in\Omega^{\bullet}(M)$, we define 
	\begin{align*}
		\alpha_1^{\flat}\wedge\cdots\wedge\alpha_n^{\flat}:\wedge^{n}TM&\rightarrow \wedge^{|\alpha_1|+\cdots+|\alpha_n|-n}T^{*}M\\
		v_1\wedge\cdots\wedge v_n&\mapsto \sum_{\sigma\in S_n}(-1)^{|\sigma|}\alpha_1^{\flat}(v_{\sigma(1)})\wedge\cdots\wedge\alpha_{n}^{\flat}(v_{\sigma(n)}).
	\end{align*}	
	This map appears in the ternary bracket of the following $L_{\infty}[1]$-algebra \cite[Prop.~4.5]{Koszul}.
	
	\begin{prop}\label{prop:koszul}
	A bivector field $W\in\mathfrak{X}^{2}(M)$ defines an $L_{\infty}[1]$-algebra structure on the graded vector space $\Omega^{\bullet}(M)[2]$, whose structure maps $\mu_1,\mu_2,\mu_3$ are defined as follows.
	\begin{enumerate}[i)]
		\item The unary bracket $\mu_1$ is given by
		\[
		\mu_1(\alpha)=d\alpha.
		\]
		\item The binary bracket $\mu_2$ is given by 
		\[
		\mu_2(\alpha\odot\beta)=(-1)^{|\alpha|}[\alpha,\beta]_{W}.
		\]
		\item The ternary bracket $\mu_3$ is given by
		\[
		\mu_{3}(\alpha\odot\beta\odot\gamma)=(-1)^{|\beta|+1}(\alpha^{\flat}\wedge\beta^{\flat}\wedge\gamma^{\flat})\left(\frac{1}{2}[W,W]\right).
		\]
	\end{enumerate}
	\end{prop}
	
We call $\big(\Omega^{\bullet}(M)[2],\mu_1,\mu_2,\mu_3\big)$ the \textbf{Koszul $\mathbf{L_{\infty}[1]}$-algebra} associated with $W$. If $W$ is a Poisson bivector field, this $L_{\infty}[1]$-algebra reduces to a dgL[1]a  $\big(\Omega^{\bullet}(M)[2],\mu_1,\mu_2\big)$. Applying the d\'{e}calage isomorphisms \cite[Rem.~A.2]{Alg}, we then recover the Koszul dgLa mentioned above.
	
\vspace{0.2cm}

An important feature of the Koszul $L_{\infty}[1]$-algebra $\big(\Omega^{\bullet}(M)[2],\mu_1,\mu_2,\mu_3\big)$ is the fact that it is homotopy abelian. In more detail, consider the second Koszul bracket associated with the contraction $\iota_{W}$, i.e.
\[
\mathcal{K}(\iota_{W})_{2}:S^{2}\big(\Omega^{\bullet}(M)[2]\big)\rightarrow\Omega^{\bullet}(M)[2]:\alpha\odot\beta\mapsto \iota_{W}(\alpha\wedge\beta)-\iota_{W}(\alpha)\wedge\beta-\alpha\wedge\iota_{W}(\beta).
\]
We extend $\mathcal{K}(\iota_{W})_{2}$ uniquely to a degree zero coderivation $R_{W}$ of the reduced symmetric coalgebra $\overline{S}\big(\Omega^{\bullet}(M)[2]\big)$. Since $R_{W}$ acts in a pronilpotent manner, it integrates to a coalgebra automorphism $e^{R_{W}}$ of $\overline{S}\big(\Omega^{\bullet}(M)[2]\big)$. By  \cite[Prop.~4.6]{Koszul}, this is in fact an $L_{\infty}[1]$-isomorphism.

\begin{prop}\label{prop:formality}
The Koszul $L_{\infty}[1]$-algebra $\big(\Omega^{\bullet}(M)[2],\mu_1,\mu_2,\mu_3\big)$ associated to a bivector field $W\in\mathfrak{X}^{2}(M)$ is homotopy abelian, via the $L_{\infty}[1]$-isomorphism
\[
e^{R_{W}}:\big(\Omega^{\bullet}(M)[2],\mu_1,\mu_2,\mu_3\big)\overset{\sim}{\longrightarrow} \big(\Omega^{\bullet}(M)[2],d\big).
\]
\end{prop}

For future use, we now establish two auxiliary results concerning the Taylor coefficients of the $L_{\infty}[1]$-morphism $e^{R_{W}}$.
The first one is about their action on one-forms and two-forms. 

\begin{prop}
	\label{prop:1.6-1.7-1.8}
	Let $\alpha_1,\alpha_2\in\Omega^{1}(M)$ and $\beta_1,\ldots,\beta_{k+1}\in\Omega^{2}(M)$ for $k\geq 0$.
	We then have
	\begin{align}
		\label{eq:prop:1.6-1.7-1.8:prop1.6}
		&\big(e^{R_{W}}\big)_{k+1}(\beta_1\odot\cdots\odot\beta_{k+1})^{\flat}=(-1)^k\sum_{\sigma\in S_{k+1}}\beta_{\sigma(1)}^{\flat}W^{\sharp}\beta_{\sigma(2)}^{\flat}W^{\sharp}\cdots\beta_{\sigma(k)}^{\flat}W^{\sharp}\beta_{\sigma(k+1)}^{\flat},\\
		\label{eq:prop:1.6-1.7-1.8:prop1.7}
		&\big(e^{R_{W}}\big)_{k+1}(\alpha_1\odot\beta_1\odot\cdots\odot\beta_k)=(-1)^{k}\left(\sum_{\sigma\in S_k}\beta_{\sigma(1)}^{\flat}W^{\sharp}\cdots\beta_{\sigma(k)}^{\flat}W^{\sharp}\right)(\alpha_1),\\
		\label{eq:prop:1.6-1.7-1.8:prop1.8}
		&\big(e^{R_W}\big)_{k+2}(\alpha_1\odot\alpha_2\odot\beta_1\odot\cdots\odot\beta_k)=(-1)^k\alpha_1 \left(W^\sharp\left(\sum_{\sigma\in S_k}\beta_{\sigma(1)}^{\flat}W^{\sharp}\cdots\beta_{\sigma(k)}^{\flat}W^{\sharp}\right)(\alpha_{2})\right),
	\end{align}
	where the summation over $\sigma\in S_k$ is replaced with $\text{Id}_{T^\ast M}$ when $k=0$.
\end{prop}

We note that Equation~\eqref{eq:prop:1.6-1.7-1.8:prop1.6} was claimed without proof in \cite[Thm.~4.2]{Gualtieri}.
Another important auxiliary result that will be used in this paper is the fact that the Taylor coefficients of $e^{R_{W}}$ satisfy certain compatibility relations with the wedge product of differential forms.

\begin{prop}\label{prop:morphism-derived-poisson}
	The Taylor coefficients of $e^{R_W}$ satisfy the derivation rule
	\begin{align*}
		&\scalemath{0.95}{\big(e^{R_W}\big)_{n+1}\big(\xi_1\odot\cdots\odot\xi_n\odot(\eta_1\wedge\eta_2)\big)}\\
		&\hspace{0.5cm}\scalemath{0.95}{=\sum_{i=0}^{n}\sum_{\sigma\in S_{(i,n-i)}}\pm_{\sigma}\big(e^{R_W}\big)_{i+1}(\xi_{\sigma(1)}\odot\cdots\odot \xi_{\sigma(i)}\odot \eta_1)\wedge \big(e^{R_W}\big)_{n-i+1}(\xi_{\sigma(i+1)}\odot\cdots\odot \xi_{\sigma(n)}\odot \eta_2)}.
	\end{align*}
	The sign $\pm_{\sigma}$ appearing in the formula above is the Koszul sign of the permutation
	\[
	(\xi_1,\ldots,\xi_n,\eta_1,\eta_2)\mapsto (\xi_{\sigma(1)},\ldots,\xi_{\sigma(i)},\eta_1,\xi_{\sigma(i+1)},\ldots,\xi_{\sigma(n)},\eta_2).
	\]
\end{prop}

Because Proposition~\ref{prop:1.6-1.7-1.8} is merely technical and Proposition~\ref{prop:morphism-derived-poisson} fits in the general framework of derived Poisson algebras and their morphisms, we will defer their proofs to Appendix~\ref{sec:derived-poisson} and Appendix~\ref{sec:auxiliary}.
Details are given there, not to disrupt the flow of the paper. 
	
\subsubsection{Parametrizing deformations of a presymplectic form}
Now let $\eta\in\text{Presym}^{k}(M)$ be a presymplectic form of rank $k$ with characteristic foliation $\mathcal{F}$. In order to construct the Koszul $L_{\infty}[1]$-algebra from Prop.~\ref{prop:koszul}, we need the data of a bivector field on $(M,\eta)$. This can be obtained by choosing a subbundle $G$ such that $TM=T\mathcal{F}\oplus G$. We can then define a bivector field $Z\in\Gamma(\wedge^{2}G)$ by $Z^{\sharp}:=-(\eta|_{G}^{\flat})^{-1}$. It turns out that the $L_{\infty}[1]$-algebra structure on $\Omega^{\bullet}(M)[2]$ associated with $Z$ can be restricted to $\Omega^{\bullet}_{hor}(M)[2]$, see \cite[Thm.~4.17]{Koszul}.
	
\begin{prop}\label{prop:koszul-pres}
Let $(M,\eta)$ be a presymplectic manifold with characteristic foliation $\mathcal{F}$. A choice of complement $TM=T\mathcal{F}\oplus G$ yields a bivector field $Z\in\Gamma(\wedge^{2}G)$ defined by $Z^{\sharp}:=-(\eta|_{G}^{\flat})^{-1}$. Then $\Omega^{\bullet}_{hor}(M)[2]$ inherits an $L_{\infty}[1]$-algebra structure with structure maps:
\begin{enumerate}[i)]
	\item The unary bracket $\mu_1$ is given by
	\[
	\mu_1(\alpha)=d\alpha.
	\]
	\item The binary bracket $\mu_2$ is given by 
	\[
	\mu_2(\alpha\odot\beta)=(-1)^{|\alpha|}[\alpha,\beta]_{Z}.
	\]
	\item The ternary bracket $\mu_3$ is given by
	\[
	\mu_{3}(\alpha\odot\beta\odot\gamma)=(-1)^{|\beta|+1}(\alpha^{\flat}\wedge\beta^{\flat}\wedge\gamma^{\flat})\left(\frac{1}{2}[Z,Z]\right).
	\]
\end{enumerate}
\end{prop}

We call $\big(\Omega^{\bullet}_{hor}(M)[2],\mu_1,\mu_2,\mu_3\big)$ the \textbf{Koszul $\mathbf{L_{\infty}[1]}$-algebra} of the presymplectic manifold $(M,\eta)$. It reduces to a dgL[1]a when $Z$ is a Poisson bivector field. This happens exactly when the chosen complement $G$ is involutive. It was shown in \cite[Thm.~4.19]{Koszul} that the Koszul $L_{\infty}[1]$-algebra  $\big(\Omega^{\bullet}_{hor}(M)[2],\mu_1,\mu_2,\mu_3\big)$ governs the deformation problem of the presymplectic form $\eta$, in the following sense. Let $I_{Z}$ be the $\mathcal{C}^{0}$-neighborhood of $M\subset\wedge^{2}T^{*}M$ consisting of those bilinear forms $\beta$ such that 
$
\text{Id}_{TM}+Z^{\sharp}\beta^{\flat}:TM\rightarrow TM
$
is invertible.
	
\begin{prop}\label{prop:parametrize-presymplectic}
Assume the setup described in Prop.~\ref{prop:koszul-pres}. There is a bijection between:
\begin{enumerate}[i)]
	\item Small Maurer-Cartan elements $\beta$ of $\big(\Omega^{\bullet}_{hor}(M)[2],\mu_1,\mu_2,\mu_3\big)$, i.e. 
	\[
	\beta\in I_{Z}\ \ \text{such that}\ \ \mu_1(\beta)+\frac{1}{2}\mu_2(\beta\odot\beta)+\frac{1}{6}\mu_3(\beta\odot\beta\odot\beta)=0,
	\]
	\item Presymplectic forms $\eta_{\beta}\in\text{Presym}^{k}(M)$ near $\eta$, in the sense that $\ker\eta_{\beta}\pitchfork G$.
\end{enumerate}
Explicitly, the  presymplectic form $\eta_{\beta}$ is determined by
$
(\eta_{\beta})^{\flat}=\eta^{\flat}+\beta^{\flat}(\text{Id}_{TM}+Z^{\sharp}\beta^{\flat})^{-1}.
$
\end{prop}
\begin{remark}\label{rem:F}
Let us denote by $F:I_{Z}\rightarrow\Omega^{2}(M)$ the map determined by
\[
\big(F(\beta)\big)^{\flat}=\beta^{\flat}(\text{Id}_{TM}+Z^{\sharp}\beta^{\flat})^{-1}.
\] 
It was shown in \cite[Rem.~3.2]{Koszul} that $F:I_{Z}\rightarrow I_{-Z}$ is a bijection, with inverse given by
\begin{equation}\label{eq:inverse}
\big(F^{-1}(\alpha)\big)^{\flat}=\alpha^{\flat}(\text{Id}_{TM}-Z^{\sharp}\alpha^{\flat})^{-1}.
\end{equation}
The correspondence in Prop.~\ref{prop:parametrize-presymplectic} is then given by
\[
I_Z\cap MC\big(\Omega^{\bullet}_{hor}(M)[2],\mu_1,\mu_2,\mu_3\big)\overset{\sim}{\longrightarrow}\{\eta'\in\text{Presym}^{k}(M):\ker(\eta')\pitchfork G\}:\beta\mapsto \eta+F(\beta).
\]
\end{remark}

\subsection{Background on deformations of coisotropic submanifolds}
This subsection is devoted to coisotropic submanifolds in symplectic geometry, which are intimately linked with presymplectic forms. We mainly focus on deformation theory of coisotropic submanifolds.

\vspace{0.2cm}
Let $C$ be a submanifold of a symplectic manifold $(M,\omega)$. Denote by $TC^{\omega}$ its symplectic orthogonal, which is defined by
$
TC^{\omega}:=\{v\in TM|_{C}:\ \omega(v,w)=0\ \ \forall w\in TC\}.
$

\begin{defi}
We say that the submanifold $C\subset(M,\omega)$ is \textbf{coisotropic} if $TC^{\omega}\subset TC$.
\end{defi}

Coisotropic submanifolds arise in various situations. We now recall a few of them.
\begin{enumerate}[i)]
\item A first class of examples consists of Lagrangian submanifolds, i.e. those submanifolds $i:C^{n}\hookrightarrow(M^{2n},\omega)$ for which the pullback $i^{*}\omega\in\Omega^{2}(C)$ vanishes.
\item Any hypersurface $C^{2n-1}\subset(M^{2n},\omega)$ is automatically coisotropic.
\item Assume that we have a Hamiltonian Lie group action $G\curvearrowright(M,\omega)$ with moment map $J:M\rightarrow\mathfrak{g}^{*}$. If $0$ is a regular value of $J$, then $J^{-1}(0)\subset(M,\omega)$ is  coisotropic.
\end{enumerate}

There is a tight relationship between coisotropic submanifolds and presymplectic forms. On one hand, a coisotropic submanifold $C\subset(M,\omega)$ inherits a presymplectic form. In fact, we have the following alternative characterization of coisotropic submanifolds \cite[Lemma~1.2]{fixed-fol}.

\begin{lemma}
	Let $C^{k}\subset(M^{2n},\omega)$ be any submanifold. The following are equivalent:
	\begin{enumerate}[i)]
		\item $C^{k}\subset(M^{2n},\omega)$ is coisotropic.
		\item The pullback $\omega_{C}\in\Omega^{2}(C)$ is presymplectic of rank $2(k-n)$.
	\end{enumerate}
\end{lemma}

In particular, a coisotropic submanifold $C\subset(M,\omega)$  carries a foliation $\mathcal{F}$ with tangent distribution $T\mathcal{F}=\ker\omega_{C}=TC^{\omega}$. We call $\mathcal{F}$ the \textbf{characteristic foliation} of $C\subset(M,\omega)$. 

\vspace{0.2cm}

On the other hand, a result by Gotay \cite{gotay} states that any presymplectic manifold $(C,\eta)$ can be embedded coisotropically into a symplectic manifold whose germ around $C$ is unique. This symplectic manifold is constructed as follows. Fix a complement $G$ to the characteristic foliation $\mathcal{F}$ of $(C,\eta)$, so that $TC=T\mathcal{F}\oplus G$. This yields an inclusion $j:T^{*}\mathcal{F}\hookrightarrow T^{*}C$. On the total space of the vector bundle $p:T^{*}\mathcal{F}\rightarrow C$, we can then define a two-form
\[
\Omega_{G}:= p^{*}\eta+j^{*}\omega_{can},
\]
where $\omega_{can}$ is the canonical symplectic form on the cotangent bundle $T^{*}C$. It turns out that $\Omega_G$ is non-degenerate along $C$, hence it is symplectic on a neighborhood $U$ of the zero section $C\subset T^{*}\mathcal{F}$. Moreover, $C\subset(U,\Omega_G)$ is coisotropic and the pullback of $\Omega_G$ to $C$ is precisely $\eta$. We call $(U,\Omega_G)$ the \textbf{Gotay local model} of the presymplectic manifold $(C,\eta)$.
Gotay proved that any symplectic manifold $(M,\omega)$ into which $(C,\eta)$ embeds coisotropically such that $\eta=\omega_C$ is locally symplectomorphic with the Gotay local model $(U,\Omega_G)$, see \cite{gotay}.

\begin{prop}\label{prop:gotay}
If $C\subset(M,\omega)$ is a coisotropic submanifold, then a neighborhood of $C$ in $(M,\omega)$ is symplectomorphic with a neighborhood of $C$ in the Gotay local model $(U,\Omega_G)$. This symplectomorphism can be chosen such that it restricts to the identity map on $C$.
\end{prop}

The normal form provided by Gotay's theorem can be used to study deformations of the coisotropic submanifold $C\subset(M,\omega)$. Indeed, Prop.~\ref{prop:gotay} implies that studying $\mathcal{C}^{1}$-small deformations of $C\subset(M,\omega)$ amounts to studying small sections of the local model $(U,\Omega_G)$ whose graph is coisotropic. It turns out that such sections are cut out by a highly non-linear equation, which is in fact the Maurer-Cartan equation of a certain $L_{\infty}[1]$-algebra. The latter was first described by Oh-Park in \cite{oh-park}. Here we recall an alternative description in terms of higher derived brackets due to Cattaneo-Felder \cite{cattaneo-felder}. We first introduce some notation.
\begin{itemize}
	\item We let $\Pi_G:=-\Omega_G^{-1}$ denote the Poisson structure corresponding with $\Omega_G$.
	\item We denote by $P:\mathfrak{X}^{\bullet}(U)\rightarrow\Gamma(\wedge^{\bullet}T^{*}\mathcal{F})$ the map which first restricts multivector fields to $C$ and then applies the vertical projection $\Gamma(\wedge^{\bullet}T(T^{*}\mathcal{F})|_{C})\rightarrow\Gamma(\wedge^{\bullet}T^{*}\mathcal{F})$ coming from the splitting $T(T^{*}\mathcal{F})|_{C}=TC\oplus T^{*}\mathcal{F}$.
\end{itemize}

\begin{prop}\label{prop:cattaneo-felder}
Let $C\subset(M,\omega)$ be coisotropic with Gotay local model $(U,\Omega_G)$. Then the graded vector space $\Omega^{\bullet}(\mathcal{F})[1]$ acquires an $L_{\infty}[1]$-algebra structure with multibrackets
\[
\lambda_k(\xi_1\odot\cdots\odot\xi_k)=P\left([[\cdots[\Pi_G,\xi_1],\cdots,\xi_{k-1}],\xi_k]\right).
\]
Here we consider the sections $\xi_i\in\Gamma(\wedge^{\bullet}T^{*}\mathcal{F})$ as vertical, fiberwise constant multivector fields on $U\subset T^{*}\mathcal{F}$ and the bracket $[-,-]$ is the Schouten-Nijenhuis bracket of multivector fields.
\end{prop}

If the complement $G$ is involutive then the multibrackets $\lambda_k$ vanish for $k\geq 3$, see \cite[Thm.~9.3]{oh-park} or \cite[Prop.~5.3]{equivalences}. Hence the $L_{\infty}[1]$-algebra $\big(\Omega^{\bullet}(\mathcal{F})[1],\{\lambda_k\}\big)$ reduces to a dgL[1]a.

\begin{remark}\label{rem:v-data}
The $L_{\infty}[1]$-algebra $\big(\Omega^{\bullet}(\mathcal{F})[1],\{\lambda_k\}\big)$ introduced above arises from Voronov's derived bracket construction, which is recalled in Prop.~\ref{prop:voronov}. The input for this construction consists of a V-data, see Def.~\ref{def:v-data}. The relevant V-data in this case is given by the following.
\begin{enumerate}[i)]
\item The graded Lie algebra is the shifted space of multivector fields $\big(\mathfrak{X}^{\bullet}(U)[1],[-,-]\big)$.
\item The abelian Lie subalgebra is $\Omega^{\bullet}(\mathcal{F})[1]\subset\big(\mathfrak{X}^{\bullet}(U)[1],[-,-]\big)$, where we view elements of $\Gamma(\wedge^{\bullet}T^{*}\mathcal{F})$ as vertical, fiberwise constant multivector fields on $U$.
\item The projection is the map $P:\mathfrak{X}^{\bullet}(U)[1]\rightarrow\Omega^{\bullet}(\mathcal{F})[1]$ described above.  Note that $\ker(P)$ consists of exactly those multivector fields $Q\in\mathfrak{X}^{\bullet}(U)$ for which
\[
\{I_C,\ldots,I_C\}_{Q}\subset I_C.
\]
Here $I_C\subset C^{\infty}(U)$ denotes the vanishing ideal of $C$ and $\{-,\ldots,-\}_Q$ is the alternating multiderivation of $C^{\infty}(U)$ corresponding with $Q$, see \cite[Prop.~2.1]{lectures}.
Using the characterisation \cite[Def.~2.3]{lectures} of the Schouten-Nijenhuis bracket, it is clear from this description that $\ker(P)\subset\big(\mathfrak{X}^{\bullet}(U)[1],[-,-]\big)$ is a graded Lie subalgebra.
\item The degree $1$ derivation of $\big(\mathfrak{X}^{\bullet}(U)[1],[-,-]\big)$ is the inner derivation $[\Pi_G,-]$. It squares to zero because $\Pi_G$ is a Poisson structure, see \cite[Ex.~9.12]{lectures}. Note that $[\Pi_G,-]$ preserves $\ker(P)$ because $\Pi_G\in\ker(P)$. This in turn holds because $\{I_C,I_C\}_{\Pi_G}\subset I_C$, which is an alternative way of expressing that $C\subset(U,\Pi_G)$ is coisotropic \cite[Prop.~8.55]{lectures}.
\end{enumerate}
\end{remark}

While the work \cite{oh-park} of Oh-Park  only addresses formal coisotropic deformations of $C$, it was shown by Sch\"{a}tz-Zambon in \cite{fiberwise} that the $L_{\infty}[1]$-algebra $\big(\Omega^{\bullet}(\mathcal{F})[1],\{\lambda_k\}\big)$ actually governs the smooth coisotropic deformation problem of $C$, in a sense that we will now make precise. Recall that the Maurer-Cartan series of $\alpha\in\Gamma(T^{*}\mathcal{F})$ is given by the infinite sum
\[
MC(\alpha):=\sum_{k\geq 1}\frac{1}{k!}\lambda_{k}(\alpha\odot\cdots\odot\alpha).
\]

\begin{prop}\label{prop:def-coiso}
	Let $C\subset(M,\omega)$ be coisotropic with Gotay local model $(U,\Omega_G)$. Given a section $\alpha\in\Gamma(T^{*}\mathcal{F})$ for which $\text{Graph}(-\alpha)$ is contained in $U$, the Maurer-Cartan series $MC(\alpha)$ is pointwise convergent. For such $\alpha\in\Gamma(T^{*}\mathcal{F})$, the following are equivalent:
	\begin{enumerate}
		\item $\text{Graph}(-\alpha)$ is a coisotropic submanifold of $(U,\Omega_G)$,
		\item The Maurer-Cartan series $MC(\alpha)$ converges to zero.
	\end{enumerate} 
\end{prop}

For future reference, we will also recall some auxiliary results concerning the Gotay local model $(U,\Pi_G)$ associated with the presymplectic manifold $(C,\eta)$. First, we will analyse the Poisson structure $\Pi_G$ along the zero section $C\subset T^{*}\mathcal{F}$. Recall that we have a direct sum 
\[
T(T^{*}\mathcal{F})|_{C}=TC\oplus T^{*}\mathcal{F}=(T\mathcal{F}\oplus G)\oplus T^{*}\mathcal{F}.
\]
The proof of \cite[Prop.~4.12]{fixed-fol} describes how the restriction $\Pi_{G}|_{C}$ decomposes with respect to this direct sum. Recall that we have a bivector field $Z\in\Gamma(\wedge^{2}G)$ on $C$ which is determined by setting $Z^{\sharp}:=-\big(\eta|_{G}^{\flat}\big)^{-1}$. It turns out that
\begin{equation}\label{eq:pi}
\Pi_{G}|_{C}=Z+\Pi_{mix}\in\Gamma(\wedge^{2}G)\oplus\Gamma(T\mathcal{F}\otimes T^{*}\mathcal{F}).
\end{equation}
Although we have $p_{*}(\Pi_{G}|_{C})=Z$, in general the bivector field $\Pi_G\in\mathfrak{X}^{2}(U)$ is not projectable under $p:U\rightarrow C$. In fact, this happens exactly when the chosen complement $G$ is involutive.
This is a consequence of results that were obtained in \cite{equivalences} and which we now turn to explain. We first introduce the notion of partial Ehresmann connection, following \cite[Def.~5.5]{equivalences}.

\begin{defi}
Let $D$ be an involutive distribution on $C$. Suppose that $p:U\rightarrow C$ a surjective submersion. A \textbf{partial Ehresmann connection} on $U$ is a choice of complementary subbundle $G$ to $D$ and a subbundle $G^{\sharp}$ of $TU$ such that
\[
d_{x}p:G_{x}^{\sharp}\overset{\sim}{\longrightarrow}G_{p(x)}\hspace{1cm}\forall x\in U.
\]
\end{defi}

It was shown in \cite[Lemma~5.7]{equivalences} that the Gotay local model of a presymplectic manifold carries a partial Ehresmann connection, which is obtained as follows. 

\begin{lemma}\label{lem:partial-Ehresmann}
Let $(C,\eta)$ be a presymplectic manifold with characteristic foliation $\mathcal{F}$. Pick a complement $G$ to  $T\mathcal{F}$ and let $p:(U,\Omega_G)\rightarrow C$ be the associated Gotay local model. Then
\begin{equation}\label{eq:ehresmann}
G^{\sharp}:=\big((dp)^{-1}(T\mathcal{F})\big)^{\Omega_G}\subset TU
\end{equation}
along with the chosen complement $G\subset TC$ define a partial Ehresmann connection on $U$.
\end{lemma}

We can now show that the Gotay local model $(U,\Pi_G)$ associated with an involutive complementary distribution $G$ has particularly nice geometric properties.

\begin{lemma}\label{lem:project}
Let $(C,\eta)$ be a presymplectic manifold with characteristic foliation $\mathcal{F}$. Pick a distribution $G$ complementary to  $T\mathcal{F}$ and let $p:(U,\Pi_G)\rightarrow C$ denote the associated Gotay local model. Then the following are equivalent:
\begin{enumerate}
	\item $G$ is involutive.
	\item $Z\in\Gamma(\wedge^{2}G)$ is a Poisson bivector field and $p:(U,\Pi_G)\rightarrow (C,Z)$ is a Poisson map.
\end{enumerate}
\end{lemma}
\begin{proof}
First assume that $G$ is involutive, hence it integrates to a foliation $\mathcal{G}$. Because the pullback of $\eta$ to every leaf of $\mathcal{G}$ is symplectic, we obtain a symplectic foliation $(\mathcal{G},\eta|_{G\times G})$. Its associated regular Poisson structure is precisely the bivector field $Z\in\Gamma(\wedge^{2}G)$. To check that the projection $p:(U,\Pi_G)\rightarrow (C,Z)$ is a Poisson map, we use the partial Ehresmann connection $G^{\sharp}$ introduced in \eqref{eq:ehresmann}. It was shown in \cite[Prop.~5.9]{equivalences} that we have the relation
\begin{equation}\label{eq:hamiltonians}
X_{p^{*}f}^{\Pi_G}=P\big(X_{p^{*}f}^{\Pi_G}\big)+\big(X_{f}^{Z}\big)^{hor}\hspace{0.5cm}\text{for}\ f\in C^{\infty}(C).
\end{equation}
We explain the terms appearing in this formula.
\begin{itemize}
\item $X_{p^{*}f}^{\Pi_G}$ is the Hamiltonian vector field of $p^{*}f\in C^{\infty}(U)$ for the Poisson structure $\Pi_G$.
\item $P\big(X_{p^{*}f}^{\Pi_G}\big)$ is the vertical, fiberwise constant vector field on $U$ defined by the vertical component of $X_{p^{*}f}^{\Pi_G}$ along the zero section $C$.
\item $X_{f}^{Z}$ is the Hamiltonian vector field of $f\in C^{\infty}(C)$ for the Poisson structure $Z$. Note that $X_{f}^{Z}\in\Gamma(G)$, hence it has a well-defined horizontal lift $\big(X_{f}^{Z}\big)^{hor}\in\Gamma(G^{\sharp})$.
\end{itemize}
The relation \eqref{eq:hamiltonians} implies that the Hamiltonian vector field $X_{p^{*}f}^{\Pi_G}$ is $p$-related with the Hamiltonian vector field $X_{f}^{Z}$. Hence $p:(U,\Pi_G)\rightarrow (C,Z)$ is a Poisson map, see \cite[Prop.~2.16]{lectures}. 

Conversely, if $Z\in\Gamma(\wedge^{2}G)$ is Poisson then $G$ is involutive. This follows from the fact that $G$ is the image of $Z^{\sharp}:\Omega^{1}(C)\rightarrow\mathfrak{X}(C)$ and that $Z^{\sharp}:\big(\Omega^{1}(C),[-,-]_{Z}\big)\rightarrow \big(\mathfrak{X}(C),[-,-]\big)$ preserves brackets as a consequence of the Poisson condition \cite[Prop.~2.11]{lectures}.
\end{proof}

\begin{remark}
We add some extra comments concerning Lemma~\ref{lem:project}.
\begin{enumerate}[i)]
	\item We give an alternative argument to show that involutivity of $G$ is equivalent with $Z$ being Poisson. On one hand, we can measure involutivity of $G$ by means of its curvature form $F\in\Gamma(\wedge^{2}G^{*}\otimes T\mathcal{F})$ which is defined by \cite[Def.~4.1]{oh-park}
	\[
	F(Y_1,Y_2)=\text{pr}_{T\mathcal{F}}[Y_1,Y_2],\hspace{0.5cm}Y_1,Y_2\in\Gamma(G).
	\]
	On the other hand, the Poisson condition for the bivector field $Z$ is measured by the trivector field $[Z,Z]\in\mathfrak{X}^{3}(C)$. It was shown in \cite[Rem.~2.7]{Koszul} and \cite[Lemma~2.8]{Koszul} that in fact $[Z,Z]\in\Gamma(\wedge^{2}G\otimes T\mathcal{F})\subset\mathfrak{X}^{3}(C)$. We claim that $F$ and $[Z,Z]$ are related via
	\begin{equation}\label{eq:curvature}
	\big(\wedge^{2}Z^{\sharp}\otimes\text{Id}\big)(F)=\frac{1}{2}[Z,Z].
	\end{equation}
	To prove the claim, we use that for any $W\in\mathfrak{X}^{2}(C)$ and $\alpha_1,\alpha_2\in\Omega^{1}(C)$ we have 
	\begin{equation}\label{eq:marco}
	[W^{\sharp}(\alpha_1),W^{\sharp}(\alpha_2)]=W^{\sharp}\big([\alpha_1,\alpha_2]_{W}\big)+\frac{1}{2}\iota_{\alpha_2}\iota_{\alpha_1}[W,W].
	\end{equation}
	See \cite[Lemma~2.6]{Koszul} for a proof of this fact. It follows that for $\eta_1,\eta_2\in\Gamma(G^{*})$ we have
	\begin{align*}
	\big(\big(\wedge^{2}Z^{\sharp}\otimes\text{Id}\big)(F)\big)(\eta_1,\eta_2)&=F(Z^{\sharp}(\eta_1),Z^{\sharp}(\eta_2))\\
	&=\text{pr}_{T\mathcal{F}}[Z^{\sharp}(\eta_1),Z^{\sharp}(\eta_2)]\\
	&=\frac{1}{2}\iota_{\eta_2}\iota_{\eta_1}[Z,Z],
	\end{align*}
	using equation \eqref{eq:marco} in the last equality. This shows that the relation \eqref{eq:curvature} holds. Because $Z^{\sharp}:G^{*}\rightarrow G$ is an isomorphism, we get that $F$ vanishes exactly when $[Z,Z]$ vanishes.
	\item Lemma~\ref{lem:project} is consistent with Libermann's theorem \cite[Thm.~6.27]{lectures}. In more detail, let $p:(U,\Omega_G)\rightarrow C$ be the Gotay local model for some choice of complement $G$. Shrinking the neighborhood $U$ if necessary, we may assume that the fibers of $p$ are connected. Libermann's theorem states that the following are equivalent:
	\begin{itemize}
	\item There exists a Poisson structure $\Pi_{base}$ on $C$ such that $p_{*}\Pi_G=\Pi_{base}$.
	\item The symplectic orthogonal of the $p$-fibers $(\ker dp)^{\Omega_G}$ is involutive.
	\end{itemize}
	Because of the decomposition \eqref{eq:pi}, the Poisson structure $\Pi_{base}$ on $C$  necessarily agrees with the bivector field $Z\in\Gamma(\wedge^{2}G)$. Hence, the first bullet point is equivalent to saying that $Z\in\Gamma(\wedge^{2}G)$ is Poisson and $p:(U,\Pi_G)\rightarrow (C,Z)$ is a Poisson map. On the other hand, according to \cite[Lemma~5.7]{equivalences} the symplectic orthogonal of the $p$-fibers $(\ker dp)^{\Omega_G}$ coincides with $(dp)^{-1}(G)$. Involutivity of the latter is equivalent with involutivity of $G$. Hence, by applying Libermann's theorem to $p:(U,\Omega_G)\rightarrow C$, we recover Lemma~\ref{lem:project}. 
\end{enumerate}
\end{remark}

\subsection{A map at the level of Maurer-Cartan elements}\label{subsec:maurer-cartan}
In this subsection, we recall that small deformations of a coisotropic submanifold $C\subset(M,\omega)$ induce small deformations of its presymplectic form $\omega_{C}\in\Omega^{2}(C)$. This geometric observation is the main source of motivation for the present paper. It is equivalent to saying that there is a map at the level of Maurer-Cartan elements between the $L_{\infty}[1]$-algebra of a coisotropic submanifold $C$ and the $L_{\infty}[1]$-algebra of its presymplectic form $\omega_C$. It makes sense to ask whether this map is induced by an $L_{\infty}[1]$-morphism. In this paper, we provide a positive answer to this question.

\vspace{0.2cm}
From now on, let $C^{k}\subset(M^{2n},\omega)$ be a coisotropic submanifold with induced presymplectic form $\omega_C\in\text{Presym}^{2(k-n)}(C)$. Fix a distribution $G$ complementary to the characteristic foliation $\mathcal{F}$ and let $(U,\Omega_G)$ be the associated Gotay local model. Shrinking $U\subset T^{*}\mathcal{F}$ if necessary, we can make sure that $U$ is invariant under fiberwise multiplication by $-1$. The choice of complement $G$ allows us to define a bivector field $Z\in\Gamma(\wedge^{2}G)$ by $Z^{\sharp}:=-(\eta|_{G}^{\flat})^{-1}$.
Recall that the decomposition $TC=T\mathcal{F}\oplus G$ induces a bi-grading on $\Omega(C)$, namely
\[
\Omega^{k}(C)=\bigoplus_{u+v=k}\Omega^{u,v}(C),
\]
where
\[
\Omega^{u,v}(C):=\Gamma(\wedge^{u}G^{*}\otimes\wedge^{v}T^{*}\mathcal{F}).
\]
The de Rham differential splits into a sum of bi-homogeneous components 
\begin{equation}\label{eq:components}
	d=d_{0,1}+d_{1,0}+d_{2,-1},
\end{equation}
where the subscript $(i,j)$ indicates the bi-degree of $d_{i,j}$. Note that the component $d_{2,-1}$ vanishes exactly when the complement $G$ is involutive. Explicit formulae for the $d_{i,j}$ can be found in \cite[Chapter 4]{tondeur}. Throughout this paper, we will tacitly use the inclusions 
\[
\Omega^{\bullet}(\mathcal{F})=\Omega^{0,\bullet}(C)\subset\Omega^{\bullet}(C)
\]
which allow us to apply operations like the de Rham differential to elements of $\Omega^{\bullet}(\mathcal{F})$. The following result is a useful observation which can be found in \cite[Prop.~1.4]{fixed-fol} and \cite[Cor.~3.2]{oh-park}. This result can be considered as the main source of motivation for the present paper.

\begin{lemma}\label{lem:coiso-pres}
	Let $C^k\subset(M^{2n},\omega)$ be coisotropic with Gotay local model $(U,\Omega_{G})$. For any section $\alpha\in\Gamma(T^{*}\mathcal{F})$ such that $\text{Graph}(\alpha)$ lies in $U$, we have that
\[
\alpha^{*}\Omega_G=\omega_C-d\alpha.
\]
As a consequence, the following statements are equivalent:
\begin{enumerate}
	\item $\text{Graph}(\alpha)\subset(U,\Omega_{G})$ is coisotropic.
	\item $\omega_C-d\alpha\in\text{Presym}^{2(k-n)}(C)$.
\end{enumerate}
\end{lemma}

This shows that a coisotropic deformation of $C$ induces a deformation of the presymplectic form $\omega_C$. According to Prop.~\ref{prop:def-coiso} and Prop.~\ref{prop:parametrize-presymplectic}, this means that at the algebraic level there is a map between Maurer-Cartan elements of $\big(\Omega^{\bullet}(\mathcal{F})[1],\{\lambda_k\}\big)$ and Maurer-Cartan elements of $\big(\Omega^{\bullet}_{hor}(C)[2],\mu_1,\mu_2,\mu_3\big)$. To describe the latter, we need to check when $\ker(\omega_C-d\alpha)\pitchfork G$.

\begin{lemma}
Let $\alpha\in\Gamma(T^{*}\mathcal{F})$ be such that $\text{Graph}(\alpha)\subset(U,\Omega_{G})$ is coisotropic. Then
\[  
\ker(\omega_C-d\alpha)\pitchfork G\ \Leftrightarrow \ \text{Id}+ Z^{\sharp}(d_{2,-1}\alpha)^{\flat}:G\rightarrow G\  \text{is invertible}.
\]
\end{lemma}
\begin{proof}
Recall from Prop.~\ref{prop:parametrize-presymplectic} and Rem.~\ref{rem:F} that deformations of  $\omega_C$ are parametrized by 
\begin{align*}
I_Z\cap MC\big(\Omega^{\bullet}_{hor}(C)[2],\mu_1,\mu_2,\mu_3\big)&\overset{\sim}{\longrightarrow}\{\eta\in\text{Presym}^{2(k-n)}(C):\ker(\eta)\pitchfork G\}:\\
\beta&\longmapsto \omega_C+F(\beta).
\end{align*}
It follows that $\ker(\omega_C-d\alpha)\pitchfork G$ exactly when $\omega_C-d\alpha\in\text{Presym}^{2(k-n)}(C)$ is contained in the image of this parametrization. Since $F:I_{Z}\rightarrow I_{-Z}$ is a bijection, this happens exactly when $-d\alpha\in I_{-Z}$. In other words, the map $\text{Id}+ Z^{\sharp}(d\alpha)^{\flat}:TC\rightarrow TC$ needs to be invertible. This in turn is equivalent with the map $\text{Id}+ Z^{\sharp}(d_{2,-1}\alpha)^{\flat}:G\rightarrow G$ being invertible. Indeed, if we write the endomorphism $\text{Id}+Z^{\sharp}(d\alpha)^{\flat}:TC\rightarrow TC$ as a block matrix with respect to the direct sum $TC=T\mathcal{F}\oplus G$, we obtain
\begin{equation}\label{eq:matrix1}
\begin{blockarray}{ccc}
& T\mathcal{F} & G \\
\begin{block}{c(cc)}
T\mathcal{F} & \text{Id} & 0 \\
G & \ast &  \text{Id}+ Z^{\sharp}(d_{2,-1}\alpha)^{\flat}\\
\end{block}
\end{blockarray}~.\qedhere
\vspace{-0.2cm}
\end{equation}
\end{proof}

Invertibility of the map $\text{Id}+ Z^{\sharp}(d_{2,-1}\alpha)^{\flat}:G\rightarrow G$ is guaranteed when $d_{2,-1}\alpha$ is $\mathcal{C}^{0}$-small. Since $d_{2,-1}$ is a differential operator of order zero \cite[Lemma~1.1]{Alvarez}, this can be achieved by making $\alpha\in\Gamma(T^{*}\mathcal{F})$ sufficiently $\mathcal{C}^{0}$-small. It follows that the subset $\mathcal{O}$ defined by
\[
\mathcal{O}:=\left\{\alpha\in\Gamma(T^{*}\mathcal{F}):\ \text{Graph}(\alpha)\subset U\ \ \text{and}\ \ \text{Id}- Z^{\sharp}(d_{2,-1}\alpha)^{\flat}:G\rightarrow G\  \text{is invertible}\right\}
\]
is a $\mathcal{C}^{0}$-open neighborhood of the zero section in $\Gamma(T^{*}\mathcal{F})$. We can conclude the following.

\begin{cor}\label{cor:G}
We have a commutative diagram
\[
\hspace{-0.8cm}
\begin{tikzcd}
&\hspace{-1.5cm}MC\big(\Omega^{\bullet}(\mathcal{F})[1],\{\lambda_k\}\big)\cap\mathcal{O}\arrow[r,"\alpha\mapsto -\alpha",{xshift=-17pt}, shorten >=3.2ex,shorten <=3.2ex]\arrow[d,dashed,"\widetilde{\morph}",swap] &\hspace{-1.2cm}\{\alpha\in\Gamma(T^{*}\mathcal{F}): \text{Graph}(\alpha)\subset(U,\Omega_G)\ \text{coisotropic}\}\cap(-\mathcal{O})\arrow[d,"\alpha\mapsto\omega_C-d\alpha"] \\
&MC\big(\Omega^{\bullet}_{hor}(C)[2],\mu_1,\mu_2,\mu_3\big)\cap I_{Z}\arrow[r,"\beta\mapsto\omega_C+F(\beta)",swap] &\{\eta\in\text{Presym}^{2(k-n)}(C):\ker(\eta)\pitchfork G\}
\end{tikzcd}.
\]
The dashed arrow in the above diagram is the map
\[
\widetilde{\morph}\colon MC\big(\Omega^{\bullet}(\mathcal{F})[1],\{\lambda_k\}\big)\cap\mathcal{O}\rightarrow MC\big(\Omega^{\bullet}_{hor}(C)[2],\mu_1,\mu_2,\mu_3\big)\cap I_{Z}:\alpha\mapsto\big(\mu(\alpha),\sigma(\alpha)\big),
\]
where the horizontal two-form $\big(\mu(\alpha),\sigma(\alpha)\big)\in\Gamma(G^{*}\otimes T^{*}\mathcal{F})\oplus\Gamma(\wedge^{2}G^{*})$ is given by
\[
\begin{cases}
\mu(\alpha)^{\flat}=(d_{1,0}\alpha)^{\flat}\big(\text{Id}-Z^{\sharp}(d_{2,-1}\alpha)^{\flat}\big)^{-1}\\
\sigma(\alpha)^{\flat}=(d_{2,-1}\alpha)^{\flat}\big(\text{Id}-Z^{\sharp}(d_{2,-1}\alpha)^{\flat}\big)^{-1}
\end{cases}.
\]
\end{cor}

\begin{proof}
For $\alpha\in MC\big(\Omega^{\bullet}(\mathcal{F})[1],\{\lambda_k\}\big)\cap\mathcal{O}$, we necessarily have that $\widetilde{\morph}(\alpha)=F^{-1}(d\alpha)$. Using equation \eqref{eq:inverse}, we therefore obtain
\begin{equation}
	\label{eq:G}
	\widetilde{\morph}(\alpha)^{\flat}=(d\alpha)^{\flat}\big(\text{Id}-Z^{\sharp}(d\alpha)^{\flat}\big)^{-1}.
\end{equation}
We will now express the bundle map $\widetilde{\morph}(\alpha)^{\flat}:TC\rightarrow T^{*}C$ as a block matrix with respect to the direct sums $TC=T\mathcal{F}\oplus G$ and $T^{*}C=T^{*}\mathcal{F}\oplus G^{*}$. To do so, we will use the identification
\[
\tau:\Gamma(G^{*}\otimes\wedge^{k}T^{*}\mathcal{F})\rightarrow\Gamma(\wedge^{k}T^{*}\mathcal{F}\otimes G^{*})
\] 
determined by
\[
\langle \tau(\eta)(V_1,\ldots,V_k),Y\rangle=\langle\eta(Y),V_1\wedge\cdots\wedge V_k\rangle.
\]
\begin{enumerate}[i)]
\item We first consider the bundle map $(d\alpha)^{\flat}:TC\rightarrow T^{*}C$. Its matrix representation is
\begin{equation}\label{eq:matrix2}
\begin{blockarray}{ccc}
	& T\mathcal{F} & G \\
	\begin{block}{c(cc)}
		T^{*}\mathcal{F} & (d_{\mathcal{F}}\alpha)^{\flat} & (d_{1,0}\alpha)^{\flat} \\
		G^{*} & -\tau(d_{1,0}\alpha)^{\flat} &  (d_{2,-1}\alpha)^{\flat}\\
	\end{block}
\end{blockarray}~.
\vspace{-0.2cm}
\end{equation}
To justify the bottom left entry, note that for $V\in\Gamma(T\mathcal{F})$ and $W\in\Gamma(G)$ we have
\[
\big\langle (d\alpha)^{\flat}(V),W\big\rangle=-d_{1,0}\alpha(W,V)=-\big\langle \tau(d_{1,0}\alpha)^{\flat}(V),W\big\rangle.
\]
\item We now consider the endomorphism $\text{Id}-Z^{\sharp}(d\alpha)^{\flat}:TC\rightarrow TC$. Keeping in mind the matrix representations \eqref{eq:matrix1} and \eqref{eq:matrix2}, we obtain
\[
\begin{blockarray}{ccc}
	& T\mathcal{F} & G \\
	\begin{block}{c(cc)}
		T\mathcal{F} & \text{Id} & 0 \\
		G & Z^{\sharp}\circ\tau(d_{1,0}\alpha)^{\flat} &  \text{Id}- Z^{\sharp}(d_{2,-1}\alpha)^{\flat}\\
	\end{block}
\end{blockarray}~.
\vspace{-0.2cm}
\]
It follows that the matrix representation of $\big(\text{Id}-Z^{\sharp}(d\alpha)^{\flat}\big)^{-1}:TC\rightarrow TC$ is given by
\begin{equation}\label{eq:matrix3}
\begin{blockarray}{ccc}
	& T\mathcal{F} & G \\
	\begin{block}{c(cc)}
		T\mathcal{F} & \text{Id} & 0 \\
		G & -\big(\text{Id}- Z^{\sharp}(d_{2,-1}\alpha)^{\flat}\big)^{-1} Z^{\sharp}\circ\tau(d_{1,0}\alpha)^{\flat} &  \big(\text{Id}- Z^{\sharp}(d_{2,-1}\alpha)^{\flat}\big)^{-1}\\
	\end{block}
\end{blockarray}~.
\vspace{-0.2cm}
\end{equation}
\end{enumerate}
Because of \eqref{eq:G}, the matrix representing $\widetilde{\morph}(\alpha)^{\flat}:TC\rightarrow T^{*}C$ is the product of matrices \eqref{eq:matrix2} and \eqref{eq:matrix3}, which is given by
\begin{equation*}
	\scalemath{0.9}{
	\begin{blockarray}{ccc}
		& T\mathcal{F} & G \\
		\begin{block}{c(cc)}
			T^{*}\mathcal{F} & (d_{\mathcal{F}}\alpha)^{\flat}-(d_{1,0}\alpha)^{\flat}\big(\text{Id}- Z^{\sharp}(d_{2,-1}\alpha)^{\flat}\big)^{-1} Z^{\sharp}\circ\tau(d_{1,0}\alpha)^{\flat}  &  (d_{1,0}\alpha)^{\flat}\big(\text{Id}-Z^{\sharp}(d_{2,-1}\alpha)^{\flat}\big)^{-1}\\
			G^{*} & -\tau(d_{1,0}\alpha)^{\flat}-(d_{2,-1}\alpha)^{\flat}\big(\text{Id}- Z^{\sharp}(d_{2,-1}\alpha)^{\flat}\big)^{-1} Z^{\sharp}\circ\tau(d_{1,0}\alpha)^{\flat} & (d_{2,-1}\alpha)^{\flat}\big(\text{Id}-Z^{\sharp}(d_{2,-1}\alpha)^{\flat}\big)^{-1} \\
		\end{block}
	\end{blockarray}~.
}
	\vspace{-0.2cm}
\end{equation*}
The bottom left entry can be simplified as follows. We start from the obvious equality
\begin{equation}\label{eq:dualize}
(d_{2,-1}\alpha)^{\flat}\big(\text{Id}- Z^{\sharp}(d_{2,-1}\alpha)^{\flat}\big)=\big(\text{Id}- (d_{2,-1}\alpha)^{\flat}Z^{\sharp}\big)(d_{2,-1}\alpha)^{\flat}.
\end{equation}
By assumption, the map $\text{Id}- Z^{\sharp}(d_{2,-1}\alpha)^{\flat}:G\rightarrow G$ is invertible. It follows that the dual map $\text{Id}-(d_{2,-1}\alpha)^{\flat}Z^{\sharp}:G^{*}\rightarrow G^{*}$ is also invertible. Hence the equality \eqref{eq:dualize} implies that
\begin{align*}
&-\left[\text{Id}+(d_{2,-1}\alpha)^{\flat}\big(\text{Id}-Z^{\sharp}(d_{2,-1}\alpha)^{\flat}\big)^{-1}Z^{\sharp}\right]\circ\tau(d_{1,0}\alpha)^{\flat}\\
&\hspace{1.5cm}=-\left[\text{Id}+\big(\text{Id}- (d_{2,-1}\alpha)^{\flat}Z^{\sharp}\big)^{-1}(d_{2,-1}\alpha)^{\flat}Z^{\sharp}\right]\circ\tau(d_{1,0}\alpha)^{\flat}\\
&\hspace{1.5cm}=-\left[\big(\text{Id}- (d_{2,-1}\alpha)^{\flat}Z^{\sharp}\big)^{-1}\left(\text{Id}- (d_{2,-1}\alpha)^{\flat}Z^{\sharp}+(d_{2,-1}\alpha)^{\flat}Z^{\sharp}\right)\right]\circ\tau(d_{1,0}\alpha)^{\flat}\\
&\hspace{1.5cm}=-\big(\text{Id}- (d_{2,-1}\alpha)^{\flat}Z^{\sharp}\big)^{-1}\circ\tau(d_{1,0}\alpha)^{\flat}.
\end{align*}
Using this to simplify the bottom left entry of $\widetilde{\morph}(\alpha)^{\flat}:TC\rightarrow T^{*}C$, we finally obtain
\begin{equation}\label{eq:matrix-G}
	\scalemath{0.9}{
		\begin{blockarray}{ccc}
			& T\mathcal{F} & G \\
			\begin{block}{c(cc)}
				T^{*}\mathcal{F} & (d_{\mathcal{F}}\alpha)^{\flat}-(d_{1,0}\alpha)^{\flat}\big(\text{Id}- Z^{\sharp}(d_{2,-1}\alpha)^{\flat}\big)^{-1} Z^{\sharp}\circ\tau(d_{1,0}\alpha)^{\flat}  &  (d_{1,0}\alpha)^{\flat}\big(\text{Id}-Z^{\sharp}(d_{2,-1}\alpha)^{\flat}\big)^{-1}\\
				G^{*} & -\big(\text{Id}- (d_{2,-1}\alpha)^{\flat}Z^{\sharp}\big)^{-1}\circ\tau(d_{1,0}\alpha)^{\flat} & (d_{2,-1}\alpha)^{\flat}\big(\text{Id}-Z^{\sharp}(d_{2,-1}\alpha)^{\flat}\big)^{-1} \\
			\end{block}
		\end{blockarray}~.
	}
	\vspace{-0.2cm}
\end{equation}
This proves the statement since 
\[
\widetilde{\morph}(\alpha)=\big(\mu(\alpha),\sigma(\alpha)\big)\in\Gamma(G^{*}\otimes T^{*}\mathcal{F})\oplus\Gamma(\wedge^{2}G^{*}).
\] 
Indeed, this means that $\mu(\alpha)^{\flat}:G\rightarrow T^{*}\mathcal{F}$ is given by the top right entry of this matrix whereas $\sigma(\alpha)^{\flat}:G\rightarrow G^{*}$ is the bottom right entry of this matrix. This finishes the proof.
\end{proof}

An interesting by-product of the proof of Cor.~\ref{cor:G} is the following observation. We know a priori that if $\alpha\in MC\big(\Omega^{\bullet}(\mathcal{F})[1],\{\lambda_k\}\big)\cap\mathcal{O}$, then $\widetilde{\morph}(\alpha)\in\Omega^{2}_{hor}(C)$. Therefore the top left entry of the matrix \eqref{eq:matrix-G} is zero. This is precisely the Maurer-Cartan equation $MC(\alpha)=0$.
Recall that the Maurer-Cartan equation of $\big(\Omega^{\bullet}(\mathcal{F})[1],\{\lambda_k\}\big)$ for a section $\alpha\in\Gamma(T^{*}\mathcal{F})$ whose $\text{Graph}(\alpha)$ belongs to $U$ is given by 
\[
\sum_{k\geq 1}\frac{1}{k!}P\left([[\cdots[\Pi_G,\alpha],\cdots,\alpha],\alpha]\right)=0.
\]
However, if additionally $\alpha$ is small enough so that $\text{Id}- Z^{\sharp}(d_{2,-1}\alpha)^{\flat}:G\rightarrow G$ is invertible, then the Maurer-Cartan equation for $\alpha$ is equivalently given by
\[
(d_{\mathcal{F}}\alpha)^{\flat}-(d_{1,0}\alpha)^{\flat}\circ\big(\text{Id}- Z^{\sharp}(d_{2,-1}\alpha)^{\flat}\big)^{-1} \circ Z^{\sharp}\circ\tau(d_{1,0}\alpha)^{\flat}=0.
\]
This equation is much more insightful. We can now see that the Maurer-Cartan equation is complicated because the second term is twisted by the expression $\big(\text{Id}- Z^{\sharp}(d_{2,-1}\alpha)^{\flat}\big)^{-1}$. Recall however that $d_{2,-1}$ vanishes when the complement $G$ is involutive. In that case, the Maurer-Cartan equation for $\alpha\in\mathcal{O}$ reduces to a simple quadratic equation
\[
(d_{\mathcal{F}}\alpha)^{\flat}-(d_{1,0}\alpha)^{\flat}\circ Z^{\sharp}\circ\tau(d_{1,0}\alpha)^{\flat}=0.
\]

\begin{cor}
The Maurer-Cartan equation of $\big(\Omega^{\bullet}(\mathcal{F})[1],\{\lambda_k\}\big)$ for a section $\alpha\in\mathcal{O}$ is
\[
(d_{\mathcal{F}}\alpha)^{\flat}-(d_{1,0}\alpha)^{\flat}\circ\big(\text{Id}- Z^{\sharp}(d_{2,-1}\alpha)^{\flat}\big)^{-1} \circ Z^{\sharp}\circ\tau(d_{1,0}\alpha)^{\flat}=0.
\]
\end{cor}
\begin{proof}
We need a few more details about the parametrization in Prop.~\ref{prop:parametrize-presymplectic} which describes deformations of the presymplectic form $\omega_C$.  Consider the well-defined assignment
\[
I_{Z}\rightarrow\Omega^{2}(C):\beta\mapsto\omega_C+F(\beta).
\]
Adopting this parametrization of two-forms near $\omega_C$, the condition for a two-form to be closed resp. of constant rank $2(k-n)$ is translated as follows \cite[Thm.~3.6]{Koszul}, \cite[Cor.~4.9]{Koszul}.
\begin{enumerate}
	\item $\omega_C+F(\beta)$ has constant rank $2(k-n)$ $\Leftrightarrow$ $\beta\in\Omega^{2}_{hor}(C)$.
	\item $\omega_C+F(\beta)$ is closed $\Leftrightarrow$ $\beta$ is a Maurer-Cartan element of $\big(\Omega^{\bullet}(C)[2],\mu_1,\mu_2,\mu_3\big)$.
\end{enumerate}
With this in mind, take a section $\alpha\in\mathcal{O}$. We then have the following equivalences.
\begin{align*}
\alpha\in MC\big(\Omega^{\bullet}(\mathcal{F})[1],\{\lambda_k\}\big) &\Leftrightarrow \text{Graph}(-\alpha)\subset(U,\Omega_G)\ \text{is coisotropic}\\
&\Leftrightarrow \omega_C+d\alpha\ \text{has constant rank}\ 2(k-n)\\
&\Leftrightarrow F^{-1}(d\alpha)\in\Omega^{2}_{hor}(C).
\end{align*}
The first equivalence above is Prop.~\ref{prop:def-coiso}, the second equivalence holds by Lemma~\ref{lem:coiso-pres} and the last equivalence is item $(1)$ recalled at the start of this proof. In the proof of Cor.~\ref{cor:G}, we showed that the matrix representation of $F^{-1}(d\alpha)^{\flat}:TC\rightarrow T^{*}C$ is given by
\begin{equation*}
	\scalemath{0.95}{
		\begin{blockarray}{ccc}
			& T\mathcal{F} & G \\
			\begin{block}{c(cc)}
				T^{*}\mathcal{F} & (d_{\mathcal{F}}\alpha)^{\flat}-(d_{1,0}\alpha)^{\flat}\big(\text{Id}- Z^{\sharp}(d_{2,-1}\alpha)^{\flat}\big)^{-1} Z^{\sharp}\circ\tau(d_{1,0}\alpha)^{\flat}  &  (d_{1,0}\alpha)^{\flat}\big(\text{Id}-Z^{\sharp}(d_{2,-1}\alpha)^{\flat}\big)^{-1}\\
				G^{*} & -\big(\text{Id}- (d_{2,-1}\alpha)^{\flat}Z^{\sharp}\big)^{-1}\circ\tau(d_{1,0}\alpha)^{\flat} & (d_{2,-1}\alpha)^{\flat}\big(\text{Id}-Z^{\sharp}(d_{2,-1}\alpha)^{\flat}\big)^{-1} \\
			\end{block}
		\end{blockarray}~.
	}
	\vspace{-0.2cm}
\end{equation*}
The requirement that $F^{-1}(d\alpha)\in\Omega^{2}_{hor}(C)$ means exactly that the top left entry is zero. 
\end{proof}

The main aim of this paper is showing that the map 
\[
\widetilde{\morph}\colon MC\big(\Omega^{\bullet}(\mathcal{F})[1],\{\lambda_k\}\big)\cap\mathcal{O}\rightarrow MC\big(\Omega^{\bullet}_{hor}(C)[2],\mu_1,\mu_2,\mu_3\big)\cap I_{Z}:\alpha\mapsto\big(\mu(\alpha),\sigma(\alpha)\big)
\]
is induced by an $L_{\infty}[1]$-algebra morphism $\morph\colon (\Omega^{\bullet}(\mathcal{F})[1],\{\lambda_k\})\rightarrow(\Omega^{\bullet}_{hor}(C)[2],\mu_1,\mu_2,\mu_3)$.
We will construct this morphism in two steps, passing through an intermediate dgL[1]a $(\Omega^{\bullet}(U,\mathcal{F})[2],\rho_1,\rho_2)$ which will be introduced below. Diagramatically, we have
\begin{equation}
	\label{eq:diag}
	\begin{tikzcd}
		&\big(\Omega^{\bullet}(\mathcal{F})[1],\{\lambda_k\}\big)\arrow[rr,dashed,"\morph"]\arrow[dr] & &\big(\Omega^{\bullet}_{hor}(C)[2],\mu_1,\mu_2,\mu_3\big)\\
		& &  \big(\Omega^{\bullet}(U,\mathcal{F})[2],\rho_1,\rho_2\big)\arrow[ur] & 
	\end{tikzcd}.
\end{equation}

\section{Constructing the \texorpdfstring{$L_{\infty}[1]$}{}-morphism: Step 1}\label{sec:step1}
In this section, we introduce the dgL[1]a $(\Omega^{\bullet}(U,\mathcal{F})[2],\rho_1,\rho_2)$ and we construct an $L_{\infty}[1]$-morphism $(\Omega^{\bullet}(\mathcal{F})[1],\{\lambda_k\})\rightarrow(\Omega^{\bullet}(U,\mathcal{F})[2],\rho_1,\rho_2)$. To do so, we will first derive convenient descriptions for the multibrackets $\lambda_k$. This will be done by showing that the $L_{\infty}[1]$-algebra $(\Omega^{\bullet}(\mathcal{F})[1],\{\lambda_k\})$ can be obtained from another V-data than the one described in Rem.~\ref{rem:v-data}. This V-data is phrased in terms of differential forms rather than multivector fields, which is more convenient for our purposes. We use this V-data as the input for a known procedure which yields $L_{\infty}[1]$-morphisms in the setting of Voronov's derived brackets. The result is the desired $L_{\infty}[1]$-morphism $(\Omega^{\bullet}(\mathcal{F})[1],\{\lambda_k\})\rightarrow(\Omega^{\bullet}(U,\mathcal{F})[2],\rho_1,\rho_2)$. Its Taylor coefficients are a priori given by complicated expressions involving iterated Koszul brackets. We provide an alternative description which looks more familiar and resembles the map in Prop.~\ref{prop:formality}.

\subsection{An alternative description for the multibrackets $\mathbf{\lambda_k}$}\label{subsec:description}
Assume that $C\subset(M,\omega)$ is  a coisotropic submanifold with characteristic foliation $\mathcal{F}$. Fix a distribution $G$ complementary to $T\mathcal{F}$ and let $(U,\Omega_G)$ be the associated Gotay local model, with corresponding Poisson structure $\Pi_G:=-\Omega_{G}^{-1}$. We would like to stress once more that the choice of complement $G$ gives an inclusion $\Omega^{\bullet}(\mathcal{F})\subset\Omega^{\bullet}(C)$, which will be used tacitly in what follows. 
Below, we also denote by $p:U\rightarrow C$ the bundle projection, by $i:C\hookrightarrow U$ the inclusion map and by $r:\Omega^{\bullet}(C)\rightarrow\Omega^{\bullet}(\mathcal{F})$ the map which restricts differential forms to the leaves of $\mathcal{F}$.

Recall from Remark~\ref{rem:v-data} that the $L_{\infty}[1]$-algebra structure $(\Omega^{\bullet}(\mathcal{F})[1],\{\lambda_k\})$ is obtained by applying Voronov's derived bracket construction to the following V-data:

\begin{itemize}
	\item The graded Lie algebra  $\big(\mathfrak{X}^{\bullet}(U)[1],[-,-]\big)$.
	\item The abelian embedding $I\colon\Omega^\bullet(\mathcal{F})[1]\rightarrow(\mathfrak{X}^\bullet(U)[1],[-,-])$, which identifies sections of $\wedge^{\bullet}T^{*}\mathcal{F}$ with vertical fiberwise constant multivector fields on $U$.
	\item The projection $P\colon\mathfrak{X}^{\bullet}(U)[1]\rightarrow\Omega^\bullet(\mathcal{F})[1]$,  which restricts multivector fields to $C$ and then selects the component that is purely vertical.
	\item The inner derivation $[\Pi_G,-]$ of $\big(\mathfrak{X}^{\bullet}(U)[1],[-,-]\big)$.
\end{itemize}
As such, the multibrackets of $(\Omega^{\bullet}(\mathcal{F})[1],\{\lambda_k\})$ are given by the formula
\begin{equation*}
	\lambda_k(\xi_1\odot\cdots\odot\xi_k)=P\left([[\cdots[\Pi_G,I(\xi_1)],\cdots,I(\xi_{k-1})],I(\xi_k)]\right).
\end{equation*}
In \cite[Lemma~5.6 and Rem.~5.7]{fixed-fol}, explicit formulas were obtained for the identification of sections of $\wedge^{\bullet}T^{*}\mathcal{F}$ with fiberwise constant vertical multivector fields on $U\subset T^{*}\mathcal{F}$.

\begin{lemma}\label{lem:formulas}
	The identification of sections of $\wedge^{\bullet}T^{*}\mathcal{F}$ with vertical, fiberwise constant multivector fields on $U\subset T^{*}\mathcal{F}$ is given by the map
	\begin{equation}\label{eq:one}
		\Gamma(\wedge^{k}T^{*}\mathcal{F})\rightarrow\mathfrak{X}^{k}_{vert.const.}(U):\beta\mapsto(\wedge^{k}\Pi_G^{\sharp})(p^{*}\beta)
	\end{equation}
	and its inverse
	\begin{equation}\label{eq:two}
		\mathfrak{X}^{k}_{vert.const.}(U)\rightarrow\Gamma(\wedge^{k}T^{*}\mathcal{F}):V\mapsto(-1)^{k}r\left(i^{*}(\wedge^{k}\Omega_G^{\flat})(V)\right).
	\end{equation}
\end{lemma}

These formulas combined with the next lemma will allow us to transform the previous V-data into a new one, by transporting it along a dgLa isomorphism.

\begin{lemma}
	\label{lem:transport-V-data}
	The following map is an isomorphism of differential graded Lie algebras
\begin{equation}\label{eq:iso-dgla}
	\wedge^{\bullet}\Pi_{G}^{\sharp}\colon\big(\Omega^{\bullet}(U)[1],-d,[-,-]_{\Pi_G}\big)\longrightarrow\big(\mathfrak{X}^{\bullet}(U)[1],[\Pi_G,-],[-,-]\big).
\end{equation}
Additionally, it fits in the following commutative diagram
\begin{equation}
	\label{eq:lem:transport-V-data:commutative-diagram}
	\begin{tikzcd}
		&\Omega^{\bullet}(U)[1]\arrow[rr, hook, two heads, "\wedge^{\bullet}\Pi_{G}^{\sharp}"]\arrow[d, swap, shift right, "ri^{*}"] && \mathfrak{X}^{\bullet}(U)[1]\arrow[d, shift left, "P"]\\
		&\Omega^{\bullet}(\mathcal{F})[1]\arrow[rr,equal]\arrow[u, swap, shift right, "p^\ast"] && \Omega^\bullet(\mathcal{F})[1]\arrow[u, shift left, "I"].
	\end{tikzcd}
\end{equation}
\end{lemma}

\begin{proof}
	The first claim is a standard fact, see ~\cite[Lemma~2.11(a)]{Koszul}.
	The isomorphism\ \eqref{eq:iso-dgla} intertwines the maps $p^\ast\colon\Omega^\bullet(\mathcal{F})[1]\rightarrow\Omega^\bullet(U)[1]$ and $I\colon\Omega^\bullet(\mathcal{F})[1]\rightarrow\mathfrak{X}(U)[1]$ as a consequence of Lemma~\ref{lem:formulas}.
	At last, the isomorphism\ \eqref{eq:iso-dgla} also intertwines $ri^\ast\colon\Omega^\bullet(U)[1]\rightarrow\Omega^\bullet(\mathcal{F})[1]$ and $P\colon\mathfrak{X}(U)[1]\rightarrow\Omega^\bullet(\mathcal{F})[1]$.
	To see this, take $\alpha\in\Omega^{k}(U)$. We have to show that
	\begin{equation*}
		P\big((\wedge^{k}\Pi_{G}^{\sharp})(\alpha)\big)=ri^\ast(\alpha).
	\end{equation*}
	In other words, we have to check that $I\big(P\big((\wedge^{k}\Pi_{G}^{\sharp})(\alpha)\big)\big)$ is the vertical, fiberwise constant multivector field corresponding with the foliated differential form $ri^{*}(\alpha)$.
	To see that this is indeed the case, we use the identification \eqref{eq:two} and compute
	\begin{align*}
		(-1)^{k}r\left(i^{*}(\wedge^{k}\Omega_G^{\flat})\big(IP\big((\wedge^{k}\Pi_{G}^{\sharp})(\alpha)\big)\big)\right)
		&=(-1)^{k}r\left(i^{*}(\wedge^{k}\Omega_G^{\flat})\big((\wedge^{k}\Pi_{G}^{\sharp})(\alpha)\big)\right)\\
		&=ri^{*}(\alpha).
	\end{align*}
	The first equality above holds because $\Omega_{G}(TC,T\mathcal{F})$ vanishes. This finishes the proof.
\end{proof}

\begin{remark}
	\label{rem:new-V-data}
	As a consequence of Lemma~\ref{lem:transport-V-data}, we have new V-data consisting of the following.
\begin{itemize}
	\item The graded Lie algebra  $\big(\Omega^{\bullet}(U)[1],[-,-]_{\Pi_G}\big)$.
	\item The abelian embedding  $p^\ast\colon \Omega^{\bullet}(\mathcal{F})[1]\rightarrow\big(\Omega^{\bullet}(U)[1],[-,-]_{\Pi_G}\big)$. 
	\item The projection $ri^{*}:\Omega^{\bullet}(U)[1]\rightarrow\Omega^{\bullet}(\mathcal{F})[1]$.
	\item The derivation $-d$ of $\big(\Omega^{\bullet}(U)[1],[-,-]_{\Pi_G}\big)$. 
\end{itemize}
\end{remark}

We now apply Voronov's derived bracket construction ~(see Prop.~\ref{prop:voronov}) using these new V-data as input.
We obtain an $L_{\infty}[1]$-algebra structure on $\Omega^{\bullet}(\mathcal{F})[1]$ whose multibrackets are given by the following proposition. This yields an alternative description for $(\Omega^{\bullet}(\mathcal{F})[1],\{\lambda_k\})$.

\begin{prop}\label{prop:other-formulas}
	The multibrackets of $(\Omega^{\bullet}(\mathcal{F})[1],\{\lambda_k\})$ can also be described by the formula
	\[
	\lambda_k(\xi_1\odot\cdots\odot\xi_k)=-r i^{*}\big[\big[\cdots\big[p^{*}d\xi_1,p^{*}\xi_2\big]_{\Pi_G},\cdots,p^{*}\xi_{k-1}\big]_{\Pi_G},p^{*}\xi_k\big]_{\Pi_G}.
	\]
\end{prop}

\begin{proof}
	For $\xi_1,\ldots,\xi_k\in\Omega^\bullet(\mathcal{F})$, we can compute
	\begin{align*}
		&\lambda_k(\xi_1\odot\cdots\odot\xi_k)\\
		&\hspace{0.8cm}=P\left(\big[\cdots\big[\big[\Pi_G,I(\xi_1)\big],I(\xi_2)\big],\cdots,I(\xi_k)\big]\right)\\
		&\hspace{0.8cm}=P\left((\wedge^\bullet\Pi_G^\sharp)\left(\big[\cdots\big[-d(\wedge^\bullet\Pi_G^\sharp)^{-1}I(\xi_1),(\wedge^\bullet\Pi_G^\sharp)^{-1}I(\xi_2)\big]_{\Pi_G},\cdots,(\wedge^\bullet\Pi_G^\sharp)^{-1}I(\xi_k)\big]_{\Pi_G}\right)\right)\\
		&\hspace{0.8cm}=-ri^\ast\left(\big[\cdots\big[dp^\ast\xi_1,p^\ast\xi_2\big]_{\Pi_G},\cdots,p^\ast\xi_k\big]_{\Pi_G}\right),
	\end{align*}
	where we first used the dgLa isomorphism \eqref{eq:iso-dgla} and then the commutative diagram \eqref{eq:lem:transport-V-data:commutative-diagram}.	
\end{proof}

This point of view is useful because the V-data $\big(\Omega^{\bullet}(U)[1],\Omega^{\bullet}(\mathcal{F})[1],ri^{*},-d\big)$ is phrased in terms of differential forms, rather than multivector fields. 
We now define the following.

\begin{defi}
	We set $\Omega^{\bullet}(U,\mathcal{F})$ to be the kernel of the map $
	ri^{*}:\Omega^{\bullet}(U)\rightarrow\Omega^{\bullet}(\mathcal{F}).
	$
\end{defi}

Because $\big(\Omega^{\bullet}(U)[1],\Omega^{\bullet}(\mathcal{F})[1],ri^{*},-d\big)$ is a V-data, the graded vector space $\Omega^{\bullet}(U,\mathcal{F})[2]$ is closed under the de Rham differential $d$ and the Koszul bracket $[-,-]_{\Pi_G}$. Hence it inherits a dgL[1]a-structure $(\Omega^{\bullet}(U,\mathcal{F})[2],\rho_1,\rho_2)$ from the Koszul dgL[1]a  $(\Omega^{\bullet}(U)[2],\rho_1,\rho_2)$. This way, we obtain the auxiliary dgL[1]a that was announced in the diagram \eqref{eq:diag}.

\begin{cor}
The graded vector space $\Omega^{\bullet}(U,\mathcal{F})[2]$ inherits a dgL[1]a-structure given by
\begin{enumerate}
	\item $\rho_{1}(\alpha)=d\alpha$,
	\item $\rho_{2}(\alpha\odot \beta)=(-1)^{|\alpha|}[\alpha,\beta]_{\Pi_G}$.
\end{enumerate}
\end{cor}

We now use a general construction of $L_{\infty}[1]$-morphisms in the setting of Voronov's derived brackets, which is recalled in Prop.~\ref{prop:voronov-morphism}. Beware that our binary bracket $\rho_2$ differs by a global minus sign from the one that appears in Prop.~\ref{prop:voronov-morphism}.
We therefore obtain an $L_{\infty}[1]$-morphism
\[
H:(\Omega^{\bullet}(\mathcal{F})[1],\{\lambda_k\})\rightarrow(\Omega^{\bullet}(U,\mathcal{F})[2],\rho_1,-\rho_2)
\]
whose Taylor coefficients are given by
\[
H_{k}(\xi_1\odot\cdots\odot\xi_k)=\big(\text{Id}-p^{*}r i^{*}\big)\big[\big[\cdots\big[-p^{*}d\xi_1,p^{*}\xi_2\big]_{\Pi_G},\cdots,p^{*}\xi_{k-1}\big]_{\Pi_G},p^{*}\xi_k\big]_{\Pi_G}.
\]
Composing the morphism $H$ with the strict isomorphism of $L_{\infty}[1]$-algebras
\[
\big(\Omega^{\bullet}(U,\mathcal{F})[2],\rho_1,-\rho_2\big)\overset{\sim}{\longrightarrow}\big(\Omega^{\bullet}(U,\mathcal{F})[2],\rho_1,\rho_2\big):\alpha\mapsto-\alpha,
\]
we finally obtain the $L_{\infty}[1]$-morphism we aimed to construct in this subsection.

\begin{cor}\label{cor:H}
	We have an $L_{\infty}[1]$-morphism $H:(\Omega^{\bullet}(\mathcal{F})[1],\{\lambda_k\})\rightarrow(\Omega^{\bullet}(U,\mathcal{F})[2],\rho_1,\rho_2)$ whose Taylor coefficients are given by
	\[
	H_{k}(\xi_1\odot\cdots\odot\xi_k)=\big(\text{Id}-p^{*}r i^{*}\big)\big[\big[\cdots\big[p^{*}d\xi_1,p^{*}\xi_2\big]_{\Pi_G},\cdots,p^{*}\xi_{k-1}\big]_{\Pi_G},p^{*}\xi_k\big]_{\Pi_G}.
	\]
\end{cor}

\begin{remark}
For our purposes, the dgL[1]a $(\Omega^{\bullet}(U,\mathcal{F})[2],\rho_1,\rho_2)$ is just an auxiliary tool. Its geometric meaning will be explained in \cite{coiso-pres}, where we will study the relationship between the presymplectic deformation problem and the simultaneous deformation problem of symplectic forms and coisotropic submanifolds. There, the dgL[1]a $(\Omega^{\bullet}(U,\mathcal{F})[2],\rho_1,\rho_2)$ plays a key role.
\end{remark}

The Taylor coefficients $H_k$ that appear in Cor.~\ref{cor:H} are given by complicated expressions involving iterated Koszul brackets. We will now study these expressions in more detail.

\subsection{Iterated Koszul brackets}\label{sec:iterated}
We remain in the setup described at the start of \S\ref{subsec:description}. In this subsection, we are interested in expressions of the form
\[
\big[\big[\cdots\big[p^{*}d\xi_1,p^{*}\xi_2\big]_{\Pi_G},\cdots,p^{*}\xi_{k-1}\big]_{\Pi_G},p^{*}\xi_k\big]_{\Pi_G},
\]
where $\xi_1,\ldots,\xi_k\in\Omega^{\bullet}(\mathcal{F})$. We will provide an equivalent but simpler description which uses the same language as Prop.~\ref{prop:formality}. Before stating the result we aim to prove, we introduce some notation. Consider the second Koszul bracket associated with the contraction $\iota_{\Pi_G}$, i.e.
\[
\mathcal{K}(\iota_{\Pi_{G}})_{2}:S^{2}\big(\Omega^{\bullet}(U)[2]\big)\rightarrow\Omega^{\bullet}(U)[2]:\alpha\odot\beta\mapsto \iota_{\Pi_{G}}(\alpha\wedge\beta)-\iota_{\Pi_G}(\alpha)\wedge\beta-\alpha\wedge\iota_{\Pi_G}(\beta).
\]
We extend $\mathcal{K}(\iota_{\Pi_{G}})_{2}$ to a degree zero coderivation $R_{\Pi_{G}}$ of $\overline{S}\big(\Omega^{\bullet}(U)[2]\big)$. Since $R_{\Pi_{G}}$ acts in a pronilpotent manner, it integrates to a coalgebra automorphism $e^{R_{\Pi_{G}}}$ of $\overline{S}\big(\Omega^{\bullet}(U)[2]\big)$ with inverse $e^{-R_{\Pi_{G}}}$. We can now state the result that will be proved in this subsection.

\begin{thm}\label{thm:main}
For $k\geq 2$ and $\xi_1,\ldots,\xi_k\in\Omega^{\bullet}(\mathcal{F})$, we have that
\[
\big[\big[\cdots\big[p^{*}d\xi_1,p^{*}\xi_2\big]_{\Pi_G},\cdots,p^{*}\xi_{k-1}\big]_{\Pi_G},p^{*}\xi_k\big]_{\Pi_G}=\big(e^{-R_{\Pi_{G}}}\big)_{k}\big(p^{*}d\xi_1\odot\cdots\odot p^{*}d\xi_k\big).
\]
\end{thm}

To prove Thm.~\ref{thm:main}, we first show that both sides of the equation are graded symmetric operators which satisfy the same derivation rule. Consequently, it will suffice to check the equality on $\xi_1,\ldots,\xi_k$ belonging to $C^{\infty}(C)$ or $\Omega^{1}(\mathcal{F})$. We first comment on graded symmetry.

\begin{enumerate}[i)]
\item We have a graded symmetric operator of degree zero given by
\begin{align}\label{eq:first}
\text{Op}_1:\Omega^{\bullet}(\mathcal{F})[1]\otimes\cdots\otimes\Omega^{\bullet}(\mathcal{F})[1]&\longrightarrow\Omega^{\bullet}(U)[2]:\nonumber\\
\xi_1\otimes\cdots\otimes\xi_k&\longmapsto\big[\cdots\big[p^{*}d\xi_1,p^{*}\xi_2\big]_{\Pi_G},\cdots,p^{*}\xi_{k}\big]_{\Pi_G}.
\end{align}
This can be proved by induction, using the graded Jacobi identity in $\big(\Omega^{\bullet}(U)[1],[-,-]_{\Pi_G}\big)$ along with the fact that $\Omega^{\bullet}(\mathcal{F})[1]\subset\big(\Omega^{\bullet}(U)[1],[-,-]_{\Pi_G}\big)$ is abelian. See for instance the paragraph preceding Prop.~5.3 in \cite{Bandiera1} or the paragraph preceding Thm.~1 in \cite{Voronov}.
\item We have another graded symmetric operator of degree zero given by
\begin{align}\label{eq:second}
	\text{Op}_2:\Omega^{\bullet}(\mathcal{F})[1]\otimes\cdots\otimes\Omega^{\bullet}(\mathcal{F})[1]&\longrightarrow\Omega^{\bullet}(U)[2]:\nonumber\\
	\xi_1\otimes\cdots\otimes\xi_k&\longmapsto\big(e^{-R_{\Pi_{G}}}\big)_{k}\big(p^{*}d\xi_1\odot\cdots\odot p^{*}d\xi_k\big).
\end{align}
This holds since the Taylor coefficient $(e^{-R_{\Pi_{G}}})_{k}$ is a graded symmetric degree zero map
\[
\big(e^{-R_{\Pi_{G}}}\big)_{k}:\Omega^{\bullet}(U)[2]\otimes\cdots\otimes\Omega^{\bullet}(U)[2]\longrightarrow\Omega^{\bullet}(U)[2].
\]
\end{enumerate}

We now check that both operators introduced above satisfy the same derivation rule with respect to the wedge product. For $\text{Op}_1$ it is clear that we have the following result, which is an immediate consequence of the derivation rule for Koszul brackets recalled in \eqref{eq:der-koszul1}.

\begin{lemma}
Let $k\geq 2$. For $\xi_1,\ldots,\xi_{k-1},\eta_1,\eta_2\in\Omega^{\bullet}(\mathcal{F})$ we have that
\[
\scalemath{0.85}{
\text{Op}_1\big(\xi_1,\ldots,\xi_{k-1},\eta_1\wedge\eta_2\big)=\text{Op}_1\big(\xi_1,\ldots,\xi_{k-1},\eta_1\big)\wedge p^{*}\eta_2+(-1)^{|\eta_1|(\sum_{j=1}^{k-1}|\xi_j|-k)}p^{*}\eta_1\wedge\text{Op}_1\big(\xi_1,\ldots,\xi_{k-1},\eta_2\big),
}
\]
where degrees are taken in the graded vector space $\Omega^{\bullet}(\mathcal{F})$.
\end{lemma}

Checking that $\text{Op}_2$ satisfies the same derivation rule is a bit more complicated. To do so, we first prove the following auxiliary result which relies on Proposition~\ref{prop:morphism-derived-poisson}.

\begin{lemma}\label{lem:aux}
Let $k\geq 1$. For $\alpha_1,\ldots,\alpha_k,\beta\in\Omega^{\bullet}(C)$ and $\xi\in\Omega^{\bullet}(\mathcal{F})$ we have
\[
\big(e^{-R_{\Pi_{G}}}\big)_{k+1}\big(p^{*}\alpha_1\odot\cdots\odot p^{*}\alpha_k\odot (p^{*}\beta\wedge p^{*}\xi)\big)=\big(e^{-R_{\Pi_{G}}}\big)_{k+1}\big(p^{*}\alpha_1\odot\cdots\odot p^{*}\alpha_k\odot p^{*}\beta\big)\wedge p^{*}\xi.
\]
\end{lemma}
\begin{proof}
The derivation rule from Prop.~\ref{prop:morphism-derived-poisson} states that
\begin{align*}
	&\scalemath{0.81}{\big(e^{-R_{\Pi_{G}}}\big)_{k+1}\big(p^{*}\alpha_1\odot\cdots\odot p^{*}\alpha_k\odot (p^{*}\beta\wedge p^{*}\xi)\big)}\\
	&\hspace{0.2cm}\scalemath{0.81}{=\sum_{i=0}^{k}\sum_{\sigma\in S_{(i,k-i)}}\pm_{\sigma}\big(e^{-R_{\Pi_{G}}}\big)_{i+1}(p^{*}\alpha_{\sigma(1)}\odot\cdots\odot p^{*}\alpha_{\sigma(i)}\odot p^{*}\beta)\wedge \big(e^{-R_{\Pi_{G}}}\big)_{k-i+1}(p^{*}\alpha_{\sigma(i+1)}\odot\cdots\odot p^{*}\alpha_{\sigma(k)}\odot p^{*}\xi)}\\
	&\hspace{0.2cm}\scalemath{0.81}{=\sum_{i=0}^{k-1}\sum_{\sigma\in S_{(i,k-i)}}\pm_{\sigma}\big(e^{-R_{\Pi_{G}}}\big)_{i+1}(p^{*}\alpha_{\sigma(1)}\odot\cdots\odot p^{*}\alpha_{\sigma(i)}\odot p^{*}\beta)\wedge \big(e^{-R_{\Pi_{G}}}\big)_{k-i+1}(p^{*}\alpha_{\sigma(i+1)}\odot\cdots\odot p^{*}\alpha_{\sigma(k)}\odot p^{*}\xi)}\\
	&\hspace{1cm}\scalemath{0.81}{+\big(e^{-R_{\Pi_{G}}}\big)_{k+1}(p^{*}\alpha_1\odot\cdots\odot p^{*}\alpha_k\odot p^{*}\beta)\wedge p^{*}\xi}.
\end{align*}
Consequently, the statement follows if we show that for all $l\geq 1$ and $\alpha_1,\ldots,\alpha_l\in\Omega^{\bullet}(C)$ and $\xi\in\Omega^{\bullet}(\mathcal{F})$, we have that
\begin{equation}\label{eq:to-prove}
\big(e^{-R_{\Pi_{G}}}\big)_{l+1}(p^{*}\alpha_1\odot\cdots\odot p^{*}\alpha_l\odot p^{*}\xi)=0.
\end{equation}
We prove this by induction. For $l=1$, we have to show that for $\alpha\in\Omega^{\bullet}(C)$ and $\xi\in\Omega^{\bullet}(\mathcal{F})$,
\begin{equation}\label{eq:to-show}
\mathcal{K}(\iota_{\Pi_{G}})_{2}(p^{*}\alpha\odot p^{*}\xi)=0.
\end{equation}
We showed in the proof of Prop.~\ref{prop:morphism-derived-poisson} that $\mathcal{K}(\iota_{\Pi_{G}})_{2}$ is a bi-derivation, hence to establish the equality \eqref{eq:to-show} we may assume that $\alpha\in\Omega^{1}(C)$ and $\xi\in\Omega^{1}(\mathcal{F})$. We then compute
\[
\mathcal{K}(\iota_{\Pi_{G}})_{2}(p^{*}\alpha\odot p^{*}\xi)=\iota_{\Pi_G}(p^{*}\alpha\wedge p^{*}\xi)=\Pi_G(p^{*}\xi,p^{*}\alpha)=\big\langle\Pi_{G}^{\sharp}(p^{*}\xi),p^{*}\alpha\big\rangle=0,
\]
using in the last equality that the vector field $\Pi_{G}^{\sharp}(p^{*}\xi)$ is vertical by Lemma~\ref{lem:formulas}. This settles the case $l=1$. Now assume by induction that for some $l\geq 1$ and all $\alpha_1,\ldots,\alpha_l\in\Omega^{\bullet}(C)$ and $\xi\in\Omega^{\bullet}(\mathcal{F})$, we have that 
\[
(R_{\Pi_G})^{l}(p^{*}\alpha_1\odot\cdots\odot p^{*}\alpha_l\odot p^{*}\xi)=0.
\]
Now take arbitrary forms $\alpha_1,\ldots,\alpha_{l+1}\in\Omega^{\bullet}(C)$ and $\xi\in\Omega^{\bullet}(\mathcal{F})$. We may assume that the forms $\alpha_1,\ldots,\alpha_{l+1}$ are decomposable. We then have
\begin{align*}
&\scalemath{0.85}{(R_{\Pi_G})^{l+1}(p^{*}\alpha_1\odot\cdots\odot p^{*}\alpha_{l+1}\odot p^{*}\xi)}\\
&\hspace{0.2cm}=\scalemath{0.85}{(R_{\Pi_G})^{l}\Big(\sum_{1\leq i<j\leq l+1}\epsilon(\tau_{ij})\mathcal{K}(\iota_{\Pi_{G}})_{2}(p^{*}\alpha_i\odot p^{*}\alpha_j)\odot p^{*}\alpha_1\odot\cdots\odot\widehat{p^{*}\alpha_i}\odot\cdots\odot\widehat{p^{*}\alpha_j}\odot\cdots\odot p^{*}\alpha_{l+1}\odot p^{*}\xi\Big)}
\end{align*}
Here we used that $\mathcal{K}(\iota_{\Pi_{G}})_{2}(p^{*}\alpha_{k}\odot p^{*}\xi)$ vanishes according to the case $l=1$ treated above, and $\epsilon(\tau_{ij})$ denotes the Koszul sign of the permutation
\[
(\alpha_1,\ldots,\alpha_{l+1})\mapsto(\alpha_{i},\alpha_{j},\alpha_1,\ldots,\widehat{\alpha_i},\ldots,\widehat{\alpha_j},\ldots,\alpha_{l+1}).
\]
Since $\alpha_i$ and $\alpha_j$ are decomposable and $\mathcal{K}(\iota_{\Pi_{G}})_{2}$ is a bi-derivation, we can write
\[
\mathcal{K}(\iota_{\Pi_{G}})_{2}(p^{*}\alpha_i\odot p^{*}\alpha_j)=\sum_{k}f_{ij}^{k}p^{*}\beta_k
\]
for some $f_{ij}^{k}\in C^{\infty}(U)$ and $\beta_k\in\Omega^{\bullet}(C)$. It is clear that $\mathcal{K}(\iota_{\Pi_{G}})_{2}$ is bi-linear over functions, hence also $(R_{\Pi_G})^{l}:S^{l+1}(\Omega^{\bullet}(U)[2])\rightarrow\Omega^{\bullet}(U)[2]$ is multi-linear  over functions. We obtain
\begin{align*}
	&\scalemath{0.9}{(R_{\Pi_G})^{l+1}(p^{*}\alpha_1\odot\cdots\odot p^{*}\alpha_{l+1}\odot p^{*}\xi)}\\
	&\hspace{0.2cm}=\scalemath{0.9}{\sum_{1\leq i<j\leq l+1}\sum_{k}\epsilon(\tau_{ij})f_{ij}^{k}\big[(R_{\Pi_G})^{l}(p^{*}\beta_k\odot p^{*}\alpha_1\odot\cdots\odot\widehat{p^{*}\alpha_i}\odot\cdots\odot\widehat{p^{*}\alpha_j}\odot\cdots\odot p^{*}\alpha_{l+1}\odot p^{*}\xi)\big]},
\end{align*} 
which vanishes by the induction hypothesis. This proves that the statement \eqref{eq:to-prove} holds.
\end{proof}

\begin{cor}
Let $k\geq 2$. For $\xi_1,\ldots,\xi_{k-1},\eta_1,\eta_2\in\Omega^{\bullet}(\mathcal{F})$ we have that
\[
\scalemath{0.85}{
	\text{Op}_2\big(\xi_1,\ldots,\xi_{k-1},\eta_1\wedge\eta_2\big)=\text{Op}_2\big(\xi_1,\ldots,\xi_{k-1},\eta_1\big)\wedge p^{*}\eta_2+(-1)^{|\eta_1|(\sum_{j=1}^{k-1}|\xi_j|-k)}p^{*}\eta_1\wedge\text{Op}_2\big(\xi_1,\ldots,\xi_{k-1},\eta_2\big),
}
\]
where degrees are taken in the graded vector space $\Omega^{\bullet}(\mathcal{F})$.
\end{cor}
\begin{proof}
Using Lemma~\ref{lem:aux} above, we compute
\begin{align*}
&\big(e^{-R_{\Pi_{G}}}\big)_{k}\big(p^{*}d\xi_1\odot\cdots\odot p^{*}d\xi_{k-1}\odot p^{*}d(\eta_1\wedge\eta_2)\big)\\
&\hspace{0.5cm}=\big(e^{-R_{\Pi_{G}}}\big)_{k}\big(p^{*}d\xi_1\odot\cdots\odot p^{*}d\xi_{k-1}\odot (p^{*}d\eta_1\wedge p^{*}\eta_2)\big)\\
&\hspace{2cm}+(-1)^{|\eta_1|}\big(e^{-R_{\Pi_{G}}}\big)_{k}\big(p^{*}d\xi_1\odot\cdots\odot p^{*}d\xi_{k-1}\odot (p^{*}\eta_1\wedge p^{*}d\eta_2)\big)\\
&\hspace{0.5cm}=\big(e^{-R_{\Pi_{G}}}\big)_{k}\big(p^{*}d\xi_1\odot\cdots\odot p^{*}d\xi_{k-1}\odot (p^{*}d\eta_1\wedge p^{*}\eta_2)\big)\\
&\hspace{2cm}+(-1)^{|\eta_1||\eta_2|}\big(e^{-R_{\Pi_{G}}}\big)_{k}\big(p^{*}d\xi_1\odot\cdots\odot p^{*}d\xi_{k-1}\odot (p^{*}d\eta_2\wedge p^{*}\eta_1)\big)\\
&\hspace{0.5cm}=\big(e^{-R_{\Pi_{G}}}\big)_{k}\big(p^{*}d\xi_1\odot\cdots\odot p^{*}d\xi_{k-1}\odot p^{*}d\eta_1\big)\wedge p^{*}\eta_2\\
&\hspace{2cm}+(-1)^{|\eta_1||\eta_2|}\big(e^{-R_{\Pi_{G}}}\big)_{k}\big(p^{*}d\xi_1\odot\cdots\odot p^{*}d\xi_{k-1}\odot p^{*}d\eta_2\big)\wedge p^{*}\eta_1.
\end{align*}
Using that
\[
\big(e^{-R_{\Pi_{G}}}\big)_{k}\big(p^{*}d\xi_1\odot\cdots\odot p^{*}d\xi_{k-1}\odot p^{*}d\eta_2\big)\in\Omega^{(\sum_{j=1}^{k-1}|\xi_j|+|\eta_2|-k+2)}(U),
\]
we obtain 
\begin{align*}
&\big(e^{-R_{\Pi_{G}}}\big)_{k}\big(p^{*}d\xi_1\odot\cdots\odot p^{*}d\xi_{k-1}\odot p^{*}d(\eta_1\wedge\eta_2)\big)\\
&\hspace{0.5cm}=\big(e^{-R_{\Pi_{G}}}\big)_{k}\big(p^{*}d\xi_1\odot\cdots\odot p^{*}d\xi_{k-1}\odot p^{*}d\eta_1\big)\wedge p^{*}\eta_2\\
&\hspace{2cm}+(-1)^{|\eta_1|(\sum_{j=1}^{k-1}|\xi_j|-k)}p^{*}\eta_1\wedge\big(e^{-R_{\Pi_{G}}}\big)_{k}\big(p^{*}d\xi_1\odot\cdots\odot p^{*}d\xi_{k-1}\odot p^{*}d\eta_2\big).\qedhere
\end{align*}
\end{proof}

Having established that $\text{Op}_1$ and $\text{Op}_2$ are graded symmetric operators which satisfy the same derivation rule, the equality in Thm.~\ref{thm:main} holds once we check it on arguments $\xi_1,\ldots,\xi_k$ belonging to $C^{\infty}(C)$ or $\Omega^{1}(\mathcal{F})$. Moreover, note that both sides in Thm.~\ref{thm:main} are forms of degree $\sum_{j=1}^{k}|\xi_j|-k+2$, which vanishes when $\sum_{j=1}^{k}|\xi_j|\leq k-3$.
This means that both sides in Thm.~\ref{thm:main} vanish when evaluated on a tuple $(\xi_1,\ldots,\xi_k)$ consisting of $k-j$ elements of $\Omega^{1}(\mathcal{F})$ and $j$ elements of $C^{\infty}(C)$ with $j\geq 3$. In conclusion, the equality in Thm.~\ref{thm:main} holds as soon as we check it on tuples $(\xi_1,\ldots,\xi_k)$ belonging to any of the following sets:
\begin{enumerate}
\item $\Omega^{1}(\mathcal{F})\times\cdots\times\Omega^{1}(\mathcal{F})$,
\item $C^{\infty}(C)\times\Omega^{1}(\mathcal{F})\times\cdots\times\Omega^{1}(\mathcal{F})$,
\item $C^{\infty}(C)\times C^{\infty}(C)\times \Omega^{1}(\mathcal{F})\times\cdots\times\Omega^{1}(\mathcal{F})$.
\end{enumerate}

\subsubsection{First case}\label{sec:first}
In what follows, we aim to show that for all $k\geq 2$ and $\xi_1,\ldots,\xi_k\in\Omega^{1}(\mathcal{F})$,
\[
\big[\cdots\big[p^{*}d\xi_1,p^{*}\xi_2\big]_{\Pi_G},\cdots,p^{*}\xi_k\big]_{\Pi_G}=\big(e^{-R_{\Pi_{G}}}\big)_{k}\big(p^{*}d\xi_1\odot\cdots\odot p^{*}d\xi_k\big).
\]
Using the fact that $\Omega^{\bullet}(\mathcal{F})[1]\subset\big(\Omega^{\bullet}(U)[1],[-,-]_{\Pi_G}\big)$ is an abelian Lie subalgebra along with the auxiliary result \eqref{eq:to-prove}, it suffices to prove that
\begin{equation}\label{eq:first-eq}
\big[\cdots\big[p^{*}d_{1,0}\xi_1,p^{*}\xi_2\big]_{\Pi_G},\cdots,p^{*}\xi_k\big]_{\Pi_G}=\big(e^{-R_{\Pi_{G}}}\big)_{k}\big(p^{*}d_{1,0}\xi_1\odot p^{*}d\xi_2\odot\cdots\odot p^{*}d\xi_k\big)
\end{equation}
and
\begin{equation}\label{eq:second-eq}
	\big[\cdots\big[p^{*}d_{2,-1}\xi_1,p^{*}\xi_2\big]_{\Pi_G},\cdots,p^{*}\xi_k\big]_{\Pi_G}=\big(e^{-R_{\Pi_{G}}}\big)_{k}\big(p^{*}d_{2,-1}\xi_1\odot p^{*}d\xi_2\odot\cdots\odot p^{*}d\xi_k\big).
\end{equation}
Here we used that the de Rham differential splits into a sum of bi-homogeneous components 
\[
d=d_{0,1}+d_{1,0}+d_{2,-1},
\]
as explained at the beginning of \S\ref{subsec:maurer-cartan}. We now prove the equalities \eqref{eq:first-eq} and \eqref{eq:second-eq} separately.

\vspace{0.3cm}
\noindent
\emph{2.2.1~a) \underline{Establishing the equality \eqref{eq:first-eq}.}} In order to study the left hand side of equation \eqref{eq:first-eq}, we will need a result describing the effect of applying iterated Koszul brackets to arguments in $p^{*}\big(\Gamma(G^{*})\big)\times p^{*}\big(\Gamma(T^{*}\mathcal{F})\big)\times\cdots\times p^{*}\big(\Gamma(T^{*}\mathcal{F})\big)$. This will be achieved in Prop.~\ref{prop:GFF} below. Towards proving Prop.~\ref{prop:GFF}, we first establish two auxiliary results.

\begin{lemma}\label{lem:one}
Let $\eta\in\Gamma(G^{*})$ and $\xi_1,\ldots,\xi_k\in\Gamma(T^{*}\mathcal{F})$ for $k\geq 1$. Then the one-form
\[
\big[\cdots\big[p^{*}\eta,p^{*}\xi_1\big]_{\Pi_G},\cdots,p^{*}\xi_k\big]_{\Pi_G}
\]
vanishes when evaluated on vector fields that are tangent to the fibers of $p:U\rightarrow C$.
\end{lemma}
\begin{proof}
We proceed by induction. For $k=1$, we have
\begin{equation}\label{eq:induction1}
\big[p^{*}\eta,p^{*}\xi\big]_{\Pi_G}=\iota_{\Pi_{G}^{\sharp}(p^{*}\eta)}p^{*}d\xi-\iota_{\Pi_{G}^{\sharp}(p^{*}\xi)}p^{*}d\eta+d\langle \Pi_G,p^{*}\eta\wedge p^{*}\xi\rangle=\iota_{\Pi_{G}^{\sharp}(p^{*}\eta)}p^{*}d\xi,
\end{equation}
using that $\Pi_{G}^{\sharp}(p^{*}\xi)$ is vertical by Lemma~\ref{lem:formulas}. Clearly, the one-form \eqref{eq:induction1} vanishes on vertical vector fields. Now assume that the statement of the lemma holds for some $k\geq 1$. We pick arguments $\eta\in\Gamma(G^{*})$ and $\xi_1,\ldots,\xi_{k+1}\in\Gamma(T^{*}\mathcal{F})$ and define
\[
\alpha:=\big[\cdots\big[p^{*}\eta,p^{*}\xi_1\big]_{\Pi_G},\cdots,p^{*}\xi_k\big]_{\Pi_G}.
\]
We now have to consider the one-form
\begin{equation}\label{eq:to-consider}
\big[\alpha,p^{*}\xi_{k+1}\big]_{\Pi_G}=\iota_{\Pi_{G}^{\sharp}(\alpha)}p^{*}d\xi_{k+1}-\iota_{\Pi_{G}^{\sharp}(p^{*}\xi_{k+1})}d\alpha+d\big\langle\Pi_G,\alpha\wedge p^{*}\xi_{k+1}\big\rangle.
\end{equation}
It is clear that the first term in \eqref{eq:to-consider} vanishes on vertical vector fields. To see that the same holds for the second term in \eqref{eq:to-consider}, pick a vertical vector field $V\in\mathfrak{X}_{vert}(U)$. We then have
\begin{equation}\label{eq:expression}
d\alpha\big(V,\Pi_{G}^{\sharp}(p^{*}\xi_{k+1})\big)=V\Big(\alpha\big(\Pi_{G}^{\sharp}(p^{*}\xi_{k+1})\big)\Big)-\Pi_{G}^{\sharp}(p^{*}\xi_{k+1})\big(\alpha(V)\big)-\alpha\big([V,\Pi_{G}^{\sharp}(p^{*}\xi_{k+1})]\big).
\end{equation}
Here the vector field $\Pi_{G}^{\sharp}(p^{*}\xi_{k+1})$ is vertical by Lemma~\ref{lem:formulas} and $V$ is vertical by assumption. Then also $[V,\Pi_{G}^{\sharp}(p^{*}\xi_{k+1})]$ is vertical because the vertical bundle of $p:U\rightarrow C$ is involutive. Since $\alpha$ vanishes on vertical vector fields by the induction hypothesis, it follows that the expression \eqref{eq:expression} vanishes. Therefore the second term in \eqref{eq:to-consider} vanishes on vertical vector fields. The last term in \eqref{eq:to-consider} vanishes altogether because $\Pi_{G}^{\sharp}(p^{*}\xi_{k+1})$ is vertical by Lemma~\ref{lem:formulas} and $\alpha$ vanishes on vertical vector fields by the induction hypothesis. This finishes the proof.
\end{proof}

\begin{lemma}\label{lem:two}
Let $\eta\in\Gamma(G^{*})$ and $\xi_1,\ldots,\xi_k\in\Gamma(T^{*}\mathcal{F})$ for $k\geq 1$. Define the one-form
\[
\alpha:=\big[\cdots\big[p^{*}\eta,p^{*}\xi_1\big]_{\Pi_G},\cdots,p^{*}\xi_k\big]_{\Pi_G}.
\]
If $\xi_{k+1}\in\Gamma(T^{*}\mathcal{F})$, then we have the equality
\[
\iota_{\Pi_{G}^{\sharp}(p^{*}\xi_{k+1})}d\alpha=-\sum_{j=1}^{k}(p^{*}d\xi_j)^{\flat}\Pi_{G}^{\sharp}\big[\big[\cdots\big[p^{*}\eta,p^{*}\xi_1\big]_{\Pi_G},\cdots,\widehat{p^{*}\xi_j},\cdots,p^{*}\xi_k\big]_{\Pi_G},p^{*}\xi_{k+1}\big]_{\Pi_G}.
\]
\end{lemma}
\begin{proof}
We proceed by induction. For $k=1$ we have
\[
\alpha=\big[p^{*}\eta,p^{*}\xi_1\big]_{\Pi_G}=\iota_{\Pi_{G}^{\sharp}(p^{*}\eta)}p^{*}d\xi_1,
\]
as in \eqref{eq:induction1} above. Using some Cartan calculus, we get
\begin{align*}
\iota_{\Pi_{G}^{\sharp}(p^{*}\xi_{2})}d\alpha&=\iota_{\Pi_{G}^{\sharp}(p^{*}\xi_{2})}d\iota_{\Pi_{G}^{\sharp}(p^{*}\eta)}p^{*}d\xi_1\\
&=\iota_{\Pi_{G}^{\sharp}(p^{*}\xi_{2})}\pounds_{\Pi_{G}^{\sharp}(p^{*}\eta)}p^{*}d\xi_1\\
&=\Big(\pounds_{\Pi_{G}^{\sharp}(p^{*}\eta)}\iota_{\Pi_{G}^{\sharp}(p^{*}\xi_{2})}-\iota_{\big[\Pi_{G}^{\sharp}(p^{*}\eta),\Pi_{G}^{\sharp}(p^{*}\xi_{2})\big]}\Big)p^{*}d\xi_1\\
&=-(p^{*}d\xi_1)^{\flat}\Pi_{G}^{\sharp}\big([p^{*}\eta,p^{*}\xi_2]_{\Pi_G}\big).
\end{align*}
The last equality uses that $\Pi_{G}^{\sharp}(p^{*}\xi_{2})$ is vertical by Lemma~\ref{lem:formulas} and that $\Pi_G^{\sharp}$ intertwines the Lie bracket of vector fields and the Koszul bracket of one-forms. This proves the case $k=1$.
 Assuming that the lemma holds for some $k\geq 1$, pick $\eta\in\Gamma(G^{*})$ and $\xi_1,\ldots,\xi_{k+2}\in\Gamma(T^{*}\mathcal{F})$. In this case, we have
 \[
 \alpha=\big[\big[\cdots\big[p^{*}\eta,p^{*}\xi_1\big]_{\Pi_G},\cdots,p^{*}\xi_k\big]_{\Pi_G},p^{*}\xi_{k+1}\big]_{\Pi_G}
:=\big[\gamma,p^{*}\xi_{k+1}\big]_{\Pi_G}.
 \]
 Using the definition of the Koszul bracket and the fact that $d^{2}=0$, we get
 \begin{align}\label{eq:sharp}
 \iota_{\Pi_{G}^{\sharp}(p^{*}\xi_{k+2})}d\alpha&=\iota_{\Pi_{G}^{\sharp}(p^{*}\xi_{k+2})}d\left(\iota_{\Pi_{G}^{\sharp}(\gamma)}p^{*}d\xi_{k+1}-\iota_{\Pi_{G}^{\sharp}(p^{*}\xi_{k+1})}d\gamma\right)\nonumber\\
 &=\iota_{\Pi_{G}^{\sharp}(p^{*}\xi_{k+2})}\pounds_{\Pi_{G}^{\sharp}(\gamma)}p^{*}d\xi_{k+1}-\iota_{\Pi_{G}^{\sharp}(p^{*}\xi_{k+2})}\pounds_{\Pi_{G}^{\sharp}(p^{*}\xi_{k+1})}d\gamma\nonumber\\
 &=-\iota_{\big[\Pi_{G}^{\sharp}(\gamma),\Pi_{G}^{\sharp}(p^{*}\xi_{k+2})\big]}p^{*}d\xi_{k+1}-\pounds_{\Pi_{G}^{\sharp}(p^{*}\xi_{k+1})}\iota_{\Pi_{G}^{\sharp}(p^{*}\xi_{k+2})}d\gamma.
 \end{align}
 To obtain the first term in the last equality, we used that $\Pi_{G}^{\sharp}(p^{*}\xi_{k+2})$ is vertical by Lemma~\ref{lem:formulas}. For the second term in the last equality, we use that the Lie bracket of $\Pi_{G}^{\sharp}(p^{*}\xi_{k+1})$ and $\Pi_{G}^{\sharp}(p^{*}\xi_{k+2})$ vanishes because both are vertical, fiberwise constant vector fields by Lemma~\ref{lem:formulas}. By the induction hypothesis, we have that
 \[
 \iota_{\Pi_{G}^{\sharp}(p^{*}\xi_{k+2})}d\gamma=-\sum_{j=1}^{k}(p^{*}d\xi_j)^{\flat}\Pi_{G}^{\sharp}\big[\big[\cdots\big[p^{*}\eta,p^{*}\xi_1\big]_{\Pi_G},\cdots,\widehat{p^{*}\xi_j},\cdots,p^{*}\xi_k\big]_{\Pi_G},p^{*}\xi_{k+2}\big]_{\Pi_G}.
 \]
 Hence, the second term in the expression \eqref{eq:sharp} becomes
 \begin{align}\label{eq:expr-aux}
 &\sum_{j=1}^{k}\pounds_{\Pi_{G}^{\sharp}(p^{*}\xi_{k+1})}\iota_{\Pi_{G}^{\sharp}\big[\big[\cdots\big[p^{*}\eta,p^{*}\xi_1\big]_{\Pi_G},\cdots,\widehat{p^{*}\xi_j},\cdots,p^{*}\xi_k\big]_{\Pi_G},p^{*}\xi_{k+2}\big]_{\Pi_G}}p^{*}d\xi_j\nonumber\\
 &\hspace{0.2cm}=\sum_{j=1}^{k}\Big(\iota_{\Pi_{G}^{\sharp}\big[\big[\cdots\big[p^{*}\eta,p^{*}\xi_1\big]_{\Pi_G},\cdots,\widehat{p^{*}\xi_j},\cdots,p^{*}\xi_k\big]_{\Pi_G},p^{*}\xi_{k+2}\big]_{\Pi_G}}\pounds_{\Pi_{G}^{\sharp}(p^{*}\xi_{k+1})}p^{*}d\xi_j\nonumber\\
 &\hspace{2cm}+\iota_{\big[\Pi_{G}^{\sharp}(p^{*}\xi_{k+1}),\Pi_{G}^{\sharp}\big[\big[\cdots\big[p^{*}\eta,p^{*}\xi_1\big]_{\Pi_G},\cdots,\widehat{p^{*}\xi_j},\cdots,p^{*}\xi_k\big]_{\Pi_G},p^{*}\xi_{k+2}\big]_{\Pi_G}\big]}p^{*}d\xi_j\Big).
 \end{align}
 Since $\Pi_{G}^{\sharp}(p^{*}\xi_{k+1})$ is a vertical vector field by Lemma~\ref{lem:formulas}, the Lie derivative $\pounds_{\Pi_{G}^{\sharp}(p^{*}\xi_{k+1})}p^{*}d\xi_j$ appearing above vanishes. Therefore the expression \eqref{eq:expr-aux} reduces to
 \begin{equation}\label{eq:second-term}
 \sum_{j=1}^{k}\iota_{\Pi_{G}^{\sharp}\big[p^{*}\xi_{k+1},\big[\big[\cdots\big[p^{*}\eta,p^{*}\xi_1\big]_{\Pi_G},\cdots,\widehat{p^{*}\xi_j},\cdots,p^{*}\xi_k\big]_{\Pi_G},p^{*}\xi_{k+2}\big]_{\Pi_G}\big]_{\Pi_G}}p^{*}d\xi_j.
 \end{equation}
 By the Jacobi identity, we have that
 \begin{align*}
 &\big[p^{*}\xi_{k+1},\big[\big[\cdots\big[p^{*}\eta,p^{*}\xi_1\big]_{\Pi_G},\cdots,\widehat{p^{*}\xi_j},\cdots,p^{*}\xi_k\big]_{\Pi_G},p^{*}\xi_{k+2}\big]_{\Pi_G}\big]_{\Pi_G}\\
 &\hspace{1cm}=-\big[\big[\cdots\big[p^{*}\eta,p^{*}\xi_1\big]_{\Pi_G},\cdots,\widehat{p^{*}\xi_j},\cdots,p^{*}\xi_k\big]_{\Pi_G},\big[p^{*}\xi_{k+2},p^{*}\xi_{k+1}\big]_{\Pi_G}\big]_{\Pi_G}\\
 &\hspace{1.5cm}-\big[p^{*}\xi_{k+2},\big[p^{*}\xi_{k+1},\big[\cdots\big[p^{*}\eta,p^{*}\xi_1\big]_{\Pi_G},\cdots,\widehat{p^{*}\xi_j},\cdots,p^{*}\xi_k\big]_{\Pi_G}\big]_{\Pi_G}\big]_{\Pi_G}.
 \end{align*}
 Since $\Omega^{\bullet}(\mathcal{F})[1]\subset\big(\Omega^{\bullet}(U)[1],[-,-]_{\Pi_G}\big)$ is an abelian Lie subalgebra, the first term above vanishes. Using skew-symmetry of the Koszul bracket, we are left with the equality
 \begin{align*}
 &\big[p^{*}\xi_{k+1},\big[\big[\cdots\big[p^{*}\eta,p^{*}\xi_1\big]_{\Pi_G},\cdots,\widehat{p^{*}\xi_j},\cdots,p^{*}\xi_k\big]_{\Pi_G},p^{*}\xi_{k+2}\big]_{\Pi_G}\big]_{\Pi_G}\\
 &\hspace{1cm}=-\big[\big[\big[\cdots\big[p^{*}\eta,p^{*}\xi_1\big]_{\Pi_G},\cdots,\widehat{p^{*}\xi_j},\cdots,p^{*}\xi_k\big]_{\Pi_G},p^{*}\xi_{k+1}\big]_{\Pi_G},p^{*}\xi_{k+2}\big]_{\Pi_G}.
 \end{align*}
 In conclusion, the second term in \eqref{eq:sharp}, is given by the expression
 \begin{align*}
 -\sum_{j=1}^{k}(p^{*}d\xi_j)^{\flat}\Pi_{G}^{\sharp}\big[\big[\big[\cdots\big[p^{*}\eta,p^{*}\xi_1\big]_{\Pi_G},\cdots,\widehat{p^{*}\xi_j},\cdots,p^{*}\xi_k\big]_{\Pi_G},p^{*}\xi_{k+1}\big]_{\Pi_G},p^{*}\xi_{k+2}\big]_{\Pi_G}.
 \end{align*}
 Inserting this expression into equation \eqref{eq:sharp}, we finally obtain
 \begin{align*}
 &\iota_{\Pi_{G}^{\sharp}(p^{*}\xi_{k+2})}d\alpha\\
 &\hspace{0.5cm}=-\sum_{j=1}^{k}(p^{*}d\xi_j)^{\flat}\Pi_{G}^{\sharp}\big[\big[\big[\cdots\big[p^{*}\eta,p^{*}\xi_1\big]_{\Pi_G},\cdots,\widehat{p^{*}\xi_j},\cdots,p^{*}\xi_k\big]_{\Pi_G},p^{*}\xi_{k+1}\big]_{\Pi_G},p^{*}\xi_{k+2}\big]_{\Pi_G}\\
 &\hspace{1cm}-(p^{*}d\xi_{k+1})^{\flat}\Pi_{G}^{\sharp}\big[\big[\cdots\big[p^{*}\eta,p^{*}\xi_1\big]_{\Pi_G},\cdots,p^{*}\xi_k\big]_{\Pi_G},p^{*}\xi_{k+2}\big]_{\Pi_G}\\
 &\hspace{0.5cm}=-\sum_{j=1}^{k+1}(p^{*}d\xi_j)^{\flat}\Pi_{G}^{\sharp}\big[\big[\cdots\big[p^{*}\eta,p^{*}\xi_1\big]_{\Pi_G},\cdots,\widehat{p^{*}\xi_j},\cdots,p^{*}\xi_{k+1}\big]_{\Pi_G},p^{*}\xi_{k+2}\big]_{\Pi_G}.\qedhere
 \end{align*}
\end{proof}

Using Lemma~\ref{lem:one} and Lemma~\ref{lem:two}, we obtain the following result describing the effect of applying iterated Koszul brackets to elements in $p^{*}\big(\Gamma(G^{*})\big)\times p^{*}\big(\Gamma(T^{*}\mathcal{F})\big)\times\cdots\times p^{*}\big(\Gamma(T^{*}\mathcal{F})\big)$.

\begin{prop}\label{prop:GFF}
Let $\eta\in\Gamma(G^{*})$ and $\xi_1,\ldots,\xi_k\in\Gamma(T^{*}\mathcal{F})$ for $k\geq 1$. We then have
\[
\big[\cdots\big[p^{*}\eta,p^{*}\xi_1\big]_{\Pi_G},\cdots,p^{*}\xi_k\big]_{\Pi_G}=\sum_{\sigma\in S_k}\big(p^{*}d\xi_{\sigma(1)}\big)^{\flat}\Pi_{G}^{\sharp}\big(p^{*}d\xi_{\sigma(2)}\big)^{\flat}\Pi_{G}^{\sharp}\cdots\big(p^{*}d\xi_{\sigma(k)}\big)^{\flat}\Pi_{G}^{\sharp}(p^{*}\eta).
\]
\end{prop}
\begin{proof}
We proceed by induction. For $k=1$ we have
\[
\big[p^{*}\eta,p^{*}\xi\big]_{\Pi_G}=\iota_{\Pi_{G}^{\sharp}(p^{*}\eta)}p^{*}d\xi=\big(p^{*}d\xi\big)^{\flat}\Pi_{G}^{\sharp}(p^{*}\eta).
\]
To obtain the first equality, we use the same reasoning as the one that lead to equation \eqref{eq:induction1}. This proves the case $k=1$. Assuming that the statement holds for some value of $k\geq 1$, pick $\eta\in\Gamma(G^{*})$ and $\xi_1,\ldots,\xi_{k+1}\in\Gamma(T^{*}\mathcal{F})$. We now have to consider
\[
\big[\big[\cdots\big[p^{*}\eta,p^{*}\xi_1\big]_{\Pi_G},\cdots,p^{*}\xi_k\big]_{\Pi_G},p^{*}\xi_{k+1}\big]_{\Pi_G}
:=\big[\gamma,p^{*}\xi_{k+1}\big]_{\Pi_G}.
\]
We compute
\begin{align*}
\big[\gamma,p^{*}\xi_{k+1}\big]_{\Pi_G}&=\iota_{\Pi_{G}^{\sharp}(\gamma)}p^{*}d\xi_{k+1}-\iota_{\Pi_{G}^{\sharp}(p^{*}\xi_{k+1})}d\gamma+d\langle\Pi_G,\gamma\wedge p^{*}\xi_{k+1}\rangle\nonumber\\
&=\iota_{\Pi_{G}^{\sharp}(\gamma)}p^{*}d\xi_{k+1}-\iota_{\Pi_{G}^{\sharp}(p^{*}\xi_{k+1})}d\gamma\nonumber\\
&=\big(p^{*}d\xi_{k+1}\big)^{\flat}\Pi_{G}^{\sharp}\big[\cdots\big[p^{*}\eta,p^{*}\xi_1\big]_{\Pi_G},\cdots,p^{*}\xi_k\big]_{\Pi_G}\nonumber\\
&\hspace{0.5cm}+\sum_{j=1}^{k}(p^{*}d\xi_j)^{\flat}\Pi_{G}^{\sharp}\big[\big[\cdots\big[p^{*}\eta,p^{*}\xi_1\big]_{\Pi_G},\cdots,\widehat{p^{*}\xi_j},\cdots,p^{*}\xi_k\big]_{\Pi_G},p^{*}\xi_{k+1}\big]_{\Pi_G}.
\end{align*}
The second equality holds because of Lemma~\ref{lem:one} and Lemma~\ref{lem:formulas}, which together state that $\gamma$ vanishes on the vertical vector field $\Pi_{G}^{\sharp}(p^{*}\xi_{k+1})$. The third equality holds by Lemma~\ref{lem:two}. By the induction hypothesis, the above expression is equal to
\begin{align*}
&\big(p^{*}d\xi_{k+1}\big)^{\flat}\Pi_{G}^{\sharp}\Bigg(\sum_{\sigma\in S_k}\big(p^{*}d\xi_{\sigma(1)}\big)^{\flat}\Pi_{G}^{\sharp}\big(p^{*}d\xi_{\sigma(2)}\big)^{\flat}\Pi_{G}^{\sharp}\cdots\big(p^{*}d\xi_{\sigma(k)}\big)^{\flat}\Pi_{G}^{\sharp}(p^{*}\eta)\Bigg)\\
&\hspace{0.5cm}+\sum_{j=1}^{k}(p^{*}d\xi_j)^{\flat}\Pi_{G}^{\sharp}\Bigg(\sum_{\substack{\sigma\in S_{k+1}\\ \sigma(j)=j}}\big(p^{*}d\xi_{\sigma(1)}\big)^{\flat}\Pi_{G}^{\sharp}\cdots\widehat{\big(p^{*}d\xi_{\sigma(j)}\big)^{\flat}\Pi_{G}^{\sharp}}\cdots\big(p^{*}d\xi_{\sigma(k+1)}\big)^{\flat}\Pi_{G}^{\sharp}(p^{*}\eta)\Bigg)\\
&=\sum_{j=1}^{k+1}(p^{*}d\xi_j)^{\flat}\Pi_{G}^{\sharp}\Bigg(\sum_{\substack{\sigma\in S_{k+1}\\ \sigma(j)=j}}\big(p^{*}d\xi_{\sigma(1)}\big)^{\flat}\Pi_{G}^{\sharp}\cdots\widehat{\big(p^{*}d\xi_{\sigma(j)}\big)^{\flat}\Pi_{G}^{\sharp}}\cdots\big(p^{*}d\xi_{\sigma(k+1)}\big)^{\flat}\Pi_{G}^{\sharp}(p^{*}\eta)\Bigg)\\
&=\sum_{\sigma\in S_{k+1}}\big(p^{*}d\xi_{\sigma(1)}\big)^{\flat}\Pi_{G}^{\sharp}\big(p^{*}d\xi_{\sigma(2)}\big)^{\flat}\Pi_{G}^{\sharp}\cdots\big(p^{*}d\xi_{\sigma(k+1)}\big)^{\flat}\Pi_{G}^{\sharp}(p^{*}\eta).
\end{align*}
To justify the last equality, view permutations $\sigma\in S_{k+1}$ as rearrangements of $(1,\ldots,k+1)$. The penultimate expression above indeed runs through all rearrangements of $(1,\ldots,k+1)$, first listing those starting with $1$, then those starting with $2$,\ldots This finishes the proof.
\end{proof}

Comparing Prop.~\ref{prop:GFF} with Equation~\eqref{eq:prop:1.6-1.7-1.8:prop1.7} in Prop.~\ref{prop:1.6-1.7-1.8}, we obtain the following.

\begin{cor}\label{cor:equal}
Let $\eta\in\Gamma(G^{*})$ and $\xi_1,\ldots,\xi_k\in\Gamma(T^{*}\mathcal{F})$ for $k\geq 1$. We then have
\[
\big[\cdots\big[p^{*}\eta,p^{*}\xi_1\big]_{\Pi_G},\cdots,p^{*}\xi_k\big]_{\Pi_G}=(-1)^{k}\big(e^{R_{\Pi_G}}\big)_{k+1}(p^{*}\eta\odot p^{*}d\xi_1\cdots\odot p^{*}d\xi_k).
\]
\end{cor}

Finally, we can now show that the equality \eqref{eq:first-eq} holds true.

\begin{prop}
Let $k\geq 2$ and assume that $\xi_1,\ldots,\xi_k\in\Omega^{1}(\mathcal{F})$. We then have
\[
\big[\cdots\big[p^{*}d_{1,0}\xi_1,p^{*}\xi_2\big]_{\Pi_G},\cdots,p^{*}\xi_k\big]_{\Pi_G}=\big(e^{-R_{\Pi_{G}}}\big)_{k}\big(p^{*}d_{1,0}\xi_1\odot p^{*}d\xi_2\odot\cdots\odot p^{*}d\xi_k\big).
\]
\end{prop}
\begin{proof}
We may assume that $d_{1,0}\xi_1=\eta\wedge\alpha$, where $\eta\in\Gamma(G^{*})$ and $\alpha\in\Gamma(T^{*}\mathcal{F})$. We compute
\begin{align*}
\big[\cdots\big[p^{*}d_{1,0}\xi_1,p^{*}\xi_2\big]_{\Pi_G},\cdots,p^{*}\xi_k\big]_{\Pi_G}&=\big[\cdots\big[p^{*}\eta\wedge p^{*}\alpha,p^{*}\xi_2\big]_{\Pi_G},\cdots,p^{*}\xi_k\big]_{\Pi_G}\\
&=\big[\cdots\big[p^{*}\eta,p^{*}\xi_2\big]_{\Pi_G},\cdots,p^{*}\xi_k\big]_{\Pi_G}\wedge p^{*}\alpha\\
&=(-1)^{k-1}\big(e^{R_{\Pi_G}}\big)_{k}(p^{*}\eta\odot p^{*}d\xi_2\cdots\odot p^{*}d\xi_k)\wedge p^{*}\alpha\\
&=\big(e^{-R_{\Pi_G}}\big)_{k}(p^{*}\eta\odot p^{*}d\xi_2\cdots\odot p^{*}d\xi_k)\wedge p^{*}\alpha\\
&=\big(e^{-R_{\Pi_G}}\big)_{k}(p^{*}\eta\wedge p^{*}\alpha\odot p^{*}d\xi_2\cdots\odot p^{*}d\xi_k)\\
&=\big(e^{-R_{\Pi_{G}}}\big)_{k}\big(p^{*}d_{1,0}\xi_1\odot p^{*}d\xi_2\odot\cdots\odot p^{*}d\xi_k\big).
\end{align*}
In the second equality, we used the derivation property \eqref{eq:der-koszul1} of the Koszul bracket along with the fact that $\Omega^{\bullet}(\mathcal{F})[1]\subset\big(\Omega^{\bullet}(U)[1],[-,-]_{\Pi_G}\big)$ is an abelian Lie subalgebra. The third equality holds by Cor.~\ref{cor:equal} and the fifth equality by Lemma~\ref{lem:aux}. This finishes the proof.
\end{proof}

\vspace{0.1cm}
\noindent
\emph{2.2.1~b) \underline{Establishing the equality \eqref{eq:second-eq}.}} We first need an auxiliary result which will be helpful to study the left hand side of equation \eqref{eq:second-eq}. To prove it, we use an elementary observation concerning shuffle permutations, which we state here for convenience. Recall that the space of $(k,l)$-shuffles $S_{(k,l)}$ consists of those permutations $\big(\sigma(1),\ldots,\sigma(k),\sigma(k+1),\ldots,\sigma(k+l)\big)$ of $(1,2,\ldots,k+l)$ satisfying the condition that
\[
\sigma(1)<\sigma(2)<\cdots<\sigma(k)\hspace{1cm}\text{and}\hspace{1cm}\sigma(k+1)<\sigma(k+2)<\cdots<\sigma(k+l).
\]
The observation that we need is the fact that the space of shuffles $S_{(j,k+1-j)}$ can be defined recursively via an insertion method. Indeed, note that $S_{(j,k+1-j)}$ consists of the following:
\begin{enumerate}[i)]
\item $\big(\sigma(1),\ldots,\sigma(j),\sigma(j+1),\ldots,\sigma(k),k+1\big)$ for $\sigma\in S_{(j,k-j)}$.
\item $\big(\sigma(1),\ldots,\sigma(j-1),k+1,\sigma(j),\ldots,\sigma(k)\big)$ for $\sigma\in S_{(j-1,k+1-j)}$.
\end{enumerate}

\begin{lemma}\label{lem:shuffles}
Assume that $\alpha_1,\alpha_2,\beta_1,\ldots,\beta_k\in\Omega^{1}(U)$ for $k\geq 1$. We then have
\begin{align*}
&\big[\cdots\big[\alpha_1\wedge \alpha_2 ,\beta_1\big]_{\Pi_G},\cdots,\beta_k\big]_{\Pi_G}\\
&\hspace{0.5cm}=\alpha_1\wedge \big[\cdots\big[\alpha_2,\beta_1\big]_{\Pi_G},\ldots,\beta_k\big]_{\Pi_G}\\
&\hspace{1cm}+\sum_{j=1}^{k-1}\sum_{\sigma\in S_{(j,k-j)}}\big[\cdots\big[\alpha_1,\beta_{\sigma(1)}\big]_{\Pi_G},\cdots,\beta_{\sigma(j)}\big]_{\Pi_G}\wedge\big[\cdots\big[\alpha_2 ,\beta_{\sigma(j+1)}\big]_{\Pi_G},\cdots,\beta_{\sigma(k)}\big]_{\Pi_G}\\
&\hspace{1cm}+\big[\cdots\big[\alpha_1,\beta_1\big]_{\Pi_G},\ldots,\beta_k\big]_{\Pi_G}\wedge\alpha_2.
\end{align*}
\end{lemma}
\begin{proof}
We proceed by induction. For $k=1$, the derivation rule \eqref{eq:der-koszul1} implies that
\[
\big[\alpha_1\wedge \alpha_2 ,\beta\big]_{\Pi_G}=\alpha_1\wedge\big[\alpha_2,\beta\big]_{\Pi_G}+\big[\alpha_1 ,\beta\big]_{\Pi_G}\wedge\alpha_2,
\]
which is exactly the formula we needed to prove. Assuming that the statement holds for some $k\geq 1$, take $\alpha_1,\alpha_2,\beta_1,\ldots,\beta_{k+1}\in\Omega^{1}(U)$. Using the induction hypothesis, we get 
\begin{align}\label{eq:IH}
&\scalemath{0.95}{\big[\big[\cdots\big[\alpha_1\wedge \alpha_2 ,\beta_1\big]_{\Pi_G},\cdots,\beta_k\big]_{\Pi_G},\beta_{k+1}\big]_{\Pi_G}}\nonumber\\
&\hspace{0.2cm}\scalemath{0.95}{=\Big[\alpha_1\wedge\big[\cdots\big[\alpha_2 ,\beta_1\big]_{\Pi_G},\cdots,\beta_k\big]_{\Pi_G},\beta_{k+1}\Big]_{\Pi_G}}\nonumber\\
&\hspace{0.5cm}\scalemath{0.95}{+\sum_{j=1}^{k-1}\sum_{\sigma\in S_{(j,k-j)}}\Big[\big[\cdots\big[\alpha_1,\beta_{\sigma(1)}\big]_{\Pi_G},\cdots,\beta_{\sigma(j)}\big]_{\Pi_G}\wedge\big[\cdots\big[\alpha_2 ,\beta_{\sigma(j+1)}\big]_{\Pi_G},\cdots,\beta_{\sigma(k)}\big]_{\Pi_G},\beta_{k+1}\Big]_{\Pi_G}}\nonumber\\
&\hspace{0.5cm}\scalemath{0.95}{+\Big[\big[\cdots\big[\alpha_1 ,\beta_1\big]_{\Pi_G},\cdots,\beta_k\big]_{\Pi_G}\wedge\alpha_2,\beta_{k+1}\Big]_{\Pi_G}}\nonumber\\
&\hspace{0.2cm}\scalemath{0.95}{=\alpha_1\wedge\big[\big[\big[\alpha_2 ,\beta_1\big]_{\Pi_G},\cdots,\beta_k\big]_{\Pi_G},\beta_{k+1}\big]_{\Pi_G}+\big[\alpha_1,\beta_{k+1}\big]_{\Pi_G}\wedge\big[\big[\alpha_2 ,\beta_1\big]_{\Pi_G},\cdots,\beta_k\big]_{\Pi_G}}\nonumber\\
&\hspace{0.5cm}\scalemath{0.95}{+\sum_{j=1}^{k-1}\sum_{\sigma\in S_{(j,k-j)}}\big[\cdots\big[\alpha_1,\beta_{\sigma(1)}\big]_{\Pi_G},\cdots,\beta_{\sigma(j)}\big]_{\Pi_G}\wedge\Big[\big[\cdots\big[\alpha_2 ,\beta_{\sigma(j+1)}\big]_{\Pi_G},\cdots,\beta_{\sigma(k)}\big]_{\Pi_G},\beta_{k+1}\Big]_{\Pi_G}}\nonumber\\
&\hspace{0.5cm}\scalemath{0.95}{+\sum_{j=1}^{k-1}\sum_{\sigma\in S_{(j,k-j)}}\Big[\big[\cdots\big[\alpha_1,\beta_{\sigma(1)}\big]_{\Pi_G},\cdots,\beta_{\sigma(j)}\big]_{\Pi_G},\beta_{k+1}\Big]_{\Pi_G}\wedge\big[\cdots\big[\alpha_2 ,\beta_{\sigma(j+1)}\big]_{\Pi_G},\cdots,\beta_{\sigma(k)}\big]_{\Pi_G}}\nonumber\\
&\hspace{0.5cm}\scalemath{0.95}{+\big[\cdots\big[\alpha_1 ,\beta_1\big]_{\Pi_G},\cdots,\beta_k\big]_{\Pi_G}\wedge\big[\alpha_2,\beta_{k+1}\big]_{\Pi_G}+\big[\big[\big[\alpha_1 ,\beta_1\big]_{\Pi_G},\cdots,\beta_k\big]_{\Pi_G},\beta_{k+1}\big]_{\Pi_G}\wedge\alpha_2}.
\end{align}
Using the above observation concerning shuffle permutations, we now remark that
\begin{align*}
&\big[\alpha_1,\beta_{k+1}\big]_{\Pi_G}\wedge\big[\big[\alpha_2 ,\beta_1\big]_{\Pi_G},\cdots,\beta_k\big]_{\Pi_G}\\
&\hspace{0.5cm}+\sum_{\sigma\in S_{(1,k-1)}}\big[\alpha_1,\beta_{\sigma(1)}\big]_{\Pi_G}\wedge\Big[\big[\cdots\big[\alpha_2 ,\beta_{\sigma(2)}\big]_{\Pi_G},\cdots,\beta_{\sigma(k)}\big]_{\Pi_G},\beta_{k+1}\Big]_{\Pi_G}\\
&=\sum_{\sigma\in S_{(1,k)}}\big[\alpha_1,\beta_{\sigma(1)}\big]_{\Pi_G}\wedge\big[\cdots\big[\alpha_2 ,\beta_{\sigma(2)}\big]_{\Pi_G},\cdots,\beta_{\sigma(k+1)}\big]_{\Pi_G}
\end{align*}
and similarly we have
\begin{align*}
&\sum_{\sigma\in S_{(k-1,1)}}\Big[\big[\cdots\big[\alpha_1,\beta_{\sigma(1)}\big]_{\Pi_G},\cdots,\beta_{\sigma(k-1)}\big]_{\Pi_G},\beta_{k+1}\Big]_{\Pi_G}\wedge\big[\alpha_2 ,\beta_{\sigma(k)}\big]_{\Pi_G}\\
&\hspace{0.5cm}+\big[\cdots\big[\alpha_1 ,\beta_1\big]_{\Pi_G},\cdots,\beta_k\big]_{\Pi_G}\wedge\big[\alpha_2,\beta_{k+1}\big]_{\Pi_G}\\
&=\sum_{\sigma\in S_{(k,1)}}\big[\cdots\big[\alpha_1,\beta_{\sigma(1)}\big]_{\Pi_G},\cdots,\beta_{\sigma(k)}\big]_{\Pi_G}\wedge\big[\alpha_2 ,\beta_{\sigma(k+1)}\big]_{\Pi_G}.
\end{align*}
Hence the expression \eqref{eq:IH} becomes
\begin{align}\label{eq:exx}
&\scalemath{0.93}{\alpha_1\wedge\big[\big[\big[\alpha_2 ,\beta_1\big]_{\Pi_G},\cdots,\beta_k\big]_{\Pi_G},\beta_{k+1}\big]_{\Pi_G}}\nonumber\\
&\hspace{0.5cm}\scalemath{0.93}{+\sum_{\sigma\in S_{(1,k)}}\big[\alpha_1,\beta_{\sigma(1)}\big]_{\Pi_G}\wedge\big[\cdots\big[\alpha_2 ,\beta_{\sigma(2)}\big]_{\Pi_G},\cdots,\beta_{\sigma(k+1)}\big]_{\Pi_G}}\nonumber\\
&\hspace{0.5cm}\scalemath{0.93}{+\sum_{j=2}^{k-1}\sum_{\sigma\in S_{(j,k-j)}}\big[\cdots\big[\alpha_1,\beta_{\sigma(1)}\big]_{\Pi_G},\cdots,\beta_{\sigma(j)}\big]_{\Pi_G}\wedge\Big[\big[\cdots\big[\alpha_2 ,\beta_{\sigma(j+1)}\big]_{\Pi_G},\cdots,\beta_{\sigma(k)}\big]_{\Pi_G},\beta_{k+1}\Big]_{\Pi_G}}\nonumber\\
&\hspace{0.5cm}\scalemath{0.93}{+\sum_{j=1}^{k-2}\sum_{\sigma\in S_{(j,k-j)}}\Big[\big[\cdots\big[\alpha_1,\beta_{\sigma(1)}\big]_{\Pi_G},\cdots,\beta_{\sigma(j)}\big]_{\Pi_G},\beta_{k+1}\Big]_{\Pi_G}\wedge\big[\cdots\big[\alpha_2 ,\beta_{\sigma(j+1)}\big]_{\Pi_G},\cdots,\beta_{\sigma(k)}\big]_{\Pi_G}}\nonumber\\
&\hspace{0.5cm}\scalemath{0.93}{+\sum_{\sigma\in S_{(k,1)}}\big[\cdots\big[\alpha_1,\beta_{\sigma(1)}\big]_{\Pi_G},\cdots,\beta_{\sigma(k)}\big]_{\Pi_G}\wedge\big[\alpha_2 ,\beta_{\sigma(k+1)}\big]_{\Pi_G}}\nonumber\\
&\hspace{0.5cm}\scalemath{0.93}{+\big[\big[\big[\alpha_1 ,\beta_1\big]_{\Pi_G},\cdots,\beta_k\big]_{\Pi_G},\beta_{k+1}\big]_{\Pi_G}\wedge\alpha_2}.
\end{align}
Now note that
\begin{align*}
&\scalemath{0.93}{\sum_{j=2}^{k-1}\sum_{\sigma\in S_{(j,k-j)}}\big[\cdots\big[\alpha_1,\beta_{\sigma(1)}\big]_{\Pi_G},\cdots,\beta_{\sigma(j)}\big]_{\Pi_G}\wedge\Big[\big[\cdots\big[\alpha_2 ,\beta_{\sigma(j+1)}\big]_{\Pi_G},\cdots,\beta_{\sigma(k)}\big]_{\Pi_G},\beta_{k+1}\Big]_{\Pi_G}}\\
&\hspace{0.5cm}\scalemath{0.93}{+\sum_{j=1}^{k-2}\sum_{\sigma\in S_{(j,k-j)}}\Big[\big[\cdots\big[\alpha_1,\beta_{\sigma(1)}\big]_{\Pi_G},\cdots,\beta_{\sigma(j)}\big]_{\Pi_G},\beta_{k+1}\Big]_{\Pi_G}\wedge\big[\cdots\big[\alpha_2 ,\beta_{\sigma(j+1)}\big]_{\Pi_G},\cdots,\beta_{\sigma(k)}\big]_{\Pi_G}}\\
&\scalemath{0.93}{=\sum_{j=2}^{k-1}\sum_{\sigma\in S_{(j,k-j)}}\big[\cdots\big[\alpha_1,\beta_{\sigma(1)}\big]_{\Pi_G},\cdots,\beta_{\sigma(j)}\big]_{\Pi_G}\wedge\Big[\big[\cdots\big[\alpha_2 ,\beta_{\sigma(j+1)}\big]_{\Pi_G},\cdots,\beta_{\sigma(k)}\big]_{\Pi_G},\beta_{k+1}\Big]_{\Pi_G}}\\
&\hspace{0.5cm}\scalemath{0.93}{+\sum_{j=2}^{k-1}\sum_{\sigma\in S_{(j-1,k+1-j)}}\Big[\big[\cdots\big[\alpha_1,\beta_{\sigma(1)}\big]_{\Pi_G},\cdots,\beta_{\sigma(j-1)}\big]_{\Pi_G},\beta_{k+1}\Big]_{\Pi_G}\wedge\big[\cdots\big[\alpha_2 ,\beta_{\sigma(j)}\big]_{\Pi_G},\cdots,\beta_{\sigma(k)}\big]_{\Pi_G}}\\
&\scalemath{0.93}{=\sum_{j=2}^{k-1}\sum_{\sigma\in S_{(j,k+1-j)}}\big[\cdots\big[\alpha_1,\beta_{\sigma(1)}\big]_{\Pi_G},\cdots,\beta_{\sigma(j)}\big]_{\Pi_G}\wedge\big[\cdots\big[\alpha_2 ,\beta_{\sigma(j+1)}\big]_{\Pi_G},\cdots,\beta_{\sigma(k+1)}\big]_{\Pi_G}},
\end{align*}
where the last equality holds by the above observation about shuffle permutations. It follows that the expression \eqref{eq:exx} simplifies to
\begin{align*}
	&\scalemath{0.93}{\alpha_1\wedge\big[\big[\big[\alpha_2 ,\beta_1\big]_{\Pi_G},\cdots,\beta_k\big]_{\Pi_G},\beta_{k+1}\big]_{\Pi_G}}\nonumber\\
	&\hspace{0.5cm}\scalemath{0.93}{+\sum_{\sigma\in S_{(1,k)}}\big[\alpha_1,\beta_{\sigma(1)}\big]_{\Pi_G}\wedge\big[\cdots\big[\alpha_2 ,\beta_{\sigma(2)}\big]_{\Pi_G},\cdots,\beta_{\sigma(k+1)}\big]_{\Pi_G}}\nonumber\\
	&\hspace{0.5cm}\scalemath{0.93}{+\sum_{j=2}^{k-1}\sum_{\sigma\in S_{(j,k+1-j)}}\big[\cdots\big[\alpha_1,\beta_{\sigma(1)}\big]_{\Pi_G},\cdots,\beta_{\sigma(j)}\big]_{\Pi_G}\wedge\big[\cdots\big[\alpha_2 ,\beta_{\sigma(j+1)}\big]_{\Pi_G},\cdots,\beta_{\sigma(k+1)}\big]_{\Pi_G}}\\
	&\hspace{0.5cm}\scalemath{0.93}{+\sum_{\sigma\in S_{(k,1)}}\big[\cdots\big[\alpha_1,\beta_{\sigma(1)}\big]_{\Pi_G},\cdots,\beta_{\sigma(k)}\big]_{\Pi_G}\wedge\big[\alpha_2 ,\beta_{\sigma(k+1)}\big]_{\Pi_G}}\nonumber\\
	&\hspace{0.5cm}\scalemath{0.93}{+\big[\big[\big[\alpha_1 ,\beta_1\big]_{\Pi_G},\cdots,\beta_k\big]_{\Pi_G},\beta_{k+1}\big]_{\Pi_G}\wedge\alpha_2}\\
	&=\scalemath{0.93}{\alpha_1\wedge\big[\big[\big[\alpha_2 ,\beta_1\big]_{\Pi_G},\cdots,\beta_k\big]_{\Pi_G},\beta_{k+1}\big]_{\Pi_G}}\nonumber\\
	&\hspace{0.5cm}\scalemath{0.93}{+\sum_{j=1}^{k}\sum_{\sigma\in S_{(j,k+1-j)}}\big[\cdots\big[\alpha_1,\beta_{\sigma(1)}\big]_{\Pi_G},\cdots,\beta_{\sigma(j)}\big]_{\Pi_G}\wedge\big[\cdots\big[\alpha_2 ,\beta_{\sigma(j+1)}\big]_{\Pi_G},\cdots,\beta_{\sigma(k+1)}\big]_{\Pi_G}}\\
	&\hspace{0.5cm}\scalemath{0.93}{+\big[\big[\big[\alpha_1 ,\beta_1\big]_{\Pi_G},\cdots,\beta_k\big]_{\Pi_G},\beta_{k+1}\big]_{\Pi_G}\wedge\alpha_2}.\qedhere
\end{align*}
\end{proof}

We can now show that the equality \eqref{eq:second-eq} holds true.

\begin{prop}
Let $k\geq 2$ and assume that $\xi_1,\ldots,\xi_k\in\Omega^{1}(\mathcal{F})$. We then have
\[
\big[\cdots\big[p^{*}d_{2,-1}\xi_1,p^{*}\xi_2\big]_{\Pi_G},\cdots,p^{*}\xi_k\big]_{\Pi_G}=\big(e^{-R_{\Pi_{G}}}\big)_{k}\big(p^{*}d_{2,-1}\xi_1\odot p^{*}d\xi_2\odot\cdots\odot p^{*}d\xi_k\big).
\]
\end{prop}
\begin{proof}
We may assume that $d_{2,-1}\xi_1=\eta_1\wedge\eta_2$, where $\eta_1,\eta_2\in\Gamma(G^{*})$. We then have
\begin{align*}
\big[\cdots\big[p^{*}d_{2,-1}\xi_1,p^{*}\xi_2\big]_{\Pi_G},\cdots,p^{*}\xi_k\big]_{\Pi_G}&=\big[\cdots\big[p^{*}\eta_1\wedge p^{*}\eta_2,p^{*}\xi_2\big]_{\Pi_G},\cdots,p^{*}\xi_k\big]_{\Pi_G}\\
&=\big[\cdots\big[p^{*}\eta_1\wedge p^{*}\eta_2,p^{*}\tilde{\xi}_1\big]_{\Pi_G},\cdots,p^{*}\tilde{\xi}_{k-1}\big]_{\Pi_G},
\end{align*}
where $\tilde{\xi}_{j}:=\xi_{j+1}$ for $j=1,\ldots,k-1$. Using Lemma~\ref{lem:shuffles} and Cor.~\ref{cor:equal} we have that
\begin{align*}
&\scalemath{0.92}{\big[\cdots\big[p^{*}\eta_1\wedge p^{*}\eta_2,p^{*}\tilde{\xi}_1\big]_{\Pi_G},\cdots,p^{*}\tilde{\xi}_{k-1}\big]_{\Pi_G}}\\
&\scalemath{0.92}{=\sum_{j=0}^{k-1}\sum_{\sigma\in S_{(j,k-1-j)}}\big[\cdots\big[p^{*}\eta_1,p^{*}\tilde{\xi}_{\sigma(1)}\big]_{\Pi_G},\cdots,p^{*}\tilde{\xi}_{\sigma(j)}\big]_{\Pi_G}\wedge\big[\cdots\big[p^{*}\eta_2 ,p^{*}\tilde{\xi}_{\sigma(j+1)}\big]_{\Pi_G},\cdots,p^{*}\tilde{\xi}_{\sigma(k-1)}\big]_{\Pi_G}}\\
&\scalemath{0.92}{=\sum_{j=0}^{k-1}\sum_{\sigma\in S_{(j,k-1-j)}}(-1)^{j}\big(e^{R_{\Pi_G}}\big)_{j+1}(p^{*}\eta_1\odot p^{*}d\tilde{\xi}_{\sigma(1)}\cdots\odot p^{*}d\tilde{\xi}_{\sigma(j)})}\\
&\hspace{5cm}\scalemath{0.92}{\wedge(-1)^{k-1-j}\big(e^{R_{\Pi_G}}\big)_{k-j}(p^{*}\eta_2\odot p^{*}d\tilde{\xi}_{\sigma(j+1)}\cdots\odot p^{*}d\tilde{\xi}_{\sigma(k-1)})
}\\
&\scalemath{0.92}{=(-1)^{k-1}\sum_{j=0}^{k-1}\sum_{\sigma\in S_{(j,k-1-j)}}\big(e^{R_{\Pi_G}}\big)_{j+1}(p^{*}\eta_1\odot p^{*}d\tilde{\xi}_{\sigma(1)}\cdots\odot p^{*}d\tilde{\xi}_{\sigma(j)})}\\
&\hspace{5cm}\scalemath{0.92}{\wedge\big(e^{R_{\Pi_G}}\big)_{k-j}(p^{*}\eta_2\odot p^{*}d\tilde{\xi}_{\sigma(j+1)}\cdots\odot p^{*}d\tilde{\xi}_{\sigma(k-1)}).
}
\end{align*}
Invoking Prop.~\ref{prop:morphism-derived-poisson}, we see that the latter expression is precisely
\begin{align*}
&(-1)^{k-1}\big(e^{R_{\Pi_G}}\big)_{k}(p^{*}\eta_1\wedge p^{*}\eta_2\odot p^{*}d\tilde{\xi}_{1}\odot\cdots\odot p^{*}d\tilde{\xi}_{k-1})\\
&\hspace{0.4cm}=\big(e^{-R_{\Pi_G}}\big)_{k}(p^{*}\eta_1\wedge p^{*}\eta_2\odot p^{*}d\xi_{2}\odot\cdots\odot p^{*}d\xi_{k})\\
&\hspace{0.4cm}=\big(e^{-R_{\Pi_{G}}}\big)_{k}\big(p^{*}d_{2,-1}\xi_1\odot p^{*}d\xi_2\odot\cdots\odot p^{*}d\xi_k\big).\qedhere
\end{align*}
\end{proof}

Having established equations \eqref{eq:first-eq} and \eqref{eq:second-eq}, we obtain the main result of \S\ref{sec:first}.

\begin{cor}\label{cor:first}
For all $k\geq 2$ and $\xi_1,\ldots,\xi_k\in\Omega^{1}(\mathcal{F})$, we have that
\[
\big[\cdots\big[p^{*}d\xi_1,p^{*}\xi_2\big]_{\Pi_G},\cdots,p^{*}\xi_k\big]_{\Pi_G}=\big(e^{-R_{\Pi_{G}}}\big)_{k}\big(p^{*}d\xi_1\odot\cdots\odot p^{*}d\xi_k\big).
\]
\end{cor}

\subsubsection{Second case}\label{sec:second}
Using the work we did in \S\ref{sec:first}, the following result is immediate.

\begin{prop}\label{prop:second}
Let $f\in C^{\infty}(C)$ and $\xi_1,\ldots,\xi_{k-1}\in\Omega^{1}(\mathcal{F})$ for $k\geq 2$. We then have that
\[
\big[\cdots\big[p^{*}df,p^{*}\xi_1\big]_{\Pi_G},\cdots,p^{*}\xi_{k-1}\big]_{\Pi_G}=\big(e^{-R_{\Pi_{G}}}\big)_{k}\big(p^{*}df\odot p^{*}d\xi_1\odot\cdots\odot p^{*}d\xi_{k-1}\big).
\]
\end{prop}
\begin{proof}
Using that $\Omega^{\bullet}(\mathcal{F})[1]\subset\big(\Omega^{\bullet}(U)[1],[-,-]_{\Pi_G}\big)$ is abelian, we compute
\begin{align*}
\big[\cdots\big[p^{*}df,p^{*}\xi_1\big]_{\Pi_G},\cdots,p^{*}\xi_{k-1}\big]_{\Pi_G}&=\big[\cdots\big[p^{*}d_{1,0}f,p^{*}\xi_1\big]_{\Pi_G},\cdots,p^{*}\xi_{k-1}\big]_{\Pi_G}\\
&=(-1)^{k-1}\big(e^{R_{\Pi_{G}}}\big)_{k}(p^{*}d_{1,0}f\odot p^{*}d\xi_1\odot\cdots\odot p^{*}d\xi_{k-1})\\
&=\big(e^{-R_{\Pi_{G}}}\big)_{k}(p^{*}d_{1,0}f\odot p^{*}d\xi_1\odot\cdots\odot p^{*}d\xi_{k-1})\\
&=\big(e^{-R_{\Pi_{G}}}\big)_{k}\big(p^{*}df\odot p^{*}d\xi_1\odot\cdots\odot p^{*}d\xi_{k-1}\big)
\end{align*}
where the second equality holds by Cor.~\ref{cor:equal} and the last equality uses the result \eqref{eq:to-prove}.
\end{proof}

\subsubsection{Third case}\label{sec:third}
The last case we need to check towards proving Thm.~\ref{thm:main} is the following.

\begin{prop}\label{prop:third}
	For $f,g\in C^{\infty}(C)$ and $\xi_1,\ldots,\xi_{k-2}\in\Omega^{1}(\mathcal{F})$ with $k\geq 2$, we have that
	\[
	\big[\cdots\big[\big[p^{*}df,p^{*}g\big]_{\Pi_G},p^{*}\xi_1\big]_{\Pi_G},\ldots,p^{*}\xi_{k-2}\big]_{\Pi_G}=\big(e^{-R_{\Pi_{G}}}\big)_{k}(p^{*}df\odot p^{*}dg\odot p^{*}d\xi_1\odot\cdots\odot p^{*}d\xi_{k-2}).
	\]
\end{prop}

\begin{proof}
Using Equation~\eqref{eq:prop:1.6-1.7-1.8:prop1.8} in Prop.~\ref{prop:1.6-1.7-1.8}, we have
\begin{align*}
	&\scalemath{0.93}{\big(e^{-R_{\Pi_{G}}}\big)_{k}(p^{*}df\odot p^{*}dg\odot p^{*}d\xi_1\odot\cdots\odot p^{*}d\xi_{k-2})}\nonumber\\
	&\hspace{0.5cm}\scalemath{0.93}{=(-1)^{k}\big(e^{R_{\Pi_{G}}}\big)_{k}(p^\ast dg\odot p^\ast df\odot p^{*}d\xi_1\odot\cdots\odot p^{*}d\xi_{k-2})}\\
	&\hspace{0.5cm}\scalemath{0.93}{=(p^\ast dg)\left( \Pi_{G}^\sharp\left(\sum_{\sigma\in S_{k-2}}(p^\ast d\xi_{\sigma(1)})^{\flat}\Pi_{G}^\sharp\cdots(p^\ast d\xi_{\sigma(k-2)})^{\flat}\Pi_{G}^\sharp\right)(p^\ast df)\right)}\\
	&\hspace{0.5cm}\scalemath{0.93}{=\sum_{\sigma\in S_{k-2}}\left\langle\Pi_{G}^\sharp(p^\ast d\xi_{\sigma(1)})^{\flat}\Pi_{G}^\sharp\cdots(p^\ast d\xi_{\sigma(k-2)})^{\flat}\Pi_{G}^\sharp(p^\ast df),p^\ast dg \right\rangle}\\
	&\hspace{0.5cm}\scalemath{0.92}{=\sum_{\sigma\in S_{k-2}}\Pi_{G}\Big((p^{*}d\xi_{\sigma(1)})^{\flat}\Pi_{G}^{\sharp}\cdots(p^{*}d\xi_{\sigma(k-2)})^{\flat}\Pi_{G}^{\sharp}(p^{*}df),p^{*}dg\Big)}\\
	&\hspace{0.5cm}\scalemath{0.92}{=\sum_{\sigma\in S_{k-2}}\left[(p^{*}d\xi_{\sigma(1)})^{\flat}\Pi_{G}^{\sharp}\cdots(p^{*}d\xi_{\sigma(k-2)})^{\flat}\Pi_{G}^{\sharp}(p^{*}df),p^{*}g\right]_{\Pi_G}}\\
	&\hspace{0.5cm}\scalemath{0.92}{=\sum_{\sigma\in S_{k-2}}\left[(p^{*}d\xi_{\sigma(1)})^{\flat}\Pi_{G}^{\sharp}\cdots(p^{*}d\xi_{\sigma(k-2)})^{\flat}\Pi_{G}^{\sharp}(p^{*}d_{1,0}f),p^{*}g\right]_{\Pi_G}},
\end{align*}
where the last equality holds since $\Pi_{G}^{\sharp}(p^{*}d_{0,1}f)$ is vertical by Lemma~\ref{lem:formulas}.
Invoking Prop.~\ref{prop:GFF}, we can simplify further the above expression to obtain
\begin{align*}
	\scalemath{0.93}{\big(e^{-R_{\Pi_{G}}}\big)_{k}(p^{*}df\odot p^{*}dg\odot p^{*}d\xi_1\odot\cdots\odot p^{*}d\xi_{k-2})}&\scalemath{0.93}{=\big[\big[\cdots\big[p^{*}d_{1,0}f,p^{*}\xi_1\big]_{\Pi_G},\ldots,p^{*}\xi_{k-2}\big]_{\Pi_G},p^{*}g\big]_{\Pi_G}}\nonumber\\
&\scalemath{0.92}{=\big[\big[\cdots\big[p^{*}df,p^{*}\xi_1\big]_{\Pi_G},\ldots,p^{*}\xi_{k-2}\big]_{\Pi_G},p^{*}g\big]_{\Pi_G}
}\\
&\scalemath{0.92}{=\big[\cdots\big[\big[p^{*}df,p^{*}g\big]_{\Pi_G},p^{*}\xi_1\big]_{\Pi_G},\ldots,p^{*}\xi_{k-2}\big]_{\Pi_G}.	
}
\end{align*}
In the second equality, we used that $\Omega^{\bullet}(\mathcal{F})[1]\subset\big(\Omega^{\bullet}(U)[1],[-,-]_{\Pi_G}\big)$ is an abelian Lie subalgebra. In the last equality, we used graded symmetry of the operator 
\begin{align*}
\text{Op}_1:\Omega^{\bullet}(\mathcal{F})[1]\otimes\cdots\otimes\Omega^{\bullet}(\mathcal{F})[1]&\longrightarrow\Omega^{\bullet}(U)[2]:\nonumber\\
\alpha_1\otimes\cdots\otimes\alpha_k&\longmapsto\big[\cdots\big[p^{*}d\alpha_1,p^{*}\alpha_2\big]_{\Pi_G},\cdots,p^{*}\alpha_{k}\big]_{\Pi_G},
\end{align*}
which we introduced before in equation \eqref{eq:first}. This finishes the proof of the statement.
\end{proof}
\color{black}

As explained at the beginning of \S\ref{sec:iterated}, we reach the statement of Thm.~\ref{thm:main} by combining Cor.~\ref{cor:first}, Prop.~\ref{prop:second} and Prop.~\ref{prop:third}. That is, for $k\geq 2$ and $\xi_1,\ldots,\xi_k\in\Omega^{\bullet}(\mathcal{F})$, we have
\[
\big[\big[\cdots\big[p^{*}d\xi_1,p^{*}\xi_2\big]_{\Pi_G},\cdots,p^{*}\xi_{k-1}\big]_{\Pi_G},p^{*}\xi_k\big]_{\Pi_G}=\big(e^{-R_{\Pi_{G}}}\big)_{k}\big(p^{*}d\xi_1\odot\cdots\odot p^{*}d\xi_k\big).
\]

\subsection{Conclusion of Step 1}
We can now provide a more clear description for the $L_{\infty}[1]$-morphism $H:(\Omega^{\bullet}(\mathcal{F})[1],\{\lambda_k\})\rightarrow(\Omega^{\bullet}(U,\mathcal{F})[2],\rho_1,\rho_2)$ from Cor.~\ref{cor:H}. Its Taylor coefficients are defined a priori by a complicated formula involving nested Koszul brackets, namely
\begin{equation}\label{eq:nested}
H_{k}(\xi_1\odot\cdots\odot\xi_k)=\big(\text{Id}-p^{*}r i^{*}\big)\big[\big[\cdots\big[p^{*}d\xi_1,p^{*}\xi_2\big]_{\Pi_G},\cdots,p^{*}\xi_{k-1}\big]_{\Pi_G},p^{*}\xi_k\big]_{\Pi_G}.
\end{equation}
By Thm.~\ref{thm:main} we can simplify this expression considerably, leading to the following result.

\begin{thm}\label{thm:step-one}
We have an $L_{\infty}[1]$-morphism  $H:(\Omega^{\bullet}(\mathcal{F})[1],\{\lambda_k\})\rightarrow(\Omega^{\bullet}(U,\mathcal{F})[2],\rho_1,\rho_2)$ whose Taylor coefficients are given by
\[
H_{k}(\xi_1\odot\cdots\odot\xi_k)=\big(\text{Id}-p^{*}r i^{*}\big)\big(e^{-R_{\Pi_{G}}}\big)_{k}\big(p^{*}d\xi_1\odot\cdots\odot p^{*}d\xi_k\big).
\]
\end{thm}

\begin{remark}
There is an equivalent formulation which involves the multibrackets $\lambda_k$ of the $L_{\infty}[1]$-algebra $(\Omega^{\bullet}(\mathcal{F})[1],\{\lambda_k\})$. Indeed, recall from Prop.~\ref{prop:other-formulas} that we have
\begin{align*}
\lambda_k(\xi_1\odot\cdots\odot\xi_k)&=-r i^{*}\big[\big[\cdots\big[p^{*}d\xi_1,p^{*}\xi_2\big]_{\Pi_G},\cdots,p^{*}\xi_{k-1}\big]_{\Pi_G},p^{*}\xi_k\big]_{\Pi_G}\\
&=-r i^{*}\big(e^{-R_{\Pi_{G}}}\big)_{k}\big(p^{*}d\xi_1\odot\cdots\odot p^{*}d\xi_k\big),
\end{align*}
using Thm.~\ref{thm:main} in the second equality. Consequently, the Taylor coefficient $H_k$ is given by
\[
H_{k}(\xi_1\odot\cdots\odot\xi_k)=\big(e^{-R_{\Pi_{G}}}\big)_{k}\big(p^{*}d\xi_1\odot\cdots\odot p^{*}d\xi_k\big)+p^{*}\big(\lambda_k(\xi_1\odot\cdots\odot\xi_k)\big).
\]
\end{remark}

\begin{cor}\label{cor:strict-dgla}
If the chosen complement $G$ to the characteristic foliation is involutive, then we obtain a strict morphism of dgL[1]a's
\[
H:\big(\Omega^{\bullet}(\mathcal{F})[1],\lambda_1,\lambda_2\big)\rightarrow\big(\Omega^{\bullet}(U,\mathcal{F})[2],\rho_1,\rho_2\big):\xi\mapsto p^{*}d_{1,0}\xi.
\] 
\end{cor}
\begin{proof}
Recall that if the complement $G$ is involutive, then the multibrackets $\lambda_k$ for $k\geq 3$ vanish \cite[Thm.~9.3]{oh-park}, \cite[Prop.~5.3]{equivalences}. To prove the statement, we start by studying the first Taylor coefficient $H_1$ in more detail. By definition, we have for $\xi\in\Omega^{\bullet}(\mathcal{F})$ that
\[
H_1(\xi)=\big(\text{Id}-p^{*}r i^{*}\big)(p^{*}d\xi)=p^{*}d\xi-p^{*}d_{0,1}\xi=p^{*}d_{1,0}\xi.
\]
To finish the proof, we need to argue that the Taylor coefficients $H_k$ vanish when $k\geq 2$.
  
We first prove that the second Taylor coefficient $H_2$ vanishes. To achieve this, it is more convenient to use the description \eqref{eq:nested} for the Taylor coefficients. For $\xi_1,\xi_2\in\Omega^{\bullet}(\mathcal{F})$, we get
\begin{equation}\label{eq:H2}
H_{2}(\xi_1\odot\xi_2)=(\text{Id}-p^{*}r i^{*})\big[p^{*}d\xi_1,p^{*}\xi_2\big]_{\Pi_G}.
\end{equation}
To study this expression, recall from Lemma~\ref{lem:project} that $C$ carries a Poisson bivector field $Z\in\Gamma(\wedge^{2}G)$ and that the projection $p:(U,\Pi_G)\rightarrow(C,Z)$ is a Poisson map. Dually, we get that the pullback $p^{*}:\big(\Omega^{\bullet}(C)[1],[-,-]_{Z}\big)\rightarrow\big(\Omega^{\bullet}(U)[1],[-,-]_{\Pi_G}\big)$ intertwines the Koszul brackets $[-,-]_{Z}$ and $[-,-]_{\Pi_G}$. Hence, the expression \eqref{eq:H2} simplifies to
\begin{align*}
H_{2}(\xi_1\odot\xi_2)&=p^{*}(\text{Id}-r)\big[d\xi_1,\xi_2\big]_{Z}\\
&=p^{*}(\text{Id}-r)\big[d_{1,0}\xi_1,\xi_2\big]_{Z}.
\end{align*}
The last equality holds because $\Omega^{\bullet}(\mathcal{F})[1]\subset\big(\Omega^{\bullet}(C)[1],[-,-]_{Z}\big)$ is an abelian Lie subalgebra, as a consequence of the fact that $Z\in\Gamma(\wedge^{2}G)$.
To conclude that $H_2$ vanishes, we argue that
\begin{equation}\label{eq:din}
\big[d_{1,0}\xi_1,\xi_2\big]_{Z}\in\Omega^{\bullet}(\mathcal{F})\hspace{0.5cm}\text{for}\ \xi_1,\xi_2\in\Omega^{\bullet}(\mathcal{F}).
\end{equation}
The derivation rule for Koszul brackets \eqref{eq:der-koszul1} and the fact that $\Omega^{\bullet}(\mathcal{F})[1]\subset\big(\Omega^{\bullet}(C)[1],[-,-]_{Z}\big)$ is an abelian Lie subalgebra imply that the statement \eqref{eq:din} follows as soon as 
\begin{equation}\label{eq:inclusion}
\big[\Gamma(G^{*}),\Gamma(T^{*}\mathcal{F})\big]_{Z}\subset\Gamma(T^{*}\mathcal{F}).
\end{equation}
To do so, we pick $\eta\in\Gamma(G^{*})$ and $\beta\in\Gamma(T^{*}\mathcal{F})$. Using the formula \eqref{eq:koszul-bracket-one} we then have
\[
\big[\eta,\beta\big]_{Z}=\iota_{Z^{\sharp}(\eta)}d\beta=\iota_{Z^{\sharp}(\eta)}d_{1,0}\beta,
\]
which indeed belongs to $\Gamma(T^{*}\mathcal{F})$. So the inclusion \eqref{eq:inclusion} holds and therefore $H_2$ vanishes.

We now prove that also the higher Taylor coefficients $H_k$ for $k\geq 3$ vanish. Again using the description \eqref{eq:nested}, it now suffices to argue that for all $\xi_1,\xi_2,\xi_3\in\Omega^{\bullet}(\mathcal{F})$ the expression 
\begin{equation*}
\big[\big[p^{*}d\xi_1,p^{*}\xi_2\big]_{\Pi_G},p^{*}\xi_3\big]_{\Pi_G}=p^{*}\big[\big[d_{1,0}\xi_1,\xi_2\big]_{Z},\xi_3\big]_{Z}
\end{equation*}
vanishes. The right hand side of this equation is indeed zero, because $\big[d_{1,0}\xi_1,\xi_2\big]_{Z}\in\Omega^{\bullet}(\mathcal{F})$ by \eqref{eq:din} and $\Omega^{\bullet}(\mathcal{F})[1]\subset\big(\Omega^{\bullet}(C)[1],[-,-]_{Z}\big)$ is abelian. This proves the statement.
\end{proof}

\section{Constructing the \texorpdfstring{$L_{\infty}[1]$}{}-morphism: Step 2}\label{sec:step2}

In this section, a suitable $L_{\infty}[1]$-morphism $(\Omega^{\bullet}(U,\mathcal{F})[2],\rho_1,\rho_2)\rightarrow(\Omega^{\bullet}_{hor}(C)[2],\mu_1,\mu_2,\mu_3)$ will be constructed. To achieve this, recall that both $L_{\infty}[1]$-algebras in question are actually $L_{\infty}[1]$-subalgebras of Koszul $L_{\infty}[1]$-algebras associated with two different bivector fields:
\begin{itemize}
	\item First, $(\Omega^{\bullet}(U,\mathcal{F})[2],\rho_1,\rho_2)$ is a sub-dgL[1]a of the Koszul dgL[1]a $(\Omega^{\bullet}(U)[2],\rho_1,\rho_2)$, which is constructed out of the Poisson bivector field $\Pi_G\in\mathfrak{X}^{2}(U)$.
	\item Second, $(\Omega^{\bullet}_{hor}(C)[2],\mu_1,\mu_2,\mu_3)$ is an $L_{\infty}[1]$-subalgebra of the Koszul $L_{\infty}[1]$-algebra $(\Omega^{\bullet}(C)[2],\mu_1,\mu_2,\mu_3)$, which is constructed out of the bivector field $Z\in\Gamma(\wedge^{2}G)$.
\end{itemize}
We will start from a certain $L_{\infty}[1]$-morphism $(\Omega^{\bullet}(U)[2],\rho_1,\rho_2)\rightarrow(\Omega^{\bullet}(C)[2],\mu_1,\mu_2,\mu_3)$ which we know to exist from results in the literature. Our main task will be to check that it descends to an $L_{\infty}[1]$-morphism $(\Omega^{\bullet}(U,\mathcal{F})[2],\rho_1,\rho_2)\rightarrow(\Omega^{\bullet}_{hor}(C)[2],\mu_1,\mu_2,\mu_3)$.

\vspace{0.2cm}

We know that the Koszul $L_{\infty}[1]$-algebra associated with any bivector field is homotopy abelian, via an explicit $L_{\infty}[1]$-isomorphism which is described in Prop.~\ref{prop:formality}. Applying this fact to both Koszul  $L_{\infty}[1]$-algebras mentioned above, we obtain the following diagram
\[
\begin{tikzcd}[row sep=13pt]
	&\big(\Omega^{\bullet}(U)[2],\rho_1,\rho_2\big)\arrow[r,"e^{R_{\Pi_{G}}}"]\arrow[d,dashed] & \big(\Omega^{\bullet}(U)[2],d\big)\arrow[d,"i^{*}", swap]\\
	&\big(\Omega^{\bullet}(C)[2],\mu_1,\mu_2,\mu_3\big)\arrow[r,"e^{R_{Z}}"] & \big(\Omega^{\bullet}(C)[2],d\big)
\end{tikzcd}.
\]
 Hence we get an induced $L_{\infty}[1]$-morphism, represented by the dashed arrow in the diagram,
\[
e^{-R_{Z}}\circ i^{*}\circ e^{R_{\Pi_G}}:\big(\Omega^{\bullet}(U)[2],\rho_1,\rho_2\big)\rightarrow \big(\Omega^{\bullet}(C)[2],\mu_1,\mu_2,\mu_3\big).
\]
The aim of this section is showing that this map descends to an $L_{\infty}[1]$-morphism
\[
e^{-R_{Z}}\circ i^{*}\circ e^{R_{\Pi_G}}:(\Omega^{\bullet}(U,\mathcal{F})[2],\rho_1,\rho_2)\rightarrow(\Omega^{\bullet}_{hor}(C)[2],\mu_1,\mu_2,\mu_3).
\]
This will be greatly facilitated by the following auxiliary result, which states that the Taylor coefficients of $e^{-R_{Z}}\circ i^{*}\circ e^{R_{\Pi_G}}$ are compatible with the wedge product of differential forms. The precise language is that of derived Poisson algebras, as recalled in \S\ref{sec:derived-poisson} of the Appendix.

\begin{lemma}\label{lem:morphism-derived}
We have a morphism of degree $-1$ derived Poisson algebras
\[
e^{-R_{Z}}\circ i^{*}\circ e^{R_{\Pi_G}}:\big(\Omega^{\bullet}(U),\rho_1,\rho_2\big)\rightarrow \big(\Omega^{\bullet}(C),\mu_1,\mu_2,\mu_3\big).
\]
\end{lemma}
\begin{proof}
Degree $-1$ derived Poisson algebras and their morphisms form a category \cite[Prop.~2.7]{derived}, hence it suffices to argue that every map appearing in this composition is a morphism of degree $-1$ derived Poisson algebras. First, Prop.~\ref{prop:morphism-derived-poisson} states that the map
\begin{equation}\label{eq:first-morphism}
e^{R_{\Pi_G}}:\big(\Omega^{\bullet}(U),\rho_1,\rho_2\big)\rightarrow\big(\Omega^{\bullet}(U),d\big)
\end{equation}
is a morphism of degree $-1$ derived Poisson algebras. Second, also the pullback
\begin{equation}\label{eq:second-morphism}
i^{*}:\big(\Omega^{\bullet}(U),d\big)\rightarrow\big(\Omega^{\bullet}(C),d\big)
\end{equation}
is a morphism of degree $-1$ derived Poisson algebras. Indeed, this amounts to saying that $i^{*}$ is a chain map which distributes over the wedge product.
At last, we know that also
\[
e^{R_{Z}}:\big(\Omega^{\bullet}(C),\mu_1,\mu_2,\mu_3\big)\rightarrow\big(\Omega^{\bullet}(C),d\big)
\]
is a morphism of degree $-1$ derived Poisson algebras, again by Prop.~\ref{prop:morphism-derived-poisson}.
Then also $e^{-R_{Z}}$ is a morphism of degree $-1$ derived Poisson algebras; its Taylor coefficients satisfy the required derivation rule because of the relation
$
(e^{-R_Z})_{n+1}=(-1)^{n}(e^{R_Z})_{n+1}.
$
In more detail, we have
\begin{align*}
	&\scalemath{0.84}{\big(e^{-R_Z}\big)_{n+1}\big(\xi_1\odot\cdots\odot\xi_n\odot(\eta_1\wedge\eta_2)\big)}\\
	&\hspace{0.5cm}\scalemath{0.84}{=(-1)^{n}\big(e^{R_Z}\big)_{n+1}\big(\xi_1\odot\cdots\odot\xi_n\odot(\eta_1\wedge\eta_2)\big)}\\
	&\hspace{0.5cm}\scalemath{0.84}{=(-1)^{n}\sum_{i=0}^{n}\sum_{\sigma\in S_{(i,n-i)}}\pm_{\sigma}\big(e^{R_Z}\big)_{i+1}(\xi_{\sigma(1)}\odot\cdots\odot \xi_{\sigma(i)}\odot \eta_1)\wedge \big(e^{R_Z}\big)_{n-i+1}(\xi_{\sigma(i+1)}\odot\cdots\odot \xi_{\sigma(n)}\odot \eta_2)}\\
	&\hspace{0.5cm}\scalemath{0.84}{=\sum_{i=0}^{n}\sum_{\sigma\in S_{(i,n-i)}}\pm_{\sigma}(-1)^{i}\big(e^{R_Z}\big)_{i+1}(\xi_{\sigma(1)}\odot\cdots\odot \xi_{\sigma(i)}\odot \eta_1)\wedge (-1)^{n-i}\big(e^{R_Z}\big)_{n-i+1}(\xi_{\sigma(i+1)}\odot\cdots\odot \xi_{\sigma(n)}\odot \eta_2)}\\
	&\hspace{0.5cm}\scalemath{0.84}{=\sum_{i=0}^{n}\sum_{\sigma\in S_{(i,n-i)}}\pm_{\sigma}\big(e^{-R_Z}\big)_{i+1}(\xi_{\sigma(1)}\odot\cdots\odot \xi_{\sigma(i)}\odot \eta_1)\wedge \big(e^{-R_Z}\big)_{n-i+1}(\xi_{\sigma(i+1)}\odot\cdots\odot \xi_{\sigma(n)}\odot \eta_2)}.
	\end{align*}
	This proves that we also have a third morphism of degree $-1$ derived Poisson algebras
	\begin{equation}\label{eq:third-morphism}
	e^{-R_{Z}}:\big(\Omega^{\bullet}(C),d\big)\rightarrow \big(\Omega^{\bullet}(C),\mu_1,\mu_2,\mu_3\big).
	\end{equation}
	Composing the morphisms \eqref{eq:first-morphism}, \eqref{eq:second-morphism} and \eqref{eq:third-morphism} we reach the conclusion of the lemma.
\end{proof}

\begin{prop}\label{prop:descends}
We have an induced $L_{\infty}[1]$-morphism
\[
e^{-R_{Z}}\circ i^{*}\circ e^{R_{\Pi_G}}:\big(\Omega^{\bullet}(U,\mathcal{F})[2],\rho_1,\rho_2\big)\rightarrow\big(\Omega^{\bullet}_{hor}(C)[2],\mu_1,\mu_2,\mu_3\big).
\]
\end{prop}
\begin{proof}
We need to show that the Taylor coefficients of $e^{-R_{Z}}\circ i^{*}\circ e^{R_{\Pi_G}}$ satisfy
\begin{equation}\label{eq:descends}
\big(e^{-R_{Z}}\circ i^{*}\circ e^{R_{\Pi_G}}\big)_{k}\left(S^{k}\big(\Omega^{\bullet}(U,\mathcal{F})[2]\big)\right)\subset\Omega^{\bullet}_{hor}(C)[2].
\end{equation}
This can be checked locally in a vector bundle chart for $T^{*}\mathcal{F}\rightarrow C$. Let us first examine the local expression of a form in $\Omega^{\bullet}(U,\mathcal{F})$. Take coordinates $(x_1,\ldots,x_k,\ldots,x_n,x_{n+1},\ldots,x_{n+k})$ such that $C\leftrightarrow\{x_{n+1}=\cdots=x_{n+k}=0\}$ and $T\mathcal{F}=\text{Span}\{\partial_{x_1},\ldots,\partial_{x_k}\}$. If $\xi\in\Omega^{p}(U)$ is given by the coordinate expression
\[
\xi=\sum_{i_1<\cdots<i_p}\xi_{i_{1}\cdots i_{p}}dx_{i_1}\wedge\cdots\wedge dx_{i_p},
\]
then $\xi\in\Omega^{p}(U,\mathcal{F})$ if and only if $\xi_{i_{1}\cdots i_{p}}|_{C}$ vanishes whenever $1\leq i_1<\cdots<i_p\leq k$. This shows that locally $\Omega^{\bullet}(U,\mathcal{F})$ is the multiplicative ideal in $\big(\Omega^{\bullet}(U),\wedge\big)$ generated by $\Omega^{0}(U,\mathcal{F})$ and $\Omega^{1}(U,\mathcal{F})$. Hence, the inclusion \eqref{eq:descends} holds as soon as we show that
\begin{equation}\label{eq:show-descend}
\big(e^{-R_{Z}}\circ i^{*}\circ e^{R_{\Pi_G}}\big)_{k}\big((\xi_1\wedge\alpha_1)\odot\cdots\odot(\xi_k\wedge\alpha_k)\big)\in\Omega^{\bullet}_{hor}(C),
\end{equation}
where the generators $\xi_1,\ldots,\xi_k$ belong to $\Omega^{0}(U,\mathcal{F})$ or $\Omega^{1}(U,\mathcal{F})$ and $\alpha_1,\ldots,\alpha_k\in\Omega^{\bullet}(U)$.

To finish the proof, we show by induction that the statement \eqref{eq:show-descend} holds. For $k=1$, the statement is true because $i^{*}\big(\Omega^{\bullet}(U,\mathcal{F})\big)\subset\Omega^{\bullet}_{hor}(C)$. We also check the case $k=2$ separately. Assume that $\xi_1,\xi_2$ belong to $\Omega^{0}(U,\mathcal{F})$ or $\Omega^{1}(U,\mathcal{F})$ and let $\alpha_1,\alpha_2\in\Omega^{\bullet}(U)$.
By Lemma~\ref{lem:morphism-derived}, we can use the derivation rule for degree $-1$ derived Poisson algebra morphisms to see that 
\[
\big(e^{-R_{Z}}\circ i^{*}\circ e^{R_{\Pi_G}}\big)_{2}\big((\xi_1\wedge\alpha_1)\odot(\xi_2\wedge\alpha_2)\big)
\]
can be written as a sum of four terms. Up to signs, these terms are given by the following:
\begin{enumerate}
	\item $\big(e^{-R_{Z}}\circ i^{*}\circ e^{R_{\Pi_G}}\big)_{2}(\alpha_1\odot\alpha_2)\wedge i^{*}\xi_1\wedge i^{*}\xi_2$,
	\item $\big(e^{-R_{Z}}\circ i^{*}\circ e^{R_{\Pi_G}}\big)_{2}(\xi_1\odot\alpha_2)\wedge i^{*}\xi_2\wedge i^{*}\alpha_1$,
	\item $\big(e^{-R_{Z}}\circ i^{*}\circ e^{R_{\Pi_G}}\big)_{2}(\xi_2\odot\alpha_1)\wedge i^{*}\xi_1\wedge i^{*}\alpha_2$,
	\item $\big(e^{-R_{Z}}\circ i^{*}\circ e^{R_{\Pi_G}}\big)_{2}(\xi_1\odot\xi_2)\wedge i^{*}\alpha_1\wedge i^{*}\alpha_2$.
\end{enumerate}
Because $i^{*}\xi_1,i^{*}\xi_2\in\Omega^{\bullet}_{hor}(C)$ and $\Omega^{\bullet}_{hor}(C)\subset\big(\Omega^{\bullet}(C),\wedge\big)$ is an ideal, we see that the first three terms belong to $\Omega^{\bullet}_{hor}(C)$. We claim that the fourth term vanishes. First, recall that
\[
\big(e^{-R_{Z}}\circ i^{*}\circ e^{R_{\Pi_G}}\big)_{2}:S^{2}\big(\Omega^{\bullet}(U)[2]\big)\rightarrow\Omega^{\bullet}(C)[2]
\]
has degree zero, which implies that the fourth term vanishes when at least one of $\xi_1,\xi_2$ belongs to $\Omega^{0}(U,\mathcal{F})$. It remains to argue that for $\xi_1,\xi_2\in\Omega^{1}(U,\mathcal{F})$, we also have
\begin{equation}\label{eq:argue-hor}
\big(e^{-R_{Z}}\circ i^{*}\circ e^{R_{\Pi_G}}\big)_{2}\big(\xi_1\odot\xi_2\big)=0.
\end{equation}
To do so, we compute
\begin{align}\label{eq:exp-comp}
\big(e^{-R_{Z}}\circ i^{*}\circ e^{R_{\Pi_G}}\big)_{2}\big(\xi_1\odot\xi_2\big)&=i^{*}\big(\mathcal{K}(\iota_{\Pi_G})_{2}\big(\xi_1\odot\xi_2\big)\big)-\mathcal{K}(\iota_{Z})_{2}(i^{*}\xi_1\odot i^{*}\xi_2)\nonumber\\
&=i^{*}\big(\iota_{\Pi_G}(\xi_1\wedge\xi_2)\big)-\iota_{Z}(i^{*}\xi_1\wedge i^{*}\xi_2)\nonumber\\
&=Z(i^{*}\xi_1,i^{*}\xi_2)-\big(\Pi_G(\xi_1,\xi_2)\big)|_{C}.
\end{align}
Recall from \eqref{eq:pi} that along the zero section $C\subset T^{*}\mathcal{F}$, the Poisson structure $\Pi_G$ is given by
\[
\Pi_{G}|_{C}=Z+\Pi_{mix}\in\Gamma(\wedge^{2}G)\oplus\Gamma(T\mathcal{F}\otimes T^{*}\mathcal{F}).
\]
It follows that
\[
\big(\Pi_G(\xi_1,\xi_2)\big)|_{C}=Z(i^{*}\xi_1,i^{*}\xi_2)+\Pi_{mix}(\xi_{1}|_{C},\xi_{2}|_{C})=Z(i^{*}\xi_1,i^{*}\xi_2),
\]
where the last equality holds since $\xi_1,\xi_2\in\Omega^{1}(U,\mathcal{F})$. This shows that the expression \eqref{eq:exp-comp} is zero. So the statement \eqref{eq:argue-hor} holds, which finishes the case $k=2$ of the proof by induction. Now let $k\geq 2$ and assume that the statement \eqref{eq:show-descend} holds for all $l\leq k$. Let $\xi_1,\ldots,\xi_{k+1}$ belong to $\Omega^{0}(U,\mathcal{F})$ or $\Omega^{1}(U,\mathcal{F})$ and pick $\alpha_1,\ldots,\alpha_{k+1}\in\Omega^{\bullet}(U)$. Using Lemma~\ref{lem:morphism-derived}, we have
\begin{align*}
&\scalemath{0.95}{\big(e^{-R_{Z}}\circ i^{*}\circ e^{R_{\Pi_G}}\big)_{k+1}\big((\xi_1\wedge\alpha_1)\odot\cdots\odot(\xi_k\wedge\alpha_k)\odot(\xi_{k+1}\wedge\alpha_{k+1})\big)}\nonumber\\
&\hspace{0.1cm}\scalemath{0.95}{=\sum_{i=0}^{k}\sum_{\sigma\in S_{(i,k-i)}}\epsilon(\sigma)(-1)^{\square}\big(e^{-R_{Z}}\circ i^{*}\circ e^{R_{\Pi_G}}\big)_{i+1}\big((\xi_{\sigma(1)}\wedge\alpha_{\sigma(1)})\odot\cdots\odot (\xi_{\sigma(i)}\wedge\alpha_{\sigma(i)})\odot \xi_{k+1}\big)}\\
&\hspace{3cm}\scalemath{0.95}{\wedge\big(e^{-R_{Z}}\circ i^{*}\circ e^{R_{\Pi_G}}\big)_{k-i+1}\big((\xi_{\sigma(i+1)}\wedge\alpha_{\sigma(i+1)})\odot\cdots\odot (\xi_{\sigma(k)}\wedge\alpha_{\sigma(k)})\odot\alpha_{k+1}\big)}.
\end{align*}
By the induction hypothesis and the fact that $\Omega^{\bullet}_{hor}(C)\subset\big(\Omega^{\bullet}(C),\wedge\big)$ is an ideal, the terms for $i=0,\ldots,k-1$ belong to $\Omega^{\bullet}_{hor}(C)$. Hence it suffices to argue that also
\[
\big(e^{-R_{Z}}\circ i^{*}\circ e^{R_{\Pi_G}}\big)_{k+1}\big((\xi_1\wedge\alpha_1)\odot\cdots\odot(\xi_k\wedge\alpha_k)\odot\xi_{k+1}\big)\in\Omega^{\bullet}_{hor}(C).
\]
Repeating this argument, we only need to show that
\begin{equation}\label{eq:reduced-eq}
\big(e^{-R_{Z}}\circ i^{*}\circ e^{R_{\Pi_G}}\big)_{k+1}\big(\xi_1\odot\cdots\odot\xi_k\odot\xi_{k+1}\big)\in\Omega^{\bullet}_{hor}(C).
\end{equation}
However, this inclusion holds trivially because the differential form in question vanishes. Indeed, recall that the map
\[
\big(e^{-R_{Z}}\circ i^{*}\circ e^{R_{\Pi_G}}\big)_{k+1}:S^{k+1}\big(\Omega^{\bullet}(U)[2]\big)\rightarrow\Omega^{\bullet}(C)[2]
\]
has degree zero and that $\xi_1,\ldots,\xi_{k+1}$ have degree $-2$ or $-1$ in $\Omega^{\bullet}(U)[2]$. By assumption we have that $k\geq 2$, hence we get the inequality 
\[
\text{deg}\Big(\big(e^{-R_{Z}}\circ i^{*}\circ e^{R_{\Pi_G}}\big)_{k+1}\big(\xi_1\odot\cdots\odot\xi_k\odot\xi_{k+1}\big)\Big)\leq -(k+1)\leq -3
\]
in the graded vector space $\Omega^{\bullet}(C)[2]$. As $\Omega^{\bullet}(C)[2]$ is concentrated in degrees $n$ with $n\geq -2$, it  follows that the differential form appearing in \eqref{eq:reduced-eq} is zero. This finishes the proof.
\end{proof}

\begin{remark}\label{rem:involutive}
Assume that the chosen complement $G$ to the characteristic distribution $T\mathcal{F}$ on $C$ is involutive. 
One could hope that the analogue of Cor.~\ref{cor:strict-dgla} is also true here, i.e. that the $L_{\infty}[1]$-morphism from Prop.~\ref{prop:descends} reduces to a strict morphism of dgL[1]a's
\[
i^{*}:\big(\Omega^{\bullet}(U,\mathcal{F})[2],\rho_1,\rho_2\big)\rightarrow\big(\Omega^{\bullet}_{hor}(C)[2],\mu_1,\mu_2\big).
\]
This is not the case, because $i^{*}$ does not intertwine the Koszul brackets $[-,-]_{\Pi_G}$ and $[-,-]_{Z}$. 

As a concrete counterexample, let us consider the presymplectic manifold $(\mathbb{T}^{4},d\theta_1\wedge d\theta_2)$. Its characteristic distribution is  $T\mathcal{F}=\text{Span}\{\partial_{\theta_3},\partial_{\theta_4}\}$. The latter admits an involutive complement given by $G=\text{Span}\{\partial_{\theta_1},\partial_{\theta_2}\}$. The Gotay local model associated with this choice of complement is $(\mathbb{T}^{4}\times\mathbb{R}^{2},\theta_1,\ldots,\theta_4,y_3,y_4)$ with the Poisson structure
\[
\Pi_G=\partial_{\theta_1}\wedge\partial_{\theta_2}+\partial_{\theta_3}\wedge\partial_{y_3}+\partial_{\theta_4}\wedge\partial_{y_4}.
\]
The bivector field $Z\in\Gamma(\wedge^{2}G)$ in this case is simply given by $Z=\partial_{\theta_1}\wedge\partial_{\theta_2}$. Now consider the one-forms $dy_4\in\Omega^{1}(U,\mathcal{F})$ and $\sin(\theta_4)d\theta_1\in\Omega^{1}(U,\mathcal{F})$. On one hand, it is clear that $\big[i^{*}(dy_4),i^{*}\big(\sin(\theta_4)d\theta_1\big)\big]_{Z}$ vanishes because $i^{*}(dy_4)=0$. On the other hand, we have
\begin{align*}
	i^{*}\big[dy_4,\sin(\theta_4)d\theta_1\big]_{\Pi_G}=i^{*}\left(\iota_{\Pi_{G}^{\sharp}(dy_4)}d\big(\sin(\theta_4)d\theta_1\big)\right)=-i^{*}\left(\iota_{\partial_{\theta_4}}d\big(\sin(\theta_4)d\theta_1\big)\right)=-\cos(\theta_4)d\theta_1.
\end{align*}
This shows that $i^{*}$ indeed does not intertwine the Koszul brackets $[-,-]_{\Pi_G}$ and $[-,-]_{Z}$.
\end{remark}

 Assume again that the complement $G$ is involutive. By Rem.~\ref{rem:involutive},  the $L_{\infty}[1]$-morphism
\begin{equation}\label{eq:composition}
e^{-R_{Z}}\circ i^{*}\circ e^{R_{\Pi_G}}:\big(\Omega^{\bullet}(U)[2],\rho_1,\rho_2\big)\rightarrow \big(\Omega^{\bullet}(C)[2],\mu_1,\mu_2\big)
\end{equation}
is not strict in general. However, it becomes strict upon restricting to a suitable sub-dgL[1]a of $(\Omega^{\bullet}(U)[2],\rho_1,\rho_2)$. We now explain this in more detail. By Lemma~\ref{lem:project} we know that the projection $p:(U,\Pi_G)\rightarrow(C,Z)$ is a Poisson map and therefore $p^{*}$ does intertwine the Koszul brackets $[-,-]_{Z}$ and $[-,-]_{\Pi_G}$. It follows that
$
\big(p^{*}\Omega^{\bullet}(C)\big)[2]\subset\big(\Omega^{\bullet}(U)[2],\rho_1,\rho_2\big)
$
inherits a dgL[1]a-structure. We claim that the restriction of the $L_{\infty}[1]$-morphism \eqref{eq:composition} to the sub-dgL[1]a $\big(\big(p^{*}\Omega^{\bullet}(C)\big)[2],\rho_1,\rho_2\big)$ collapses to a strict dgL[1]a-morphism
\[
i^{*}:\big(\big(p^{*}\Omega^{\bullet}(C)\big)[2],\rho_1,\rho_2\big)\rightarrow\big(\Omega^{\bullet}(C)[2],\mu_1,\mu_2\big).
\]
The claim follows as soon as we show that the $L_{\infty}[1]$-morphism
\[
\big(e^{-R_{Z}}\circ i^{*}\circ e^{R_{\Pi_G}}\big)\circ p^{*}:\big(\Omega^{\bullet}(C)[2],\mu_1,\mu_2\big)\rightarrow \big(\Omega^{\bullet}(C)[2],\mu_1,\mu_2\big)
\]
reduces to the identity map. This in turn is equivalent with the following identity
\begin{equation}\label{eq:check-components}
	\big(i^{*}\circ e^{R_{\Pi_G}}\circ p^{*}\big)_{k}(\alpha_1\odot\cdots\odot\alpha_k)=\big(e^{R_Z}\big)_{k}(\alpha_1\odot\cdots\odot\alpha_k),
\end{equation}
for all $k\geq 1$ and $\alpha_1,\ldots,\alpha_k\in\Omega^{\bullet}(C)$.
We will remark in the discussion preceding Lemma~\ref{lem:taylor-coefficients} that the latter identity holds in general, without the extra assumption that $G$ is involutive.
Hence, the restriction of the $L_{\infty}[1]$-morphism \eqref{eq:composition} to the sub-dgL[1]a $\big(\big(p^{*}\Omega^{\bullet}(C)\big)[2],\rho_1,\rho_2\big)$ does become strict. We will come back to this fact in Rem.~\ref{rem:involutive-case} below.

\section{Constructing the \texorpdfstring{$L_{\infty}[1]$}{}-morphism: combining Step 1 and Step 2}\label{sec:step1+step2}

This section contains the main result of the paper. We obtain the desired $L_{\infty}[1]$-morphism
\[
\morph\colon\big(\Omega^{\bullet}(\mathcal{F})[1],\{\lambda_k\}\big)\rightarrow \big(\Omega^{\bullet}_{hor}(C)[2],\mu_1,\mu_2,\mu_3\big)
\]
which at the level of Maurer-Cartan elements induces the assignment described in Cor.~\ref{cor:G}.
The map $\morph$ is obtained composing the $L_{\infty}[1]$-morphisms from Thm.~\ref{thm:step-one} and Prop.~\ref{prop:descends}, i.e. 
\[
\begin{tikzcd}
	&\big(\Omega^{\bullet}(\mathcal{F})[1],\{\lambda_k\}\big)\arrow[rr,dashed,"\morph"]\arrow[dr,"H",swap] & &\big(\Omega^{\bullet}_{hor}(C)[2],\mu_1,\mu_2,\mu_3\big)\\
	& &  \big(\Omega^{\bullet}(U,\mathcal{F})[2],\rho_1,\rho_2\big)\arrow[ur,"e^{-R_{Z}}\circ i^{*}\circ e^{R_{\Pi_G}}",swap] & 
\end{tikzcd}.
\]
To describe the $L_{\infty}[1]$-morphism $\morph$ more explicitly, we need to study the Taylor coefficients of the composition $(e^{-R_{Z}}\circ i^{*}\circ e^{R_{\Pi_G}})\circ H$.
Note that this would be an unmanageable task if we only had at our disposal the a priori description of the Taylor coefficients $H_n$ mentioned in Cor.~\ref{cor:H}.
Thanks to Thm.~\ref{thm:step-one}, we have an alternative description of $H_n$ in terms of the map $e^{-R_{\Pi_G}}$, which will facilitate our study of the composition $(e^{-R_{Z}}\circ i^{*}\circ e^{R_{\Pi_G}})\circ H$. 

\subsection{Describing the composition}
This subsection is devoted to proving the following result, which describes the Taylor coefficients of  $(e^{-R_{Z}}\circ i^{*}\circ e^{R_{\Pi_G}})\circ H$. Recall that the map $r:\Omega^{\bullet}(C)\rightarrow\Omega^{\bullet}(\mathcal{F})$ denotes the restriction of differential forms on $C$ to the leaves of $\mathcal{F}$. 

\begin{thm}\label{thm:final}
The coalgebra morphism $\morph\colon\overline{S}\big(\Omega^{\bullet}(\mathcal{F})[1]\big)\rightarrow\overline{S}\big(\Omega^{\bullet}_{hor}(C)[2]\big)$ determined by
\[
\morph_{n}(\xi_1\odot\cdots\odot\xi_n)=\big(\text{Id}-r\big)\Big(\big(e^{-R_Z}\big)_{n}(d\xi_1\odot\cdots\odot d\xi_{n})\Big)
\]
is in fact a morphism of $L_{\infty}[1]$-algebras $\morph\colon\big(\Omega^{\bullet}(\mathcal{F})[1],\{\lambda_k\}\big)\rightarrow \big(\Omega^{\bullet}_{hor}(C)[2],\mu_1,\mu_2,\mu_3\big)$.
\end{thm}

To prove this result, we will show that $(e^{-R_{Z}}\circ i^{*}\circ e^{R_{\Pi_G}})\circ H=\morph$.
In turn, this equality follows as soon as we show that the following Taylor coefficients coincide for all $n\geq 1$:
\begin{enumerate}[i)]
	\item $\big(e^{R_{Z}}\circ \morph\big)_{n}:S^{n}\big(\Omega^{\bullet}(\mathcal{F})[1]\big)\rightarrow\Omega^{\bullet}(C)[2]$,
	\item $\big(i^{*}\circ e^{R_{\Pi_G}}\circ H\big)_{n}:S^{n}\big(\Omega^{\bullet}(\mathcal{F})[1]\big)\rightarrow\Omega^{\bullet}(C)[2]$.
\end{enumerate}

To this end, it will be useful to study the relation between $(e^{R_{\Pi_G}})_{n}$ and $(e^{R_{Z}})_{n}$ along the zero section $C\subset T^{*}\mathcal{F}$. Since $(e^{R_{\Pi_G}})_{n}$ is constructed out of the second Koszul bracket of the contraction $\iota_{\Pi_G}$, it is a pointwise operation. Keeping in mind the decomposition
\[
\Pi_{G}|_{C}=Z+\Pi_{mix}\in\Gamma(\wedge^{2}G)\oplus\Gamma(T\mathcal{F}\otimes T^{*}\mathcal{F})
\]
which we obtained in \eqref{eq:pi}, it follows that for all $\alpha_1,\ldots,\alpha_n\in\Omega^{\bullet}(C)$ we have
\begin{equation}\label{eq:restrictions}
\left.\big(e^{R_{\Pi_G}}\big)_{n}(p^{*}\alpha_1\odot\cdots\odot p^{*}\alpha_n)\right|_{C}=\left.\Big(p^{*}\big(e^{R_{Z}}\big)_{n}(\alpha_1\odot\cdots\odot\alpha_n)\Big)\right|_{C}.
\end{equation}
In particular, this shows that, as anticipated, the identity \eqref{eq:check-components} holds in general, even when  $G$ is not involutive.
Towards proving Thm.~\ref{thm:final}, we have the following result.

\begin{lemma}\label{lem:taylor-coefficients}
For all $n\geq 1$, we have the equality of Taylor coefficients
\[
\big(i^{*}\circ e^{R_{\Pi_G}}\circ H\big)_{n}=\big(e^{R_{Z}}\circ \morph\big)_{n}.
\]
\end{lemma}
\begin{proof}
Pick arguments $\xi_1,\ldots,\xi_n\in\Omega^{\bullet}(\mathcal{F})$. Using Thm.~\ref{thm:step-one}, we then have 
\begin{align*}
&\scalemath{0.93}{\big(e^{R_{\Pi_G}}\circ H\big)_{n}(\xi_1\odot\cdots\odot\xi_n)}\\
&\hspace{0.2cm}\scalemath{0.95}{=\sum_{l\geq 1}\sum_{\substack{k_1+\cdots+k_l=n\\k_i\geq 1}}\sum_{\sigma\in S_{(k_1,\ldots,k_l)}}\frac{\epsilon(\sigma)}{l!}\big(e^{R_{\Pi_G}}\big)_{l}\Big(H_{k_1}(\xi_{\sigma(1)}\odot\cdots\odot \xi_{\sigma(k_1)})\odot\cdots}\\[-2.5ex]
&\hspace{8cm}\scalemath{0.93}{\cdots\odot H_{k_l}(\xi_{\sigma(n-k_l+1)}\odot\cdots\odot \xi_{\sigma(n)})\Big)}\\
&\hspace{0.2cm}\scalemath{0.93}{=\sum_{l\geq 1}\sum_{\substack{k_1+\cdots+k_l=n\\k_i\geq 1}}\sum_{\sigma\in S_{(k_1,\ldots,k_l)}}\frac{\epsilon(\sigma)}{l!}\big(e^{R_{\Pi_G}}\big)_{l}\Big((\text{Id}-p^{*}ri^{*})\big(e^{-R_{\Pi_G}}\big)_{k_1}(p^{*}d\xi_{\sigma(1)}\odot\cdots\odot p^{*}d\xi_{\sigma(k_1)})\odot\cdots}\\[-2.5ex]
&\hspace{5.5cm}\scalemath{0.93}{\cdots\odot (\text{Id}-p^{*}ri^{*})\big(e^{-R_{\Pi_G}}\big)_{k_l}(p^{*}d\xi_{\sigma(n-k_{l}+1)}\odot\cdots\odot p^{*}d\xi_{\sigma(n)})\Big)}.
\end{align*}
We only need the restriction of this form along $C$. Now recall that $(e^{R_{\Pi_G}})_{l}$ is a pointwise operation and that by \eqref{eq:restrictions} we have for $\alpha_1,\ldots,\alpha_j\in\Omega^{\bullet}(C)$ that
\begin{align*}
\left.\Big((\text{Id}-p^{*}ri^{*})\big(e^{-R_{\Pi_G}}\big)_{j}(p^{*}\alpha_{1}\odot\cdots\odot p^{*}\alpha_{j})\Big)\right|_{C}=\left.\Big(p^{*}(\text{Id}-r)\big(e^{-R_{Z}}\big)_{j}(\alpha_1\odot\cdots\odot\alpha_j)\Big)\right|_{C}.
\end{align*}
It follows that
\begin{align*}
&\scalemath{0.95}{\big(i^{*}\circ e^{R_{\Pi_G}}\circ H\big)_{n}(\xi_1\odot\cdots\odot\xi_n)}\\
&\hspace{0.5cm}\scalemath{0.95}{=\sum_{l\geq 1}\sum_{\substack{k_1+\cdots+k_l=n\\k_i\geq 1}}\sum_{\sigma\in S_{(k_1,\ldots,k_l)}}\frac{\epsilon(\sigma)}{l!}i^{*}\big(e^{R_{\Pi_G}}\big)_{l}\Big(p^{*}(\text{Id}-r)\big(e^{-R_{Z}}\big)_{k_1}(d\xi_{\sigma(1)}\odot\cdots\odot d\xi_{\sigma(k_1)})\odot\cdots}\\[-2.5ex]
&\hspace{6cm}\scalemath{0.95}{\cdots\odot p^{*}(\text{Id}-r)\big(e^{-R_{Z}}\big)_{k_l}(d\xi_{\sigma(n-k_{l}+1)}\odot\cdots\odot d\xi_{\sigma(n)})\Big)}\\
&\hspace{0.5cm}\scalemath{0.95}{=\sum_{l\geq 1}\sum_{\substack{k_1+\cdots+k_l=n\\k_i\geq 1}}\sum_{\sigma\in S_{(k_1,\ldots,k_l)}}\frac{\epsilon(\sigma)}{l!}\big(e^{R_{Z}}\big)_{l}\Big((\text{Id}-r)\big(e^{-R_{Z}}\big)_{k_1}(d\xi_{\sigma(1)}\odot\cdots\odot d\xi_{\sigma(k_1)})\odot\cdots}\\[-2.5ex]
&\hspace{6cm}\scalemath{0.95}{\cdots\odot (\text{Id}-r)\big(e^{-R_{Z}}\big)_{k_l}(d\xi_{\sigma(n-k_{l}+1)}\odot\cdots\odot d\xi_{\sigma(n)})\Big)}\\
&\hspace{0.5cm}\scalemath{0.95}{=\big(e^{R_Z}\circ \morph\big)_{n}(\xi_1\odot\cdots\odot\xi_n)},
\end{align*}
using once more equation \eqref{eq:restrictions} to obtain the second equality. This proves the statement.
\end{proof}

\begin{remark}
An explicit description for the Taylor coefficients in Lemma~\ref{lem:taylor-coefficients} is the following:
\begin{enumerate}[i)]
	\item $\big(e^{R_{Z}}\circ\morph\big)_{1}(\xi)=\big(d_{1,0}+d_{2,-1}\big)(\xi)$,
	\item $\big(e^{R_{Z}}\circ\morph\big)_{n}(\xi_1\odot\cdots\odot\xi_n)=(-1)^{n}r\left(\big(e^{R_Z}\big)_{n}(d\xi_1\odot\cdots\odot d\xi_n)\right)$ for $n\geq 2$.
\end{enumerate}
The proof of $i)$ is straightforward, since
\[
\big(e^{R_{Z}}\circ \morph\big)_{1}(\xi)=\morph_{1}(\xi)=(\text{Id}-r)(d\xi)=d\xi-d_{0,1}\xi=\big(d_{1,0}+d_{2,-1}\big)(\xi).
\]
For item $ii)$, we start from the expression
\begin{align}\label{eq:eRG}
&\scalemath{0.95}{\big(e^{R_{Z}}\circ\morph\big)_{n}(\xi_1\odot\cdots\odot\xi_n)}\nonumber\\
&\hspace{0.5cm}\scalemath{0.95}{=\sum_{l\geq 1}\sum_{\substack{k_1+\cdots+k_l=n\\k_i\geq 1}}\sum_{\sigma\in S_{(k_1,\ldots,k_l)}}\frac{\epsilon(\sigma)}{l!}\big(e^{R_{Z}}\big)_{l}\Big((\text{Id}-r)\big(e^{-R_{Z}}\big)_{k_1}(d\xi_{\sigma(1)}\odot\cdots\odot d\xi_{\sigma(k_1)})\odot\cdots}\nonumber\\[-2.5ex]
&\hspace{6cm}\scalemath{0.95}{\cdots\odot (\text{Id}-r)\big(e^{-R_{Z}}\big)_{k_l}(d\xi_{\sigma(n-k_{l}+1)}\odot\cdots\odot d\xi_{\sigma(n)})\Big)}\nonumber\\
&\hspace{0.5cm}\scalemath{0.95}{=\sum_{l\geq 2}\sum_{\substack{k_1+\cdots+k_l=n\\k_i\geq 1}}\sum_{\sigma\in S_{(k_1,\ldots,k_l)}}\frac{\epsilon(\sigma)}{l!}\big(e^{R_{Z}}\big)_{l}\Big((\text{Id}-r)\big(e^{-R_{Z}}\big)_{k_1}(d\xi_{\sigma(1)}\odot\cdots\odot d\xi_{\sigma(k_1)})\odot\cdots}\nonumber\\[-2.5ex]
&\hspace{6cm}\scalemath{0.95}{\cdots\odot (\text{Id}-r)\big(e^{-R_{Z}}\big)_{k_l}(d\xi_{\sigma(n-k_{l}+1)}\odot\cdots\odot d\xi_{\sigma(n)})\Big)}\nonumber\\
&\hspace{1cm}\scalemath{0.95}{+(\text{Id}-r)\big(e^{-R_{Z}}\big)_{n}(d\xi_1\odot\cdots\odot d\xi_n)}.
\end{align}
Now recall that for all $l\geq 2$ and $\eta\in\Omega^{\bullet}(\mathcal{F})$ and $\alpha_1,\ldots,\alpha_{l-1}\in\Omega^{\bullet}(C)$ we have
\begin{equation}\label{eq:vanishing}
\big(e^{R_Z}\big)_{l}\big(\eta\odot\alpha_1\odot\cdots\odot\alpha_{l-1}\big)=0.
\end{equation}
This can be proved directly by induction. Alternatively, the statement follows immediately from restricting the equality \eqref{eq:to-prove} along the zero section $C$ and using equation \eqref{eq:restrictions}. As a consequence, the expression \eqref{eq:eRG} becomes
\begin{align*}
&\hspace{0.5cm}\scalemath{0.91}{\sum_{l\geq 2}\sum_{\substack{k_1+\cdots+k_l=n\\k_i\geq 1}}\sum_{\sigma\in S_{(k_1,\ldots,k_l)}}\frac{\epsilon(\sigma)}{l!}\big(e^{R_{Z}}\big)_{l}\Big(\big(e^{-R_{Z}}\big)_{k_1}(d\xi_{\sigma(1)}\odot\cdots\odot d\xi_{\sigma(k_1)})\odot\cdots}\nonumber\\[-2.5ex]
&\hspace{6.5cm}\scalemath{0.91}{\cdots\odot \big(e^{-R_{Z}}\big)_{k_l}(d\xi_{\sigma(n-k_{l}+1)}\odot\cdots\odot d\xi_{\sigma(n)})\Big)}\nonumber\\
&\hspace{1cm}\scalemath{0.91}{+(\text{Id}-r)\big(e^{-R_{Z}}\big)_{n}(d\xi_1\odot\cdots\odot d\xi_n)}\\
&\hspace{0.3cm}\scalemath{0.91}{=\big(e^{R_Z}\circ e^{-R_Z}\big)_{n}(d\xi_1\odot\cdots\odot d\xi_n)-\big(e^{-R_Z}\big)_{n}(d\xi_1\odot\cdots\odot d\xi_n)+(\text{Id}-r)\big(e^{-R_{Z}}\big)_{n}(d\xi_1\odot\cdots\odot d\xi_n)}\\
&\hspace{0.3cm}\scalemath{0.91}{=-\big(e^{-R_Z}\big)_{n}(d\xi_1\odot\cdots\odot d\xi_n)+(\text{Id}-r)\big(e^{-R_{Z}}\big)_{n}(d\xi_1\odot\cdots\odot d\xi_n)}\\
&\hspace{0.3cm}\scalemath{0.91}{=-r\big(e^{-R_{Z}}\big)_{n}(d\xi_1\odot\cdots\odot d\xi_n)}\\
&\hspace{0.3cm}\scalemath{0.91}{=(-1)^{n}r\big(e^{R_Z}\big)_{n}(d\xi_1\odot\cdots\odot d\xi_n)}.
\end{align*}
Here we used that $e^{R_Z}\circ e^{-R_{Z}}=\text{Id}$, which implies that the Taylor coefficients $\big(e^{R_Z}\circ e^{-R_{Z}}\big)_{n}$ vanish whenever $n\geq 2$. This proves that the formula in $ii)$ above holds as well.
\end{remark}

As explained above, Lemma~\ref{lem:taylor-coefficients} implies Thm.~\ref{thm:final}. Hence we have an $L_{\infty}[1]$-morphism  $\morph\colon\big(\Omega^{\bullet}(\mathcal{F})[1],\{\lambda_k\}\big)\rightarrow \big(\Omega^{\bullet}_{hor}(C)[2],\mu_1,\mu_2,\mu_3\big)$ whose Taylor coefficients are given by
\[
\morph_{n}(\xi_1\odot\cdots\odot\xi_n)=\big(\text{Id}-r\big)\Big(\big(e^{-R_Z}\big)_{n}(d\xi_1\odot\cdots\odot d\xi_{n})\Big).
\]
We can describe these Taylor coefficients more explicitly, as we show in the following lemma.

\begin{lemma}\label{lem:alternative}
The form
$
\morph_{n}(\xi_1\odot\cdots\odot\xi_n)\in\Omega^{l}_{hor}(C)$ can be decomposed as
\[
\morph_{n}(\xi_1\odot\cdots\odot\xi_n)=\mu_{n}(\xi_1\odot\cdots\odot\xi_n)+\sigma_{n}(\xi_1\odot\cdots\odot\xi_n),
\]
with $\scalemath{0.93}{\mu_{n}(\xi_1\odot\cdots\odot\xi_n)\in\Gamma(G^{*}\otimes\wedge^{l-1}T^{*}\mathcal{F})}$ and $\scalemath{0.93}{\sigma_{n}(\xi_1\odot\cdots\odot\xi_n)\in\Gamma(\wedge^{2}G^{*}\otimes\wedge^{l-2} T^{*}\mathcal{F})}$ given by
\begin{align*}
&\mu_{n}(\xi_1\odot\cdots\odot\xi_n)=\sum_{i=1}^{n}\big(e^{-R_{Z}}\big)_{n}(d_{2,-1}\xi_1\odot\cdots\odot d_{2,-1}\xi_{i-1}\odot d_{1,0}\xi_i\odot d_{2,-1}\xi_{i+1}\cdots\odot d_{2,-1}\xi_n),\\
&\sigma_{n}(\xi_1\odot\cdots\odot\xi_n)=\big(e^{-R_{Z}}\big)_{n}(d_{2,-1}\xi_1\odot\cdots\odot d_{2,-1}\xi_n).
\end{align*}
\end{lemma}
\begin{proof}
Take $\xi_1\in\Omega^{k_1}(\mathcal{F}),\ldots,\xi_n\in\Omega^{k_n}(\mathcal{F})$. We check how $(e^{-R_{Z}})_{n}(d\xi_1\odot\cdots\odot d\xi_n)\in\Omega^{l}(C)$ decomposes with respect to the direct sum
\[
\Omega^{l}(C)=\bigoplus_{u+v=l}\Gamma(\wedge^{u}G^{*}\otimes\wedge^{v}T^{*}\mathcal{F}).
\]
Because $Z\in\Gamma(\wedge^{2}G)$, the coderivation $R_{Z}$ reduces the total degree in $G^{*}$ by two. It follows that $(e^{-R_{Z}})_{n}$ reduces the total degree in $G^{*}$ by $2(n-1)$. Recall that the form $d\xi_j\in\Omega^{k_j+1}(C)$ for $j=1,\ldots,n$ decomposes as follows  
\[
d_{0,1}\xi_j+d_{1,0}\xi_j+d_{2,-1}\xi_j\in\Gamma(\wedge^{k_{j}+1}T^{*}\mathcal{F})\oplus\Gamma(G^{*}\otimes\wedge^{k_j}T^{*}\mathcal{F})\oplus\Gamma(\wedge^{2}G^{*}\otimes\wedge^{k_j-1}T^{*}\mathcal{F}).
\]
This implies that
\[
\big(e^{-R_{Z}}\big)_{n}(d\xi_1\odot\cdots\odot d\xi_n)\in\Gamma(\wedge^{l}T^{*}\mathcal{F})\oplus \Gamma(G^{*}\otimes\wedge^{l-1}T^{*}\mathcal{F})\oplus \Gamma(\wedge^{2}G^{*}\otimes\wedge^{l-2}T^{*}\mathcal{F}).
\]
With \eqref{eq:vanishing} in mind, we can describe the component lying in every summand explicitly. 
\begin{enumerate}
	\item The first component is obtained picking $d_{1,0}$ twice and $d_{2,-1}$ otherwise, i.e.
	\[
	\sum_{1\leq i<j\leq n}\big(e^{-R_{Z}}\big)_{n}(d_{2,-1}\xi_1\odot\cdots\odot d_{1,0}\xi_i\odot\cdots\odot d_{1,0}\xi_j\odot\cdots\odot d_{2,-1}\xi_n)\in\Gamma(\wedge^{l}T^{*}\mathcal{F}).
	\]
	\item The second component is obtained picking $d_{1,0}$ once and $d_{2,-1}$ otherwise, i.e.
	\[
	\sum_{i=1}^{n}\big(e^{-R_{Z}}\big)_{n}(d_{2,-1}\xi_1\odot\cdots\odot d_{1,0}\xi_i\odot\cdots\odot d_{2,-1}\xi_n)\in\Gamma(G^{*}\otimes\wedge^{l-1}T^{*}\mathcal{F}).
	\]
	\item The last component is obtained picking $d_{2,-1}$ every time, i.e.
	\[
	\big(e^{-R_{Z}}\big)_{n}(d_{2,-1}\xi_1\odot\cdots\odot d_{2,-1}\xi_n)\in\Gamma(\wedge^{2}G^{*}\otimes\wedge^{l-2}T^{*}\mathcal{F}).
	\]
\end{enumerate}
This proves the statement, because applying the map $\text{Id}-r$ to $(e^{-R_{Z}})_{n}(d\xi_1\odot\cdots\odot d\xi_n)$ picks the part of $(e^{-R_{Z}})_{n}(d\xi_1\odot\cdots\odot d\xi_n)$ in $\Gamma(G^{*}\otimes\wedge^{l-1}T^{*}\mathcal{F})\oplus \Gamma(\wedge^{2}G^{*}\otimes\wedge^{l-2}T^{*}\mathcal{F})$.
\end{proof}

\begin{remark}\label{rem:involutive-case}
Assume that the complement $G$ is involutive. In that case, the operator $d_{2,-1}$ vanishes. Hence Lemma~\ref{lem:alternative} immediately implies that we get a strict morphism of dgL[1]a's
\begin{equation}\label{eq:G-involutive}
\morph\colon\big(\Omega^{\bullet}(\mathcal{F})[1],\lambda_1,\lambda_2\big)\rightarrow \big(\Omega^{\bullet}_{hor}(C)[2],\mu_1,\mu_2\big):\xi\mapsto d_{1,0}\xi.
\end{equation}
This is consistent with Cor.~\ref{cor:strict-dgla} and the discussion following Rem.~\ref{rem:involutive}.
First, Cor.~\ref{cor:strict-dgla} states that we have a strict morphism of dgL[1]a's
\begin{equation}\label{eq:stepone}
H:\big(\Omega^{\bullet}(\mathcal{F})[1],\lambda_1,\lambda_2\big)\rightarrow\big(\Omega^{\bullet}(U,\mathcal{F})[2],\rho_1,\rho_2\big):\xi\mapsto p^{*}d_{1,0}\xi.
\end{equation}
Note that this morphism actually takes values in the sub-dgL[1]a
\[
\big((p^{*}\Omega_{hor}^{\bullet}(C))[2],\rho_1,\rho_2\big)\subset\big(\Omega^{\bullet}(U,\mathcal{F})[2],\rho_1,\rho_2\big).
\]
Next, the discussion following Rem.~\ref{rem:involutive} implies that restricting the dgL[1]a-morphism 
\[
e^{-R_{Z}}\circ i^{*}\circ e^{R_{\Pi_G}}:\big(\Omega^{\bullet}(U,\mathcal{F})[2],\rho_1,\rho_2\big)\rightarrow\big(\Omega^{\bullet}_{hor}(C)[2],\mu_1,\mu_2\big)
\] 
to the sub-dgL[1]a $\big((p^{*}\Omega_{hor}^{\bullet}(C))[2],\rho_1,\rho_2\big)$, one just obtains the strict dgL[1]a-morphism
\begin{equation}\label{eq:steptwo}
i^{*}:\big((p^{*}\Omega_{hor}^{\bullet}(C))[2],\rho_1,\rho_2\big)\rightarrow \big(\Omega^{\bullet}_{hor}(C)[2],\mu_1,\mu_2\big).
\end{equation}
Upon composing the morphisms \eqref{eq:stepone} and \eqref{eq:steptwo}, we indeed recover the morphism \eqref{eq:G-involutive}.
\end{remark}

\subsection{The map at the level of Maurer-Cartan elements} We can now confirm that the assignment described in Cor.~\ref{cor:G} is indeed induced by the $L_{\infty}[1]$-morphism
\[
\morph\colon\big(\Omega^{\bullet}(\mathcal{F})[1],\{\lambda_k\}\big)\rightarrow \big(\Omega^{\bullet}_{hor}(C)[2],\mu_1,\mu_2,\mu_3\big). 
\]
Before proving this fact, we recall some pieces of notation we introduced to state Cor.~\ref{cor:G}. First, we let $\mathcal{O}\subset\Gamma(T^{*}\mathcal{F})$ denote the $\mathcal{C}^{0}$-neighborhood of the zero section given by
\[
\mathcal{O}:=\left\{\alpha\in\Gamma(T^{*}\mathcal{F}):\ \text{Graph}(\alpha)\subset U\ \ \text{and}\ \ \text{Id}- Z^{\sharp}(d_{2,-1}\alpha)^{\flat}:G\rightarrow G\  \text{is invertible}\right\}.
\]
Second, we let $I_{Z}\subset\Omega^{2}(C)$ be the $\mathcal{C}^{0}$-neighborhood of zero given by
\[
I_{Z}:=\left\{\beta\in\Omega^{2}(C):\ \text{Id}+ Z^{\sharp}\beta^{\flat}:TC\rightarrow TC\  \text{is invertible}\right\}.
\] 

\begin{prop}\label{prop:action-MC}
The $L_{\infty}[1]$-morphism $\morph\colon\big(\Omega^{\bullet}(\mathcal{F})[1],\{\lambda_k\}\big)\rightarrow \big(\Omega^{\bullet}_{hor}(C)[2],\mu_1,\mu_2,\mu_3\big)$ induces a well-defined map at the level of Maurer-Cartan elements
\begin{align*}
MC\big(\Omega^{\bullet}(\mathcal{F})[1],\{\lambda_k\}\big)\cap\mathcal{O}&\longrightarrow MC\big(\Omega^{\bullet}_{hor}(C)[2],\mu_1,\mu_2,\mu_3\big)\cap I_{Z}:\\
\alpha&\longmapsto\sum_{n\geq 1}\frac{1}{n!}\morph_{n}(\alpha\odot\cdots\odot\alpha),
\end{align*}
which agrees with the assignment of Cor.~\ref{cor:G}. That is, for all $\alpha\in MC\big(\Omega^{\bullet}(\mathcal{F})[1],\{\lambda_k\}\big)\cap\mathcal{O}$ the above series converges to
 $\big(\mu(\alpha),\sigma(\alpha)\big)\in\Gamma(G^{*}\otimes T^{*}\mathcal{F})\oplus\Gamma(\wedge^{2}G^{*})$ where
\[
\begin{cases}
	\mu(\alpha)^{\flat}=(d_{1,0}\alpha)^{\flat}\big(\text{Id}-Z^{\sharp}(d_{2,-1}\alpha)^{\flat}\big)^{-1}\\
	\sigma(\alpha)^{\flat}=(d_{2,-1}\alpha)^{\flat}\big(\text{Id}-Z^{\sharp}(d_{2,-1}\alpha)^{\flat}\big)^{-1}
\end{cases}.
\]
\end{prop}
\begin{proof}
Pick $\alpha\in MC\big(\Omega^{\bullet}(\mathcal{F})[1],\{\lambda_k\}\big)\cap\mathcal{O}$. First, we have by definition that
\[
\morph_{1}(\alpha)=(\text{Id}-r)(d\alpha)=d_{1,0}\alpha+d_{2,-1}\alpha.
\]
For $n\geq 2$ and $Y\in\Gamma(G)$, by Equation~\eqref{eq:prop:1.6-1.7-1.8:prop1.6} in Prop.~\ref{prop:1.6-1.7-1.8} we have that
\begin{align*}
\morph_{n}(\alpha\odot\cdots\odot\alpha)^{\flat}(Y)&=\Big(\big(e^{-R_{Z}}\big)_{n}(d\alpha\odot\cdots\odot d\alpha)\Big)^{\flat}(Y)\\
&=n!(d\alpha)^{\flat}Z^{\sharp}(d\alpha)^{\flat}Z^{\sharp}\cdots(d\alpha)^{\flat}Z^{\sharp}(d\alpha)^{\flat}(Y)\\
&=n!(d_{1,0}\alpha+d_{2,-1}\alpha)^{\flat}Z^{\sharp}(d_{2,-1}\alpha)^{\flat}Z^{\sharp}\cdots(d_{2,-1}\alpha)^{\flat}Z^{\sharp}(d_{2,-1}\alpha)^{\flat}(Y)\\
&=n!(d_{1,0}\alpha+d_{2,-1}\alpha)^{\flat}\big(Z^{\sharp}(d_{2,-1}\alpha)^{\flat}\big)^{n-1}(Y).
\end{align*}
It follows that
\begin{align*}
\sum_{n\geq 1}\frac{1}{n!}\morph_{n}(\alpha\odot\cdots\odot\alpha)^{\flat}(Y)&=\sum_{n\geq 1}(d_{1,0}\alpha+d_{2,-1}\alpha)^{\flat}\big(Z^{\sharp}(d_{2,-1}\alpha)^{\flat}\big)^{n-1}(Y)\\
&=(d_{1,0}\alpha+d_{2,-1}\alpha)^{\flat}\sum_{n\geq 0}\big(Z^{\sharp}(d_{2,-1}\alpha)^{\flat}\big)^{n}(Y)\\
&=(d_{1,0}\alpha+d_{2,-1}\alpha)^{\flat}\big(\text{Id}-Z^{\sharp}(d_{2,-1}\alpha)^{\flat}\big)^{-1}(Y).\qedhere
\end{align*}
\end{proof}

\appendix

\section{Background on \texorpdfstring{$L_{\infty}[1]$}{}-algebras}\label{sec:AppendixA}
We recall some background information about $L_{\infty}[1]$-algebras and their morphisms which we use freely throughout this paper. Below, let $V=\bigoplus_{i\in\mathbb{Z}}V^i$ be a graded vector space.
\begin{itemize}
	\item For each $k\in\mathbb{Z}$, we denote by $V[k]$ the graded vector space whose component $(V[k])^{i}$ in degree $i\in\mathbb{Z}$ is given by $V^{k+i}$.
	\item Consider the symmetric group $S_n$. Given an ordered partition $i_1+\cdots+i_k=n$, we denote by $S_{(i_1,\ldots,i_k)}\subset S_n$ the set of permutations $\sigma\in S_n$ satisfying $\sigma(i)<\sigma(i+1)$ for all $i\neq i_1,i_1+i_2,\ldots,i_1+i_2+\cdots+i_{k-1}$. These are the so-called $(i_1,\ldots,i_k)$-shuffles.
	\item 
	For all $n\geq 1$, the symmetric group $S_n$ acts on $V^{\otimes n}$ via the formula 
	\[
	\sigma(v_1\otimes\cdots\otimes v_n)=\epsilon(\sigma)v_{\sigma(1)}\otimes\cdots\otimes v_{\sigma(n)}.
	\]
	Here $\epsilon(\sigma):=\epsilon(\sigma,v_1,\ldots,v_n)$ is the Koszul sign. We denote the space of coinvariants by $S^{n}V$ and we set $v_1\odot\cdots\odot v_n$ to be the image of $v_1\otimes\cdots\otimes v_n$ under the natural projection $V^{\otimes n}\rightarrow S^{n}V$. The space $\overline{S}V:=\bigoplus_{n\geq 1}S^{n}V$ is the reduced symmetric coalgebra of $V$, with coproduct $\overline{\Delta}$ defined by
	\[
	\hspace{1cm}\overline{\Delta}(v_1\odot\cdots\odot v_n)=\sum_{i=1}^{n-1}\sum_{\sigma\in S_{(i,n-i)}}\epsilon(\sigma)(v_{\sigma(1)}\odot\cdots\odot v_{\sigma(i)})\otimes (v_{\sigma(i+1)}\odot\cdots\odot v_{\sigma(n)}).
	\]	
	\item A degree $k$ coderivation of $(\overline{S}V,\overline{\Delta})$ is a linear map $Q:\overline{S}V\rightarrow \overline{S}V$ of degree $k$ such that the identity $\overline{\Delta}\circ Q = (Q\otimes\text{Id}+\text{Id}\otimes Q)\circ\overline{\Delta}$ holds true. There is a degree zero graded linear isomorphism
	\[
	\text{Coder}^{\bullet}(\overline{S}V)\longrightarrow\bigoplus_{n\geq 1}\text{Hom}^{\bullet}(S^{n}V,V):Q\mapsto \{Q_n\}_{n\geq 1}.
	\] 
    Here $Q_n$ is called the $n$-th Taylor coefficient of $Q$, which is defined by the composition
	\[
	S^{n}V\hookrightarrow \overline{S}V\overset{Q}{\longrightarrow}\overline{S}V\overset{\text{pr}_{1}}{\longrightarrow}V.
	\]
	We can reconstruct the coderivation $Q$ out of its Taylor coefficients $\{Q_n\}_{n\geq 1}$ via
	\begin{align*}
		\hspace{1cm}Q(v_1\odot\cdots\odot v_n)=\sum_{i=1}^n\sum_{\sigma\in S_{(i,n-i)}}\epsilon(\sigma)Q_i(v_{\sigma(1)}\odot\cdots\odot v_{\sigma(i)})\odot v_{\sigma(i+1)}\odot\cdots\odot v_{\sigma(n)}.
	\end{align*}
\item An $L_{\infty}[1]$-algebra structure on $V$ is given by a codifferential $Q$ of the reduced symmetric coalgebra $(\overline{S}V,\overline{\Delta})$. That is, $Q$ is a degree one coderivation and $Q\circ Q=0$. Expressing this condition in terms of the Taylor coefficients $\{Q_n\}_{n\geq 1}$, we get
\[
\sum_{i=1}^{n}\sum_{\sigma\in S_{(i,n-i)}}\epsilon(\sigma)Q_{n-i+1}\left(Q_i(v_{\sigma(1)}\odot\cdots\odot v_{\sigma(i)})\odot v_{\sigma(i+1)}\odot\cdots\odot v_{\sigma(n)}\right)=0
\]
for each $n\geq 1$. In particular, the first Taylor coefficient $Q_1$ is a differential on $V$.
\item A dgL[1]a is an $L_{\infty}[1]$-algebra $(V,Q)$ for which $Q_n=0$ whenever $n\geq 3$.
\item Let $V$ and $W$ be graded vector spaces. A coalgebra morphism between the reduced symmetric coalgebras $(\overline{S}V,\overline{\Delta}_V)$ and $(\overline{S}W,\overline{\Delta}_W)$ is a degree zero graded linear map $F:\overline{S}V\rightarrow \overline{S}W$ satisfying $(F\otimes F)\circ \overline{\Delta}_V=\overline{\Delta}_W\circ F$. There is a linear isomorphism
\[
\text{Hom}(\overline{S}V,\overline{S}W)\longrightarrow\bigoplus_{n\geq 1}\text{Hom}^{0}(S^{n}V,W):F\mapsto \{F_n\}_{n\geq 1}.
\]
Here $F_n$ is called the $n$-th Taylor coefficient of $F$, which is defined by the composition
\[
S^{n}V\hookrightarrow \overline{S}V\overset{F}{\longrightarrow}\overline{S}W\overset{\text{pr}_{1}}{\longrightarrow}W.
\]
We can reconstruct the morphism $F$ out of its Taylor coefficients $\{F_n\}_{n\geq 1}$ via
\begin{align*}
	&\hspace{0.3cm}F(v_1\odot\cdots\odot v_n)\nonumber\\
	&\hspace{0.7cm}=\sum_{p\geq 1}\sum_{\substack{k_1+\cdots+k_p=n\\k_i\geq 1}}\sum_{\sigma\in S_{(k_1,\ldots,k_p)}}\frac{\epsilon(\sigma)}{p!}F_{k_1}(v_{\sigma(1)}\odot\cdots\odot v_{\sigma(k_1)})\odot\cdots\nonumber\\[-2.5ex]
	&\hspace{7cm}\cdots\odot F_{k_p}(v_{\sigma(n-k_p+1)}\odot\cdots\odot v_{\sigma(n)}).
\end{align*}
\item A morphism between  $L_{\infty}[1]$-algebras $(V,Q_V)$ and $(W,Q_W)$ is a coalgebra morphism $F:\overline{S}V\rightarrow\overline{S}W$ such that $F\circ Q_V = Q_W\circ F$. This relation implies in particular that the first Taylor coefficient is a chain map $F_1:\big(V,(Q_V)_{1}\big)\rightarrow \big(W,(Q_W)_{1}\big)$.

-We say that the $L_{\infty}[1]$-morphism $F:(V,Q_V)\rightarrow(W,Q_W)$ is a quasi-isomorphism if its first Taylor coefficient $F_1$ induces an isomorphism in cohomology. 

-We say that the $L_{\infty}[1]$-morphism $F:(V,Q_V)\rightarrow(W,Q_W)$ is an isomorphism if it is invertible as a coalgebra morphism. The inverse $F^{-1}$ automatically intertwines the codifferentials $Q_{V}$ and $Q_{W}$, hence it is a morphism of $L_{\infty}[1]$-algebras.

- An $L_{\infty}[1]$-morphism $F:(V,Q_V)\rightarrow(W,Q_W)$ is strict if $F_n$ vanishes for $n\geq 2$.
\item Given an $L_{\infty}[1]$-algebra $(V,Q)$, the Maurer-Cartan series of an element $v\in V^{0}$ is 
\[
\sum_{n\geq 1}\frac{1}{n!}Q_{n}(v\odot\cdots\odot v).
\]
We say that $v\in V^{0}$ is a Maurer-Cartan element of $(V,Q)$ if its Maurer-Cartan series converges to zero. A morphism of $L_{\infty}[1]$-algebras $F:(V,Q_V)\rightarrow(W,Q_W)$ induces, modulo convergence issues, a map at the level of Maurer-Cartan elements given by
\[
MC(V,Q_V)\rightarrow MC(W,Q_W):v\mapsto \sum_{n\geq 1}\frac{1}{n!}F_{n}(v\odot\cdots\odot v).
\]
\end{itemize}

\section{Voronov's derived bracket construction}\label{sec:AppendixB}

We recall the construction of $L_{\infty}[1]$-algebras out of V-data due to Voronov \cite{Voronov}.

\begin{defi}\label{def:v-data}
A \textbf{V-data} is given by a quadruple $(L,\mathfrak{a},P,D)$ where:
\begin{enumerate}[i)]
\item $(L,[-,-])$ is a graded Lie algebra,
\item $\mathfrak{a}\subset(L,[-,-])$ is an abelian Lie subalgebra,
\item $P:L\rightarrow\mathfrak{a}$ is a linear projection whose kernel is a Lie subalgebra of $(L,[-,-])$,
\item $D$ is a degree $1$ derivation of $(L,[-,-])$ preserving $\ker(P)$ and satisfying $D\circ D=0$.
\end{enumerate}
Equivalently, we have a differential graded Lie subalgebra $(M,D,[-,-])\subset(L,D,[-,-])$ and an abelian Lie subalgebra $\mathfrak{a}\subset (L,[-,-])$ such that $L=\mathfrak{a}\oplus M$ as graded vector spaces. The projection $P:L\rightarrow\mathfrak{a}$ is just the projection of $\mathfrak{a}\oplus M$ onto the first summand $\mathfrak{a}$.
\end{defi}
	
A V-data gives rise to an $L_{\infty}[1]$-algebra in the following way.

\begin{prop}\label{prop:voronov}
Let $(L,\mathfrak{a},P,D)$ be a V-data. Then the graded vector space $\mathfrak{a}$ acquires an $L_{\infty}[1]$-algebra structure with multibrackets given by
\[
\lambda_{k}(a_1\odot\cdots\odot a_k)=P\left([[\cdots[D(a_1),a_2],\cdots,a_{k-1}],a_k]\right).
\]
\end{prop}

Of crucial importance for the present paper is the existence of a canonical $L_{\infty}[1]$-morphism from $\mathfrak{a}$ to $\ker(P)[1]$. Here we view $\ker(P)[1]$ as a dgL[1]a whose multibrackets $(\rho_1,\rho_2)$ are obtained via the d\'{e}calage isomorphism \cite[Ex.~2.8]{Bandiera1}. Explicitly, we have

\begin{enumerate}
\item $\rho_{1}(l)=-D(l)$,
\item $\rho_{2}(l_1\odot l_2)=(-1)^{|l_1|}[l_1,l_2]$,
\end{enumerate}
where degrees are taken in $L$. The following result is an observation by Bandiera \cite{Bandiera1}.

\begin{prop}\label{prop:voronov-morphism}
Let $(L,\mathfrak{a},P,D)$ be a V-data. Then there is a canonical $L_{\infty}[1]$-morphism $F:\big(\mathfrak{a},\{\lambda_k\}\big)\rightarrow\big(\ker(P)[1],\rho_1,\rho_2\big)$ whose Taylor coefficients are given by
\[
F_k(a_1\odot\cdots\odot a_k)=\big(\text{Id}-P\big)\left([[\cdots[D(a_1),a_2],\cdots,a_{k-1}],a_k]\right).
\]
\end{prop}

\section{Derived Poisson algebras}\label{sec:derived-poisson}

 We recall some results on derived Poisson algebras, which were introduced in \cite{derived}. 
Below, let $k\in\mathbb{Z}$ be a fixed integer and $\mathbb{K}$ a field of characteristic zero. The following is \cite[Def.~2.1]{derived}.

\begin{defi}
 A \textbf{derived Poisson algebra} of degree $k$ is a $\mathbb{Z}$-graded commutative $\mathbb{K}$-algebra $A=\bigoplus_{i\in\mathbb{Z}}A^{i}$ together with an $L_{\infty}[1]$-algebra structure $\{\lambda_n\}_{n\geq 1}$ on $A[1-k]$ such that for all $a_1,\ldots,a_{n-1}\in A$, the map
	\[
	A\rightarrow A:a\mapsto\lambda_n(a_1\odot\cdots\odot a_{n-1}\odot a)
	\]
	is a graded derivation of $A$. This means that for $a_1\in A^{\alpha_1},\ldots,a_n\in A^{\alpha_n}$ and $a_{n}'\in A$,
	\begin{equation}\label{eq:derivation-rule}
		\lambda_n(a_1\odot\cdots\odot a_{n-1}\odot a_{n}a_{n}')=\lambda_n(a_1\odot\cdots\odot a_{n-1}\odot a_{n})a_{n}'+(-1)^{\epsilon}a_n\lambda_n(a_1\odot\cdots\odot a_{n-1}\odot a_{n}'),
	\end{equation}
	where the sign $(-1)^{\epsilon}$ is determined by
	\[
	\epsilon:=\left(\alpha_1+\cdots+\alpha_{n-1}+k(n-1)+2-n\right)\alpha_n.
	\]
\end{defi}

For our purposes, the most important example of derived Poisson algebra is the graded algebra of differential forms $(\Omega^{\bullet}(M),\wedge)$ with the Koszul $L_{\infty}[1]$-algebra structure $(\mu_1,\mu_2,\mu_3)$ on $\Omega^{\bullet}(M)[2]$ associated with a bivector field $W\in\mathfrak{X}^{2}(M)$. As recalled in Prop.~\ref{prop:koszul}, we have
\begin{enumerate}
	\item $\mu_1(\alpha)=d\alpha$,
	\item $\mu_2(\alpha\odot\beta)=(-1)^{|\alpha|}[\alpha,\beta]_{W}$,
	\item $\mu_{3}(\alpha\odot\beta\odot\gamma)=(-1)^{|\beta|+1}(\alpha^{\flat}\wedge\beta^{\flat}\wedge\gamma^{\flat})\left(\frac{1}{2}[W,W]\right)$.
\end{enumerate}

\begin{lemma}\label{lem:koszul-derived}
We have that $(\Omega^{\bullet}(M),\mu_1,\mu_2,\mu_3)$ is a derived Poisson algebra of degree $-1$.
\end{lemma}
\begin{proof}
We only have to check that the multibrackets are graded derivations of $(\Omega^{\bullet}(M),\wedge)$. First, the de Rham differential satisfies
\[
d(\alpha\wedge\beta)=d\alpha\wedge\beta+(-1)^{|\alpha|}\alpha\wedge d\beta,
\]
hence the unary bracket $\mu_1$ satisfies the derivation rule \eqref{eq:derivation-rule}. Second, we already remarked in equation \eqref{eq:der-koszul1} that the Koszul bracket $[-,-]_{W}$ satisfies
\begin{equation*}
	[\alpha,\beta\wedge\gamma]_W=[\alpha,\beta]_{W}\wedge\gamma + (-1)^{(|\alpha|-1)|\beta|}\beta\wedge[\alpha,\gamma]_{W}.
\end{equation*}
So the binary bracket $\mu_2$ satisfies the derivation rule \eqref{eq:derivation-rule}. At last, \cite[Rem.~4.4]{Koszul} states that
\[
\mu_3\big(\alpha\odot\beta\odot(\gamma\wedge\gamma')\big)=\mu_3(\alpha\odot\beta\odot\gamma)\wedge\gamma'+(-1)^{(|\alpha|+|\beta|-1)|\gamma|}\gamma\wedge \mu_3(\alpha\odot\beta\odot\gamma').
\]
This shows that also the ternary bracket $\mu_3$ satisfies the required derivation rule \eqref{eq:derivation-rule}. 
\end{proof}

We now recall the appropriate notion of morphism, which ensures that degree $k$ derived Poisson algebras form a category \cite[Prop.~2.7]{derived}. The following definition is \cite[Def.~2.5]{derived}.

\begin{defi}\label{def:morphism-derived-poisson}
	A morphism between degree $k$ derived Poisson algebras $(A,\{\lambda_n\}_{n\geq 1})$ and $(B,\{\mu_n\}_{n\geq 1})$ is an $L_{\infty}[1]$-morphism $F:(A[1-k],\{\lambda_n\}_{n\geq 1})\rightarrow(B[1-k],\{\mu_n\}_{n\geq 1})$ whose Taylor coefficients $F_n$ satisfy the relation
	\begin{align*}
		&F_{n+1}(x_1\odot\cdots\odot x_n\odot yz)\nonumber\\
		&\hspace{0.7cm}=\sum_{i=0}^{n}\sum_{\sigma\in S_{(i,n-i)}}\epsilon(\sigma)(-1)^{\square}F_{i+1}(x_{\sigma(1)}\odot\cdots\odot x_{\sigma(i)}\odot y)F_{n-i+1}(x_{\sigma(i+1)}\odot\cdots\odot x_{\sigma(n)}\odot z)
	\end{align*}
	for all $n\geq 0$ and $x_1,\ldots,x_n,y,z\in A$. Above, the Koszul sign $\epsilon(\sigma,x_1,\ldots,x_n)$ is computed by regarding $x_1,\ldots,x_n$ as elements of $A[1-k]$. The sign $(-1)^{\square}$ is determined by
	\[
	\square= |y|\big((n-i)(k-1)+|x_{\sigma(i+1)}|+\cdots+|x_{\sigma(n)}|\big).
	\]
\end{defi}

We recalled in Prop.~\ref{prop:formality} that the Koszul $L_{\infty}[1]$-algebra $(\Omega^{\bullet}(M)[2],\mu_1,\mu_2,\mu_3)$ associated with a bivector field $W\in\mathfrak{X}^{2}(M)$ is homotopy abelian, via a canonical $L_{\infty}[1]$-morphism
\begin{equation}\label{eq:formality-map}
e^{R_{W}}:\big(\Omega^{\bullet}(M)[2],\mu_1,\mu_2,\mu_3\big)\longrightarrow \big(\Omega^{\bullet}(M)[2],d\big).
\end{equation}
Moreover, we know by Lemma~\ref{lem:koszul-derived} that both $(\Omega^{\bullet}(M),\mu_1,\mu_2,\mu_3)$ and $(\Omega^{\bullet}(M),d)$ are derived Poisson algebras of degree $-1$. It is natural to wonder whether the map \eqref{eq:formality-map} is in fact a morphism of degree $-1$ derived Poisson algebras.
Prop.~\ref{prop:morphism-derived-poisson} claims that this is the case. 

%
\begin{proof}[Proof of Proposition~\ref{prop:morphism-derived-poisson}]
By \cite[Prop.~2.9]{derived}, the Taylor coefficients $(e^{R_W})_{n}$ satisfy the required derivation rule provided that the Taylor coefficients $(R_W)_{n}$ are multi-derivations of $(\Omega^{\bullet}(M),\wedge)$. The only non-zero Taylor coefficient of $R_{W}$ is $(R_{W})_{2}$, which coincides with the second Koszul bracket
\[
\mathcal{K}(\iota_{W})_{2}:S^{2}\big(\Omega^{\bullet}(M)[2]\big)\rightarrow\Omega^{\bullet}(M)[2]:\alpha\odot\beta\mapsto \iota_{W}(\alpha\wedge\beta)-\iota_{W}(\alpha)\wedge\beta-\alpha\wedge\iota_{W}(\beta).
\]
Hence the statement follows if we show that
\[
\mathcal{K}(\iota_{W})_{2}\big(\xi\odot(\eta_1\wedge\eta_2)\big)=\mathcal{K}(\iota_{W})_{2}\big(\xi\odot\eta_1\big)\wedge\eta_2+(-1)^{|\eta_1||\xi|}\eta_1\wedge\mathcal{K}(\iota_{W})_{2}\big(\xi\odot\eta_2\big).
\]
This identity holds because $\iota_W$ is a differential operator of order $\leq 2$ on the graded commutative algebra $(\Omega^{\bullet}(M),\wedge)$ and $\iota_W$ annihilates the unit $1$, see \cite[Thm.~4.3]{fiorenza} and \cite[Ex.~5.2]{fiorenza}.
\end{proof}

\section{Proof of Proposition~\ref{prop:1.6-1.7-1.8}}\label{sec:auxiliary}

Let $M$ be a manifold and $W\in\mathfrak{X}^2(M)$ any bivector field with associated contraction
\begin{equation*}
	\iota_W\colon\Omega^\bullet(M)\longrightarrow\Omega^{\bullet-2}(M).
\end{equation*}
Recall that for $W=X\wedge Y$ with $X_,Y\in\mathfrak{X}(M)$, we have $\iota_W=\iota_{X}\circ\iota_{Y}$.
Then consider the second Koszul bracket associated with $\iota_W$, i.e.\ the degree $0$ graded linear map
\begin{equation*}
\mathcal{K}(\iota_{W})_2\colon S^{2}\big(\Omega^{\bullet}(M)[2]\big)\rightarrow\Omega^{\bullet}(M)[2],\ \alpha\odot\beta\mapsto \iota_{W}(\alpha\wedge\beta)-\iota_{W}(\alpha)\wedge\beta-\alpha\wedge\iota_{W}(\beta).
\end{equation*}
In particular, its action on products of one-forms and two-forms is given by the following.

\begin{lemma}
	\label{lem:K(iW)}
	Let $\alpha_1,\alpha_2\in\Omega^1(M)$ and $\beta_1,\beta_2\in\Omega^2(M)$.
	We then have
	\begin{align}
		\label{eq:lem:K(iW):2-forms}
		&\mathcal{K}(\iota_{W})_{2}(\beta_1\odot\beta_2)^{\flat}=-\beta_{1}^{\flat}W^{\sharp}\beta_{2}^{\flat}-\beta_{2}^{\flat}W^{\sharp}\beta_{1}^{\flat},\\
		\label{eq:lem:K(iW):1-forms-2-forms}
		&\mathcal{K}(\iota_{W})_{2}(\alpha_1\odot\beta_1)=-\beta_1^{\flat}W^{\sharp}(\alpha_1),\\
		\label{eq:lem:K(iW):1-forms}
		&\mathcal{K}(\iota_{W})_{2}(\alpha_1\odot\alpha_2)=\alpha_1 (W^\sharp\alpha_2).
	\end{align}
\end{lemma}

\begin{proof}
	The first equality has already been established in \cite[Lemma~4.15]{Koszul} and \cite[Lemma~4.1]{Gualtieri}. For the other two, we assume that $W=X\wedge Y$ with $X,Y\in\mathfrak{X}(M)$ and compute
	\begin{align*}
		\mathcal{K}(\iota_{W})_{2}(\alpha_1\odot\beta_1)&=\iota_{X\wedge Y}(\alpha_1\wedge\beta_1)-\iota_{X\wedge Y}(\alpha_1)\wedge\beta_1-\alpha_1\wedge\iota_{X\wedge Y}(\beta_1)\\
		&=\iota_{X}\big(\alpha_1(Y)\beta_1-\alpha_1\wedge\iota_{Y}\beta_1\big)-\beta_1(Y,X)\alpha_1\\
		&=\alpha_1(Y)\iota_{X}\beta_1-\alpha_1(X)\iota_{Y}\beta_1+\beta_1(Y,X)\alpha_1-\beta_1(Y,X)\alpha_1\\
		&=\alpha_1(Y)\iota_{X}\beta_1-\alpha_1(X)\iota_{Y}\beta_1\\
		&=-\beta_1^{\flat}W^{\sharp}(\alpha_1),\\
		\mathcal{K}(\iota_{W})_{2}(\alpha_1\odot\alpha_2)&=\iota_{X\wedge Y}(\alpha_1\wedge\alpha_2)-\iota_{X\wedge Y}(\alpha_1)\wedge\alpha_2-\alpha_1\wedge\iota_{X\wedge Y}(\alpha_2)\\
		&=\iota_{X}\big(\alpha_1(Y)\alpha_2-\alpha_{2}(Y)\alpha_1\big)\\
		&=\alpha_1(Y)\alpha_{2}(X)-\alpha_1(X)\alpha_{2}(Y)\\
		&=\alpha_1(W^\sharp\alpha_2).\qedhere
	\end{align*}
\end{proof}

\begin{remark}
	\label{rem:K(i_W):functions-forms}
	Notice that $\mathcal{K}(\iota_W)_2(f\odot \eta)=0$, for any $f\in C^\infty(M)$ and $\eta\in\Omega^\bullet(M)$, i.e.
	\begin{equation*}
		\mathcal{K}(\iota_W)_2(C^\infty(M)[2]\odot \Omega^\bullet(M)[2])=0.
	\end{equation*}
\end{remark}

By Leibniz expansion, one can extend $\mathcal{K}(\iota_{W})_2$ to the unique degree zero coderivation $R_{W}$ of the reduced symmetric coalgebra $\overline{S}\big(\Omega^{\bullet}(M)[2]\big)$ such that $R_W$ vanishes on $\Omega^\bullet(M)[2]$ and 
\begin{equation}
	\label{eq:R_W}
	R_W(\alpha_1\odot\cdots\odot \alpha_n)=
		\sum_{\sigma\in S_{(2,n-2)}}\epsilon(\sigma)\big(\mathcal{K}(\iota_{W})_2(\alpha_{\sigma(1)}\odot \alpha_{\sigma(2)})\big)\odot \alpha_{\sigma(3)}\odot\cdots \alpha_{\sigma(n)},
\end{equation}
for all $n\geq 2$ and homogeneous $\alpha_1,\ldots,\alpha_n\in\Omega^\bullet(M)[2]$.
For any $n,m\in\mathbb{N}$, one gets that
\begin{equation*}
	R_W^n(S^m(\Omega(M)[2]))\subseteq\begin{cases}
		S^{m-n}(\Omega(M)[2])&\text{if}\ n<m\\
		0&\text{if}\ m\leq n,
	\end{cases}
\end{equation*}
and so $R_W$ is locally nilpotent.
Additionally, in view of Remark~\ref{rem:K(i_W):functions-forms} one also gets that
\begin{equation}
	\label{eq:R_W:functions-forms}
	R_W^n(C^\infty(M)[2]\odot S^n(\Omega^\bullet(M)[2]))=0,\quad\text{for all}\ n\geq 1.
\end{equation}
Since $R_W$ is locally nilpotent, it integrates to the coalgebra automorphism given by
\begin{equation*}
	e^{R_W}:=\sum_{k=0}^\infty\frac{1}{k!}R_W^k\colon\overline{S}\big(\Omega^{\bullet}(M)[2]\big)\longrightarrow \overline{S}\big(\Omega^{\bullet}(M)[2]\big).
\end{equation*}
For future use, we remark that the Taylor coefficients of $e^{R_W}$ are related via
\begin{equation}
	\label{eq:exp_R_W:Taylor-coefficients:recursion-formula}
	(e^{R_W})_1=\text{Id}\quad\text{and}\quad \big(e^{R_{W}}\big)_{k+1}=\frac{1}{k!}R_{W}^{k}=\frac{1}{k}\big(e^{R_{W}}\big)_{k}\circ R_W.
\end{equation}

\begin{proof}[Proof of Proposition~\ref{prop:1.6-1.7-1.8}]
	\label{app:proof-prop-1.6}
	We proceed by induction, addressing the equations separately.
	
	Let us start proving equation~\eqref{eq:prop:1.6-1.7-1.8:prop1.6}.
	As basis of the induction, we discuss the cases $k=0,1$ separately.
	For $k=0$, the statement is true because $(e^{R_{W}})_1$ is the identity map.
	In view of equation~\eqref{eq:exp_R_W:Taylor-coefficients:recursion-formula} the statement is true also for  $k=1$ because it reduces to equation~\eqref{eq:lem:K(iW):2-forms}.
	Now, for the inductive step, assume that the statement holds for some $k\geq 1$ and pick $\beta_1,\ldots,\beta_{k+2}\in\Omega^{2}(M)$.
	Equation~\eqref{eq:R_W} and the iterative formula~\eqref{eq:exp_R_W:Taylor-coefficients:recursion-formula} allow us to compute
	\begin{align*}
		\big(&e^{R_{W}}\big)_{k+2}(\beta_1\odot\cdots\odot\beta_{k+2})^\flat=\frac{1}{k+1}(e^{R_W})_{k+1}\left(R_W(\beta_1\odot\cdots\odot\beta_{k+2})\right)^\flat\\
		&=\frac{1}{k+1}
		\sum_{1\leq i<j\leq k+2}(e^{R_W})_{k+1}(\mathcal{K}(\iota_{W})_{2}(\beta_i\odot\beta_j)\odot\beta_1\odot\cdots\odot\widehat{\beta_i}\odot\cdots\odot\widehat{\beta_j}\odot\cdots\odot\beta_{k+2})^\flat.
	\end{align*}
	By the induction hypothesis and equation~\eqref{eq:lem:K(iW):2-forms} in Lemma~\ref{lem:K(iW)}, each summand above is given by $(-1)^{k+1}$ times a sum of terms of the form $\beta_{\tau(1)}^{\flat}W^{\sharp}\cdots\beta_{\tau(k+1)}^{\flat}W^{\sharp}\beta_{\tau(k+2)}^{\flat}$ for some $\tau\in S_{k+2}$.
	Moreover, every such term occurs exactly $k+1$ times in the sum.
	Indeed, for fixed $\tau\in S_{k+2}$, the term $\beta_{\tau(1)}^{\flat}W^{\sharp}\cdots\beta_{\tau(k+1)}^{\flat}W^{\sharp}\beta_{\tau(k+2)}^{\flat}$ is obtained precisely when the tuple $(i,j)$, with $i<j$, satisfies $(i,j)=(\tau(l),\tau(l+1))$ or $(i,j)=(\tau(l+1),\tau(l))$ for some $l\in\{1,\ldots,k+1\}$.
	The final result is that
	\begin{equation*}
		\big(e^{R_{W}}\big)_{k+2}(\beta_1\odot\cdots\odot\beta_{k+2})^{\flat}=(-1)^{k+1}\sum_{\tau\in S_{k+2}}\beta_{\tau(1)}^{\flat}W^{\sharp}\beta_{\tau(2)}^{\flat}W^{\sharp}\cdots\beta_{\tau(k+1)}^{\flat}W^{\sharp}\beta_{\tau(k+2)}^{\flat}.
	\end{equation*}

	Let us continue with equation~\eqref{eq:prop:1.6-1.7-1.8:prop1.7}.
	As basis of the induction, we discuss the cases $k=0,1$ separately.
	For $k=0$, the statement is true because $(e^{R_{W}})_1$ is the identity map.
	In view of equation~\eqref{eq:exp_R_W:Taylor-coefficients:recursion-formula} the statement is true also for $k=1$ because it reduces to equation~\eqref{eq:lem:K(iW):1-forms-2-forms}.
	Now, for the inductive step, assume that the statement holds for some $k\geq 1$ and pick $\alpha_1\in\Omega^1(M)$ and $\beta_1,\ldots,\beta_{k+1}\in\Omega^{2}(M)$.
	By equation~\eqref{eq:R_W} and the formula~\eqref{eq:exp_R_W:Taylor-coefficients:recursion-formula}, we have
	\begin{align}
		&\big(e^{R_{W}}\big)_{k+2}(\alpha_1\odot\beta_1\odot\cdots\odot\beta_{k+1})=\frac{1}{k+1}(e^{R_W})_{k+1}\left(R_W(\alpha_1\odot\beta_1\odot\cdots\odot\beta_{k+1})\right)\nonumber\\
		&=\frac{1}{k+1}
		\sum_{1\leq i<j\leq k+1}(e^{R_W})_{k+1}(\alpha_1\odot\mathcal{K}(\iota_{W})_{2}(\beta_i\odot\beta_j)\odot\beta_1\odot\cdots\widehat{\beta_i}\odot\cdots\odot\widehat{\beta_j}\odot\cdots\odot\beta_{k+1})\nonumber\\
		&\phantom{=}\hspace{0.5cm}+\frac{1}{k+1}
		\sum_{i=1}^{k+1}(e^{R_W})_{k+1}(\mathcal{K}(\iota_{W})_{2}(\alpha_1\odot\beta_i)\odot\beta_1\odot\cdots\widehat{\beta_i}\odot\cdots\odot\beta_{k+1})
		\label{eq:proof:prop:1.6-1.7-1.8:prop:1.7}.
	\end{align}
	By the induction hypothesis and equations~\eqref{eq:lem:K(iW):2-forms} and~\eqref{eq:lem:K(iW):1-forms-2-forms} in Lemma~\ref{lem:K(iW)}, each summand above is given by $(-1)^{k+1}$ times a sum of term of the form $\beta_{\tau(1)}^{\flat}W^{\sharp}\cdots\beta_{\tau(k+1)}^{\flat}W^{\sharp}(\alpha_1)$ for $\tau\in S_{k+1}$.
	Moreover, every such term occurs exactly $k+1$ times in the sum.
	To see this, note that the term $\beta_{\tau(1)}^{\flat}W^{\sharp}\beta_{\tau(2)}^{\flat}W^{\sharp}\cdots\beta_{\tau(k+1)}^{\flat}W^{\sharp}(\alpha_1)$, with a given $\tau\in S_{k+1}$, arises
	\begin{itemize}
		\item exactly once from the second sum in \eqref{eq:proof:prop:1.6-1.7-1.8:prop:1.7}, namely when $i=\tau(k+1)$.
		\item exactly $k$ times from the first sum in \eqref{eq:proof:prop:1.6-1.7-1.8:prop:1.7}, namely when the tuple $(i,j)$, with $i<j$, satisfies $(i,j)=(\tau(l),\tau(l+1))$ or $(i,j)=(\tau(l+1),\tau(l))$, for some $l\in\{1,\ldots,k\}$.
	\end{itemize} 
	The final result is that
	\begin{equation*}
		\big(e^{R_{W}}\big)_{k+2}(\alpha_1\odot\beta_1\cdots\odot\beta_{k+1})=(-1)^{k+1}\sum_{\tau\in S_{k+1}}\beta_{\tau(1)}^{\flat}W^{\sharp}\beta_{\tau(2)}^{\flat}W^{\sharp}\cdots\beta_{\tau(k+1)}^{\flat}W^{\sharp}(\alpha_1).
	\end{equation*}
	
	Let us finish with equation~\eqref{eq:prop:1.6-1.7-1.8:prop1.8}.
	As basis of the induction, we discuss the case $k=0$.
	In view of equation~\eqref{eq:exp_R_W:Taylor-coefficients:recursion-formula}, the statement is true for $k=0$ because it reduces to equation~\eqref{eq:lem:K(iW):1-forms}.
	Now, for the inductive step, assume that the statement holds for some $k\geq 0$ and pick $\alpha_1,\alpha_2\in\Omega^1(M)$ and $\beta_1,\ldots,\beta_{k+1}\in\Omega^{2}(M)$.
	By equation~\eqref{eq:R_W} and the formula~\eqref{eq:exp_R_W:Taylor-coefficients:recursion-formula}, we get
	\begin{align*}
		&\big(e^{R_W}\big)_{k+3}(\alpha_1\odot\alpha_2\odot\beta_1\odot\cdots\odot\beta_{k+1})=\frac{1}{k+2}\big(e^{R_W}\big)_{k+2}\big(R_W(\alpha_1\odot\alpha_2\odot\beta_1\odot\cdots\odot\beta_{k+1})\big)\\
		&=\frac{1}{k+2}\sum_{1\leq i<j\leq k+1}\big(e^{R_W}\big)_{k+2}(\alpha_1\odot\alpha_2\odot\mathcal{K}(\iota_{W})_{2}(\beta_i\odot\beta_j)\odot\beta_1\odot\cdots\odot\widehat{\beta_i}\odot\cdots\odot\widehat{\beta_j}\odot\cdots\odot\beta_{k+1})\\
		&\phantom{=}+\frac{1}{k+2}\sum_{i=1}^{k+1}\big(e^{R_W}\big)_{k+2}(\mathcal{K}(\iota_{W})_{2}(\alpha_1\odot\beta_i)\odot\alpha_2\odot\beta_1\odot\cdots\odot\widehat{\beta_i}\odot\cdots\odot\beta_{k+1})\\
		&\phantom{=}-\frac{1}{k+2}\sum_{i=1}^{k+1}\big(e^{R_W}\big)_{k+2}(\mathcal{K}(\iota_{W})_{2}(\alpha_2\odot\beta_i)\odot\alpha_1\odot\beta_1\odot\cdots\odot\widehat{\beta_i}\odot\cdots\odot\beta_{k+1})\\
		&\phantom{=}+\frac{1}{k+2}\big(e^{R_W}\big)_{k+2}(\mathcal{K}(\iota_{W})_{2}(\alpha_1\odot\alpha_2)\odot\beta_1\odot\cdots\odot\beta_{k+1}).
	\end{align*}
	Now note that, since $\mathcal{K}(\iota_{W})_{2}(\alpha_1\odot\alpha_2)\in C^{\infty}(M)$, the last summand above vanishes, i.e.
	\begin{equation*}
		\big(e^{R_W}\big)_{k+2}(\mathcal{K}(\iota_{W})_{2}(\alpha_1\odot\alpha_2)\odot\beta_1\odot\cdots\odot\beta_{k+1})\overset{\eqref{eq:exp_R_W:Taylor-coefficients:recursion-formula}}{=}\frac{1}{(k+1)!}R_{W}^{k+1}(\mathcal{K}(\iota_{W})_{2}(\alpha_1\odot\alpha_2)\odot\beta_1\odot\cdots\odot\beta_{k+1})\overset{\eqref{eq:R_W:functions-forms}}{=}0.
	\end{equation*}
	Then it follows that
		\begin{align}
		&\big(e^{R_W}\big)_{k+3}(\alpha_1\odot\alpha_2\odot\beta_1\odot\cdots\odot\beta_{k+1})
		\nonumber\\
		&=\frac{1}{k+2}\sum_{1\leq i<j\leq k+1}\big(e^{R_W}\big)_{k+2}(\alpha_1\odot\alpha_2\odot\mathcal{K}(\iota_{W})_{2}(\beta_i\odot\beta_j)\odot\beta_1\odot\cdots\odot\widehat{\beta_i}\odot\cdots\odot\widehat{\beta_j}\odot\cdots\odot\beta_{k+1})
		\nonumber\\
		&\phantom{=}+\frac{1}{k+2}\sum_{i=1}^{k+1}\big(e^{R_W}\big)_{k+2}(\mathcal{K}(\iota_{W})_{2}(\alpha_1\odot\beta_i)\odot\alpha_2\odot\beta_1\odot\cdots\odot\widehat{\beta_i}\odot\cdots\odot\beta_{k+1})
		\nonumber\\
		&\phantom{=}+\frac{1}{k+2}\sum_{i=1}^{k+1}\big(e^{R_W}\big)_{k+2}(\alpha_1\odot\mathcal{K}(\iota_{W})_{2}(\alpha_2\odot\beta_i)\odot\beta_1\odot\cdots\odot\widehat{\beta_i}\odot\cdots\odot\beta_{k+1}).\label{eq:proof:prop:1.6-1.7-1.8:prop:1.8}
	\end{align}
	By the induction hypothesis and equations~\eqref{eq:lem:K(iW):2-forms} and~\eqref{eq:lem:K(iW):1-forms-2-forms} in Lemma~\ref{lem:K(iW)}, each summand above is given by $(-1)^{k+1}$ times a sum of term of the form $\alpha_1( W^\sharp\beta_{\tau(1)}^{\flat}W^{\sharp}\cdots\beta_{\tau(k+1)}^{\flat}W^{\sharp}(\alpha_2))$ for some $\tau\in S_{k+1}$.
	Moreover, every such term occurs exactly $k+2$ times in the sum.
	To see this, note that the term $\alpha_1( W^\sharp\beta_{\tau(1)}^{\flat}W^{\sharp}\cdots\beta_{\tau(k+1)}^{\flat}W^{\sharp}(\alpha_2))$, with a given $\tau\in S_{k+1}$, arises
	\begin{itemize}
		\item exactly once from the second sum in \eqref{eq:proof:prop:1.6-1.7-1.8:prop:1.8}, namely when $i=\tau(1)$.
		\item exactly once from the third sum in \eqref{eq:proof:prop:1.6-1.7-1.8:prop:1.8}, namely when $i=\tau(k+1)$.
		\item exactly $k$ times from the first sum in \eqref{eq:proof:prop:1.6-1.7-1.8:prop:1.8}, namely when the tuple $(i,j)$, with $i<j$, satisfies $(i,j)=(\tau(l),\tau(l+1))$ or $(i,j)=(\tau(l+1),\tau(l))$, for some $l\in\{1,\ldots,k\}$.
	\end{itemize}
	The final result is that
	\begin{equation*}
		\big(e^{R_W}\big)_{k+3}(\alpha_1\odot\alpha_2\odot\beta_1\odot\cdots\odot\beta_{k+1})=(-1)^{k+1}\alpha_1\left( W^\sharp\left(\sum_{\tau\in S_{k+1}}\beta_{\tau(1)}^{\flat}W^{\sharp}\cdots\beta_{\tau(k+1)}^{\flat}W^{\sharp}\right)(\alpha_{2})\right).
	\end{equation*} 
	This completes the proof of equation~\eqref{eq:prop:1.6-1.7-1.8:prop1.8}~and therefore the proof of the entire statement.	
\end{proof}

\end{document}